\documentclass{article}
\usepackage{fullpage}
\usepackage[T1]{fontenc}
\ifdefined\pdfglyphtounicode
  \InputIfFileExists{glyphtounicode-cmr.tex}{}{}
\fi
\usepackage{amsmath,amssymb,amsthm}
\usepackage{booktabs,tabularx}
\usepackage{tikz}
\usetikzlibrary{arrows.meta,patterns.meta}
\usepackage{float}
\usepackage{cite,xurl}
\usepackage[colorlinks]{hyperref}

\definecolor{paperblue}{HTML}{0072B2}
\definecolor{papervermilion}{HTML}{D55E00}
\definecolor{papergreen}{HTML}{009E73}
\definecolor{paperpurple}{HTML}{CC79A7}

\newcommand{\added}[1]{#1}
\newenvironment{addition}{\par\color{.}\ignorespaces}{\par}
\numberwithin{equation}{section}
\newtheorem{theorem}{Theorem}[section]
\newtheorem{proposition}[theorem]{Proposition}
\newtheorem{corollary}[theorem]{Corollary}
\newtheorem{lemma}[theorem]{Lemma}
\newtheorem{fact}[theorem]{Fact}
\newtheorem{definition}[theorem]{Definition}
\newtheorem{remark}[theorem]{Remark}
\DeclareMathOperator*{\argmax}{argmax}
\DeclareMathAlphabet{\mathsfit}{OT1}{cmss}{m}{sl}

\makeatletter
\renewcommand{\@biblabel}[1]{#1.}
\makeatother

\newcommand{\paperkeywords}{continuum limits, machine learning, partial differential equations, prediction with expert advice, quasi-variational inequalities, regret, switching costs, viscosity solutions}
\title{Continuum limits of prediction with\\expert advice under switching costs}
\author{Parsiad Azimzadeh \and Erhan Bayraktar%
  \thanks{University of Michigan, Department of Mathematics (\href{mailto:erhan@umich.edu}{erhan@umich.edu}).
    Erhan Bayraktar was partially supported by the National Science Foundation under grant DMS-2602036.}}
\date{}

\newcommand{\paperabstract}{%
We study prediction with expert advice against an adaptive adversary when changing experts incurs a switching cost.
For both finite horizons and geometric stopping, we obtain continuum limits in three switching-cost regimes.
Small costs add a first-order term to the second-order Drenska--Kohn equation.
Fixed costs yield a first-order equation whose Hamiltonian is determined by an additive eigenvalue problem.
Large costs yield a coupled system of first-order quasi-variational inequalities.
For finite horizons, we derive a Hopf formula for the fixed-cost limit with convex regret and reduce the large-cost limit to an optimal allocation of time among experts.
Under external regret, we obtain explicit formulas for the fixed-cost value and an \texorpdfstring{$O(d\log d)$}{O(d log d)} algorithm for computing the large-cost value and an optimal allocation, where \texorpdfstring{$d$}{d} is the number of experts.
\added{For geometric stopping under external regret, we derive variational formulas for the fixed- and large-cost limits and construct asymptotically optimal strategies for both players for any number of experts.
The fixed-cost value admits a closed-form expression whenever the cost per switch is at most one half or at least one.
For two experts, we obtain an explicit solution for every fixed cost and determine the optimal switching threshold in the large-cost regime.}
A companion paper analyzes the solutions of the small-cost equations.}
\hypersetup{
  linkcolor=paperblue,
  citecolor=papervermilion,
  urlcolor=papergreen,
  pdftitle={Continuum limits of prediction with expert advice under switching costs},
  pdfauthor={Parsiad Azimzadeh, Erhan Bayraktar},
  pdfsubject={\paperabstract},
  pdfkeywords={\paperkeywords}
}

\begin{document}
\begingroup
  \makeatletter\let\@fnsymbol\@arabic\makeatother
  \maketitle
\endgroup
\setcounter{footnote}{1}

\begin{abstract}
\paperabstract
\end{abstract}

\noindent\textbf{AMS subject classifications.} Primary 68Q32; Secondary 35Q68, 35D40, 49L25, 91A20.

\noindent\textbf{Keywords.} \paperkeywords

\tableofcontents
\section{Introduction}

\subsection{Motivation and results}

\emph{Prediction with expert advice} \cite{cesabianchi2006prediction} is a zero-sum discrete-time game in which a learner chooses, on each round, one of $d \ge 2$ experts to follow.
Simultaneously, an adversary assigns each expert a score.
The learner earns the score of the expert they followed.
Both players observe all choices and scores after each round.
The payoff is the learner's terminal regret, obtained by applying a regret function $\varphi$ to the vector whose coordinates are the differences between each expert's and learner's cumulative scores.
The most common choice, \emph{external regret}, picks the best fixed expert in hindsight and is given by $\varphi(x) = \max_i x_i$.

We consider the effect of charging the learner a switching cost $c$ each time it changes experts.
The payoff is the terminal regret plus the sum of the switching charges.
To keep the material general, we allow $c$ to be negative, in which case it is a subsidy, encouraging the learner to switch.
An adversary that observes the learner's previous choice can exploit a tendency to stay by withholding a point from the current expert or exploit a tendency to switch by favoring the current expert.

When switching is free and a fixed number of experts start from equal scores, the value of the game over $T$ rounds under external regret is $\Theta\bigl(\sqrt{T}\bigr)$ \cite{kobzar2020new}.
For more general regret functions, Drenska and Kohn showed that if $w(T, x)$ denotes the value of the game with $T$ rounds remaining and expert scores $x \in \mathbb{R}^d$, then
\begin{equation}
  w(T, x) = \sqrt{T} W\bigl(1, x\,/\sqrt{T}\bigr) + o\bigl(\sqrt{T}\bigr)
\end{equation}
where $W$ solves a nonlinear partial differential equation (PDE) that describes the limiting diffusion \cite{drenska2020prediction}.
Its first argument is measured in units of continuum time; the choice of $1$ is arbitrary up to rescaling.

Let $w_i(T, x; c)$ denote the value of the game with switching cost $c$ in which the learner is already following expert $i$.
For a fixed scaling parameter $\gamma$, we show that, as $T \to \infty$,
\begin{equation}\label{eq:master-equation}
  \begin{aligned}
    w_i\bigl(T, x; \gamma\,/\sqrt{T}\bigr) & = \sqrt{T} W^{\mathrm{SC}}\bigl(1, x\,/\sqrt{T}; \gamma\bigr) +
      o\bigl(\sqrt{T}\bigr), \\
    w_i(T, x; \gamma) & = T W^{\mathrm{FC}}(1, x/T; \gamma) + o(T) \textnormal{ for } \gamma \ne 0, \\
    w_i(T, x; \gamma T) & = T W_i^{\mathrm{LC}}(1, x/T; \gamma) + o(T) \textnormal{ for } \gamma > 0.
  \end{aligned}
\end{equation}
For convex $\varphi$, these continuum limits are the same whether the adversary is restricted to assigning experts binary scores or is allowed to use scores in $[0, 1]$; see Remark~\ref{rem:interval-rewards}.
$W^{\mathrm{SC}}$, $W^{\mathrm{FC}}$, and $W^{\mathrm{LC}} = (W_1^{\mathrm{LC}}, \ldots, W_d^{\mathrm{LC}})$ are solutions to three distinct limiting equations:
\begin{itemize}
\item A small-cost (SC) equation obtained by allowing switching costs to vanish in the limit.
It generalizes the Drenska--Kohn diffusion by adding a first-order term to account for switching.
\item A fixed-cost (FC) equation obtained by holding switching costs constant.
Its first-order Hamiltonian is determined by an additive eigenvalue problem which gives the optimal long-run average cost of a Markov decision process (MDP) whose state is the expert last followed.
\item A large-cost (LC) system of first-order quasi-variational inequalities (QVIs) obtained by letting switching costs grow in proportion to the horizon.
\end{itemize}
Note, in particular, that the effect of the initial expert $i$ is negligible for the small- and fixed-cost continuum limits.

To establish \eqref{eq:master-equation}, we first derive a dynamic programming principle (DPP) for the discrete game with switching costs (Proposition~\ref{prop:dpp}).
We use the DPP to formally derive, for each of the three scalings, its corresponding limiting equation.
We then use viscosity solution theory \cite{crandall1992user} to prove that the rescaled game values converge to the solutions of these equations.

For convex regret functions $\varphi$, we derive a Hopf formula for the solution of the fixed-cost equation (Theorem~\ref{thm:fh-fixed-cost-hopf-formula}).
We express the additive eigenvalue as a linear program over flow matrices, each of which describes a joint distribution of two successive expert choices.
\added{The optimal flows give explicit finite-horizon values under external regret whenever $\gamma\notin(1/2,1)$ and at tied scores for every $\gamma$.}
\added{In particular, the long-run average regret per round from a tie is}
\begin{equation}
  \lim_{T \to \infty} \frac{w_i(T, \mathbf{0}; c)}{T} = W^{\mathrm{FC}}(1, \mathbf{0}; c) = \begin{cases}
  \min \{1/2 + c, 0\} & \textnormal{if } c \le 0 \\
  (1 - 1/d) \min \{c, 1\} & \textnormal{if } c > 0.
\end{cases}
\end{equation}

\begin{figure}[htbp]
\centering
\resizebox{\linewidth}{!}{%
\begin{tikzpicture}[x=.69cm,y=.69cm,inner sep=1pt,font=\scriptsize]
  \node at (6.1,4.05) {optimal expert set:
    \tikz{\draw[fill=white] (0,0) rectangle (8pt,7pt);} $\{1\}$
    \tikz{\draw[fill=black!14] (0,0) rectangle (8pt,7pt);} $\{1,2\}$
    \tikz{\draw[fill=black!36] (0,0) rectangle (8pt,7pt);} $\{1,3\}$
    \tikz{\draw[fill=black!64] (0,0) rectangle (8pt,7pt);} $\{1,2,3\}$};
  \newcommand{\policyaxes}[3]{%
    \draw (-2.4,-2.4) rectangle (2.4,2.4);
    \foreach \v in {-2,-1,0,1,2}{
      \draw (\v,-2.4) -- ++(0,-.08) node[below] {$\v$};
      \draw (-2.4,\v) -- ++(-.08,0) node[left] {$\v$};
    }
    \node[above,font=\footnotesize] at (0,2.55) {$#1$};
    \ifnum#2=1 \node[below] at (0,-2.98) {$(x_1-x_2)/T$};\fi
    \ifnum#3=1 \node[rotate=90] at (-3.45,0) {$(x_1-x_3)/T$};\fi
  }
  \begin{scope}[shift={(0,0)}]
    \fill[black!64] (1,1) -- (0,-1) -- (-1.4,-2.4) -- (-2.4,-2.4) -- (-2.4,-1.4) -- (-1,0) -- cycle;
    \fill[black!36] (2.4,-2.4) -- (2.4,1) -- (1,1) -- (0,-1) -- (-1.4,-2.4) -- cycle;
    \fill[black!14] (1,2.4) -- (-2.4,2.4) -- (-2.4,-1.4) -- (-1,0) -- (1,1) -- cycle;
    \policyaxes{c/T\downarrow0}{0}{1}
  \end{scope}
  \begin{scope}[shift={(6.25,0)}]
    \fill[black!64] (-2.4,-2.4) -- (-1.6,-2.4) -- (-0.1,-0.9) -- (0.6,0.5) -- (0.4,0.4) -- (0.5,0.6) -- (-0.9,-0.1) -- (-2.4,-1.6) -- cycle;
    \fill[black!36] (-1.6,-2.4) -- (2.4,-2.4) -- (2.4,0.8) -- (0.9,0.8) -- (0.6,0.5) -- (-0.1,-0.9) -- cycle;
    \fill[black!14] (-2.4,-1.6) -- (-0.9,-0.1) -- (0.5,0.6) -- (0.8,0.9) -- (0.8,2.4) -- (-2.4,2.4) -- cycle;
    \policyaxes{c/T=0.1}{0}{0}
  \end{scope}
  \begin{scope}[shift={(12.5,0)}]
    \fill[black!64] (-2.4,-2.4) -- (-1.8,-2.4) -- (-0.2,-0.8) -- (0.2,0) -- (-0.2,-0.2) -- (0,0.2) -- (-0.8,-0.2) -- (-2.4,-1.8) -- cycle;
    \fill[black!36] (-1.8,-2.4) -- (2.4,-2.4) -- (2.4,0.6) -- (0.8,0.6) -- (0.2,0) -- (-0.2,-0.8) -- cycle;
    \fill[black!14] (-2.4,-1.8) -- (-0.8,-0.2) -- (0,0.2) -- (0.6,0.8) -- (0.6,2.4) -- (-2.4,2.4) -- cycle;
    \policyaxes{c/T=0.2}{0}{0}
  \end{scope}
  \begin{scope}[shift={(0,-6.55)}]
    \fill[black!64] (-2.4,-2.2) -- (-0.6,-0.4) -- (-0.5,-0.2) -- (-0.7,-0.3) -- (-2.4,-2) -- cycle;
    \fill[black!64] (-2.2,-2.4) -- (-2,-2.4) -- (-0.3,-0.7) -- (-0.2,-0.5) -- (-0.4,-0.6) -- cycle;
    \fill[black!36] (-2,-2.4) -- (2.4,-2.4) -- (2.4,0.4) -- (0.7,0.4) -- (-0.2,-0.5) -- (-0.3,-0.7) -- cycle;
    \fill[black!14] (-2.4,-2) -- (-0.7,-0.3) -- (-0.5,-0.2) -- (0.4,0.7) -- (0.4,2.4) -- (-2.4,2.4) -- cycle;
    \policyaxes{c/T=0.3}{1}{1}
  \end{scope}
  \begin{scope}[shift={(6.25,-6.55)}]
    \fill[black!36] (-2,-2.4) -- (2.4,-2.4) -- (2.4,0.2) -- (0.6,0.2) -- cycle;
    \fill[black!14] (-2.4,-2) -- (0.2,0.6) -- (0.2,2.4) -- (-2.4,2.4) -- cycle;
    \policyaxes{c/T=0.4}{1}{0}
  \end{scope}
  \begin{scope}[shift={(12.5,-6.55)}]
    \fill[black!36] (-1.6,-2.4) -- (2.4,-2.4) -- (2.4,-0.6) -- (0.2,-0.6) -- cycle;
    \fill[black!14] (-2.4,-1.6) -- (-0.6,0.2) -- (-0.6,2.4) -- (-2.4,2.4) -- cycle;
    \policyaxes{c/T=0.8}{1}{0}
  \end{scope}
\end{tikzpicture}%
}

\caption{Optimal choice of experts in the large-cost limit of the three-expert finite-horizon game under external regret, with expert 1 as the current expert. The legend includes expert 1 in every set, even if the learner switches away immediately, since it is the starting expert.}\label{fig:fh-3max-policy}
\end{figure}
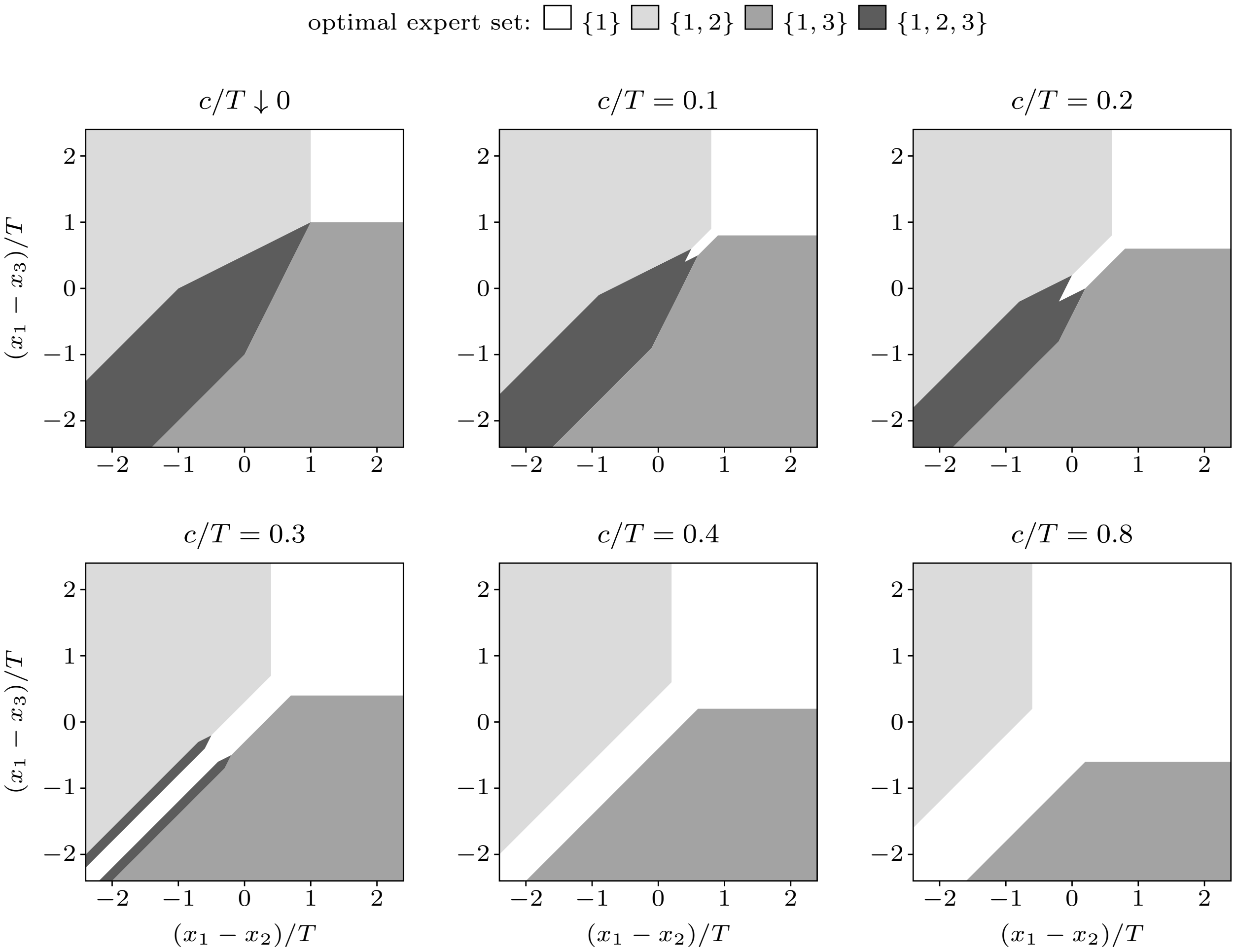

We show that the large-cost QVI reduces to choosing which experts to follow and how to allocate time spent with each, with one switching charge for each expert used other than the initial one (Theorem~\ref{thm:fh-qvi-solution}).
Under external regret, the allocation formula partitions the state space into polyhedral regions on which the value is affine and the optimal set of experts to switch to can be chosen to be constant.
As the number of experts increases, these regions become increasingly complex.
Figure~\ref{fig:fh-3max-policy} illustrates these regions for three experts.
We give an $O(d \log d)$ algorithm to compute the value and, as a by-product, the optimal allocation at each state (Theorem~\ref{thm:fh-max-qvi-solution}).

For $c > 0$, we show that rounding an optimal continuum allocation to whole rounds gives a deterministic strategy for the discrete game whose worst-case expected regret is at most $T W_i^{\mathrm{LC}}(1, x/T; c/T) + 1$ (Proposition~\ref{prop:fh-allocation-finite-game-bound}).
Consequently,
\begin{equation}
  \frac{w_i(T, x; c)}{T} \le W_i^{\mathrm{LC}}\biggl(1, \frac{x}{T}; \frac{c}{T}\biggr) + \frac{1}{T}.
\end{equation}
Moreover, when $c \ge 1$, the rounding strategy's worst-case expected regret is within $d$ of the minimax value.
Under external regret, this strategy can be computed in $O(d \log d)$ time by applying the continuum allocation algorithm and rounding its output.

We also consider the geometric stopping game of Gravin, Peres, and Sivan \cite{gravin2016towards}.
Before each round, the game stops with probability $\delta$, independently of the past.
Let $u(x; \delta)$ denote the value of this game without switching costs, starting from the score differences $x$.
Drenska and Kohn showed that, as $\delta \downarrow 0$,
\begin{equation}
  u(x; \delta) = U\bigl(\sqrt{\delta} x\bigr)\,/\sqrt{\delta} + o\bigl(1\,/\sqrt{\delta}\bigr)
\end{equation}
where $U$ solves a nonlinear elliptic equation obtained by taking continuum limits \cite{drenska2020prediction}.

Let $u_i(x; \delta, c)$ denote the value of the geometric stopping game with switching cost $c$ in which the learner is already following expert $i$.
Similarly to \eqref{eq:master-equation}, for fixed $\gamma$, we show that, as $\delta \downarrow 0$,
\begin{equation}
  \begin{aligned}
    u_i\bigl(x; \delta, \gamma \sqrt{\delta}\bigr) & = U^{\mathrm{SC}}\bigl(\sqrt{\delta} x;
      \gamma\bigr)\,/\sqrt{\delta} + o\bigl(1\,/\sqrt{\delta}\bigr), \\
    u_i(x; \delta, \gamma) & = U^{\mathrm{FC}}(\delta x; \gamma)/\delta + o(1/\delta) \textnormal{ for } \gamma \ne 0, \\
    u_i(x; \delta, \gamma/\delta) & = U_i^{\mathrm{LC}}(\delta x; \gamma)/\delta + o(1/\delta) \textnormal{ for }
      \gamma > 0.
  \end{aligned}
\end{equation}
$U^{\mathrm{SC}}$, $U^{\mathrm{FC}}$, and $U^{\mathrm{LC}}$ solve time-independent counterparts of the equations discussed above.

For convex $\varphi$ and any number of experts, we show that the geometric stopping and finite-horizon fixed-cost limits agree at tied scores (Corollary~\ref{cor:fixed-cost-limit-at-tie}):
\begin{equation}\label{eq:fixed-cost-limit-at-tie}
  \lim_{\delta \downarrow 0} \frac{u_i(\mathbf{0}; \delta, c)}{\mu_\delta} = U^{\mathrm{FC}}(\mathbf{0}; c)
    = W^{\mathrm{FC}}(1, \mathbf{0}; c).
\end{equation}
Here, $\mu_\delta = (1 - \delta)/\delta$ is the expected number of rounds under geometric stopping, so the limit gives the long-run average regret per round.

\begin{addition}
For convex regret, Theorem~\ref{thm:gs-simplex} gives a variational formula for geometric stopping at every fixed cost.
The iteration starts at the finite-horizon value and its error bound is uniform over all initial score gaps.
Under external regret the differences between successive uniform distributions on the top $k$ experts are orthogonal.
This lets us separate the quadratic Hamiltonian into scalar equations and express the value through the Lambert $W$ function for $0<\gamma\le1/2$ (Theorem~\ref{thm:all-d-product-geometric}).
For $\gamma\le0$ or $\gamma\ge1$, the geometric value is the Laplace transform of the finite-horizon value.
For two experts, we also solve the intermediate case $1/2<\gamma<1$ by matching the Lambert and exponential branches.

At large costs a finite horizon allows the learner to specify only the time allocated to each expert.
Under geometric stopping the order of visits matters, and revisiting an expert can be optimal.
Theorem~\ref{thm:gs-schedule} gives a deterministic switching problem in any dimension and strategies with error $O_\gamma(\delta)$ in the scaled game.
With two experts the learner switches when the current expert falls behind by an explicit threshold (Figure~\ref{fig:gs-2max-policy}).

For every fixed cost and every initial state, we construct strategies for both players whose guarantees under external regret differ by at most $O_{d,\gamma}(\sqrt H)$ for both stopping rules, where $H$ is the expected number of rounds (Theorem~\ref{thm:fixed-strategies}).
The construction uses optimal actions in the one-round game, which we compute by a backward recursion for $1/2<\gamma<1$.
\end{addition}

Detailed analyses of the small-cost solutions are the subject of a forthcoming companion paper.

Section~\ref{sec:discrete-game} defines the discrete games and states the DPP.
Section~\ref{sec:formal-pde-derivations} formally derives the limiting equations.
Sections~\ref{sec:comparison-principles} and \ref{sec:convergence} establish that the limiting equations have unique solutions and that the rescaled game values converge to them; readers primarily interested in the resulting values and strategies can skip these sections.
\added{Section~\ref{sec:fixed-cost-hopf-formula-and-eigenvalue} gives the fixed-cost representations and characterizes the additive eigenvalue.
Section~\ref{sec:large-cost-optimal-time-allocation} treats allocation and switching at large costs.
Section~\ref{sec:solutions-under-external-regret} specializes these results to external regret, first for geometric stopping and then for a finite horizon.
Section~\ref{sec:explicit-strategies} constructs strategies for the discrete fixed-cost games and proves their guarantees.}

\subsection{Related work}

An oblivious adversary fixes all expert rewards in advance.
Against such an adversary, with a fixed number of experts and a fixed charge per switch, the learner can keep the expected sum of external regret and switching charges to $O\bigl(\sqrt{T}\bigr)$ over $T$ rounds.
Follow-the-lazy-leader, the shrinking-dartboard algorithm, and prediction by random-walk perturbation all achieve this bound \cite{kalai2005efficient,geulen2010regret,devroye2013prediction}.
Gofer's bound can be tighter when the best expert earns a point on nearly every round and the experts usually receive the same reward \cite{gofer2014higher}.
Altschuler and Talwar give high-probability guarantees for regret and the number of switches.
They also characterize how regret depends on a hard switching budget, under which switches are free and their total number cannot exceed a prescribed limit \cite{altschuler2021online}.

An adaptive adversary can choose expert rewards based on the learner's past choices.
With two experts, the adversary can give zero points to the expert the learner followed on the previous round and one point to the other expert.
The learner then earns a point only by switching.
Altschuler and Talwar show that this rule forces external regret proportional to $T$ when the learner is allowed only $o(T)$ switches over $T$ rounds \cite{altschuler2021online}.
For any number of experts, giving a point to every expert except the one currently followed is optimal on the continuation branch of our large-cost QVI.

Cesa-Bianchi, Dekel, and Shamir use policy regret to study switching costs with rewards fixed in advance, as well as games in which rewards depend on a bounded history of the learner's choices \cite{cesabianchi2013online}.
Against a fixed-expert benchmark, policy regret compares the learner's score with the best score it could earn by following a single expert throughout and letting the adversary respond to those hypothetical choices \cite{arora2012policy}.
We do not consider policy regret here.

The study of exact minimax solutions for the cost-free game goes back to Cover's 1967 solution for two experts \cite{cover1967behavior}.
Cesa-Bianchi et al. obtain asymptotically sharp regret bounds for binary prediction by first taking the number of rounds to infinity and then the number of experts to infinity \cite{cesabianchi1997advice}.
For three experts, Gravin, Peres, and Sivan determine the minimax strategies and value under geometric stopping \cite{gravin2016towards}.
Abbasi-Yadkori, Bartlett, and Gabillon identify the leading term of the fixed-horizon minimax regret from tied scores \cite{abbasi2017near}.

Rokhlin connects potential-based regret bounds to supersolutions of a limiting PDE and uses those supersolutions to construct prediction rules \cite{rokhlin2017pde}.
In the Drenska--Kohn equations, the adversary maximizes the second directional derivative of the value function over the indicator vectors of all subsets of experts.
Each indicator vector has a $1$ for every expert who receives a point and a $0$ for every other expert.

Under external regret, this formulation yields explicit limiting values for four experts in both the finite-horizon and geometric stopping games \cite{bayraktar2020finite,bayraktar2020comb}.
With five experts, rewarding the first- and third-ranked experts attains the maximum in the limiting PDE at every score state under both stopping rules \cite{bayraktar2026five,calder2026stationary,calder2026finite}.
With six or more experts, no fixed set of ranks attains the maximum at every score state for either stopping rule \cite{calder2026more}.

\begin{addition}
Bayraktar, Ekren, and Xin Zhang~\cite{bayraktar2021limited} use viscosity solutions to bound regret when the adversary can corrupt at most one expert per round.
Under partial monitoring, the same authors~\cite{bayraktar2023partial} use smooth subsolutions and supersolutions of a PDE on Wasserstein space to construct strategies and bound regret.
Bayraktar, Poor, and Xin Zhang~\cite{bayraktar2021malicious} use a first-order Hamilton--Jacobi equation to bound the loss that a malicious expert can inflict on a forecaster using multiplicative weights.
In our game both players observe all rewards, and the switching cost makes the learner's previous choice part of the state.
\end{addition}

The eigenvalue in our fixed-cost Hamiltonian has a standard interpretation in average-cost control: it is the optimal long-run average cost of a finite-state average-cost MDP \cite{akian2003spectral,puterman1994markov}.
The associated Bellman equation \eqref{eq:fixed-cost-eigenvalue-problem} plays a role analogous to the cell problem in Mitake and Tran's homogenization of weakly coupled Hamilton--Jacobi equations with fast switching rates \cite{mitake2014homogenization}.
The last expert followed is our fast variable, corresponding to the rapidly switching mode in their system.
In both settings, the auxiliary equation determines the Hamiltonian in the limiting scalar equation.

In our large-cost limit, the value functions solve a coupled system of QVIs whose obstacles represent the option to switch experts.
Coupled systems of this kind arise from optimal switching in continuous-time stochastic control \cite{lundstrom2014systems}.

\section{Discrete game}\label{sec:discrete-game}

Throughout, square brackets $[\cdot]$ enclosing a proposition denote its Iverson bracket, equal to one when the proposition is true and zero otherwise.
For each index $k$, $\mathbf{1}^k$ denotes the $k$-th standard basis vector.
For a set of indices $K$, $\mathbf{1}^K = \sum_{k \in K} \mathbf{1}^k$ denotes its indicator vector.

\subsection{Game under fixed actions}

Let $d \ge 2$ be the integer number of experts.
Assume that at time $t$, the learner follows a single expert $j_t \in [d] = \{1, \ldots, d\}$ while the adversary chooses a subset $K_t \subset [d]$ of ``correct'' experts.
Each time an expert is correct, it receives a point.
The $i$-th expert's tally is

\begin{equation}
  G_t^i = \sum_{s = 0}^{t - 1} [i \in K_s].
\end{equation}
The learner is rewarded for following a correct expert but is penalized by a cost $c$ for switching experts.
The learner's tally is

\begin{equation}
  G_t = \sum_{s = 0}^{t - 1} [j_s \in K_s] - c \sum_{s = 0}^{t - 1} [j_{s - 1} \ne j_s]
\end{equation}
where $j_{-1}$ denotes the initial expert.
The cost $c$ is allowed to be negative, in which case it is a subsidy, encouraging the learner to switch.
Let $X_t^i = G_t^i - G_t$ and $X_t = (X_t^1, \ldots, X_t^d)$.
Given a scalar function $\varphi$ from $\mathbb{R}^d$, the regret at the final time $T$ is

\begin{equation}
  R_T = \varphi(X_T).
\end{equation}
In the finite-horizon game, $T$ is a positive integer.
In the geometric stopping game, $T$ is a geometric random variable with support $\{0, 1, \ldots\}$ and stopping probability $0 < \delta < 1$.

\subsection{Regret function}

As in \cite{drenska2020prediction}, it is assumed that the regret function $\varphi$ is

\begin{equation}\label{eq:regret-assumptions}
  \begin{aligned}
    & \textnormal{coordinatewise nondecreasing:} & x \le y \Rightarrow \varphi(x) \le \varphi(y) \\
    & \textnormal{positively homogeneous of degree one:} & r > 0 \Rightarrow \varphi(r x) = r \varphi(x) \\
    & \textnormal{symmetric:} & \sigma \in S_d \Rightarrow \varphi \circ \sigma = \varphi \\
    & \textnormal{translation equivariant:} & \varphi(x + r \mathbf{1}) = \varphi(x) + r
  \end{aligned}
\end{equation}
Together, the next two results imply the linear-growth bound $\lvert\varphi(x)\rvert \le \lVert x\rVert_\infty$.

\begin{fact}
Let $f : \mathbb{R}^n \to \mathbb{R}$ be coordinatewise nondecreasing and translation equivariant.
Then, $f$ is 1-Lipschitz in the infinity norm.
\end{fact}

\begin{proof}
Let $x$ and $y$ be two arbitrary points and $r = \lVert x - y\rVert_\infty$.
Then,
\begin{equation}
  f(y) - r \le f(y - r \mathbf{1}) \le f(x) \le f(y + r \mathbf{1}) = f(y) + r
\end{equation}
and hence $\lvert f(x) - f(y)\rvert \le r$, as desired.
\end{proof}

\begin{fact}\label{fact:homogeneous-implies-zero-at-the-origin}
Let $f : \mathbb{R}^n \to \mathbb{R}$ be positively homogeneous of degree one.
Then, $f(\mathbf{0}) = 0$.
\end{fact}

\begin{proof}
Since $f(\mathbf{0}) = f(2 \cdot \mathbf{0}) = 2 f(\mathbf{0})$, the result follows.
\end{proof}

\begin{fact}\label{fact:nondecreasing-derivative}
Let $f: \mathbb{R}^n \to \mathbb{R}$ be coordinatewise nondecreasing.
If $f$ is once differentiable at $x$, $D f(x) \ge 0$.
\end{fact}

\begin{proof}
For each $i$ and positive scalar $r$, $f(x + r \mathbf{1}^i) - f(x) \ge 0$.
Dividing by $r$ and taking the limit as $r \downarrow 0$ yields $\partial_i f(x) \ge 0$.
\end{proof}

\begin{fact}\label{fact:translation-equivariant-derivatives}
Let $f: \mathbb{R}^n \to \mathbb{R}$ be translation equivariant.
If $f$ is twice differentiable at $x$, $\langle D f(x), \mathbf{1}\rangle = 1$ and $D^2 f(x) \mathbf{1} = 0$.
\end{fact}

\begin{proof}
Differentiating the translation equivariance identity with respect to $r$ gives $\sum_i \partial_i f(x + r \mathbf{1}) = 1$.
Differentiating this with respect to $x_j$ gives $\sum_i \partial_{i j}^2 f(x + r \mathbf{1}) = 0$.
\end{proof}

If a translation-equivariant function is positively homogeneous, its degree must be one.
Indeed, let $f$ be a translation-equivariant function that is positively homogeneous of degree $m$.
For every positive scalar $r$,
\begin{equation}
  r = f(2 r \mathbf{1}) - f(r \mathbf{1}) = r^m(f(2 \cdot \mathbf{1}) - f(\mathbf{1})) = r^m.
\end{equation}
Since this holds for every $r > 0$, $m = 1$.

\subsection{Game under behavioral strategies and dynamic programming}

Let $H_t = (j_{-1}, K_0, j_0, \ldots, K_{t - 1}, j_{t - 1})$ denote the history at time $t$.
The set of all such histories is
\begin{equation}
  \mathbb{H}_t = [d] \times(2^{[d]} \times [d])^t.
\end{equation}
Let $\Delta S$ be the set of probability distributions on a finite set $S$.
Behavioral strategies for the learner and adversary are sequences $(\alpha_0, \alpha_1, \ldots)$ and $(\beta_0, \beta_1, \ldots)$, respectively, where $\alpha_t : \mathbb{H}_t \to \Delta [d]$ and $\beta_t : \mathbb{H}_t \to \Delta 2^{[d]}$.
Conditional on $H_t$, the learner and adversary independently draw
\begin{equation}
  j_t \sim \alpha_t(H_t) \quad\textnormal{and}\quad K_t \sim \beta_t(H_t).
\end{equation}
The sets of all such behavioral strategies are denoted $\mathcal{A}$ and $\mathcal{B}$.

Given the initial condition $(t, X_t, j_{t - 1}) = (t, x, i)$, the lower value of the game is
\begin{equation}
  \sup_{\beta \in \mathcal{B}} \inf_{\alpha \in \mathcal{A}} \mathbb{E}_{t, x, i}^{\alpha, \beta} [R_T \mid
    T \ge t].
\end{equation}
The upper value is defined by swapping the order of the supremum and infimum.
The game is said to have a value when its upper and lower values are equal.

\begin{proposition}\label{prop:dpp}
The geometric stopping and finite-horizon games each have a value, denoted $u_i(x)$ and $w_i(T - t, x)$, respectively.
In particular, $u$ is independent of the initial time $t$ and $w_i$ depends on time only through the difference $T - t$ between the final and initial times.
Moreover, they each satisfy a DPP:
\begin{equation}
  u_i(x) = \delta \varphi(x) + (1 - \delta)(Q u)_i(x)
\end{equation}
and
\begin{equation}
  \begin{aligned}
    w_i(0, x) & = \varphi(x) \\
    w_i(n, x) & = (Q w(n - 1, \cdot))_i(x) \textnormal{ for } n = 1, 2, \ldots
  \end{aligned}
\end{equation}
where the ``one-round'' operator $Q$ is given by
\begin{equation}
  (Q v)_i(x) = \max_{b \in \Delta 2^{[d]}} \min_{a \in \Delta[d]} \sum_{j, K} a(j) b(K) v_j(x + \mathbf{1}^K
    - [j \in K] \mathbf{1} + c [i \ne j] \mathbf{1}).
\end{equation}
\end{proposition}

The proof, given in Appendix~\ref{app:proof-of-dpp}, consists of standard arguments.
Through the DPP, the values inherit all properties of $\varphi$ except for positive homogeneity:

\begin{corollary}
The geometric stopping game value is
\begin{equation}
  \begin{aligned}
    & \textnormal{coordinatewise nondecreasing:} & x \le y \Rightarrow u(x) \le u(y) \\
    & \textnormal{symmetric:} & \sigma \in S_d \Rightarrow u(\sigma x) = \sigma u(x) \\
    & \textnormal{translation equivariant:} & u(x + r \mathbf{1}) = u(x) + r \mathbf{1}
  \end{aligned}
\end{equation}
The same is true of the finite-horizon game value $w(n, \cdot)$ for each $n$.
\end{corollary}

Note that if the one-round operator is applied to a translation-equivariant $v$, the expression simplifies:
\begin{equation}
  (Q v)_i(x) = \max_{b \in \Delta 2^{[d]}} \min_{a \in \Delta[d]} \sum_{j, K} a(j) b(K)(v_j(x +
    \mathbf{1}^K) - [j \in K] + c [i \ne j]).
\end{equation}

\begin{remark}\label{rem:interval-rewards}
Though the discrete game above is described using binary rewards, the continuum limits obtained using binary rewards and those obtained using rewards in $[0, 1]$ are identical when $\varphi$ is convex; see Appendix~\ref{app:binary-and-interval-rewards} for details.
\end{remark}

\section{Formal PDE derivations}\label{sec:formal-pde-derivations}

\subsection{Scaling}

Write $u_i(x; \delta, c)$ and $w_i(n, x; c)$ to make explicit the dependence of the value on parameters.
To obtain continuum limits, let $\theta$, $\rho$, and $\gamma$ be constants with $\theta > 0$ and define the scaled games
\begin{equation}
  U_i^\delta(y) = u_i\biggl(\frac{y}{\delta^\theta}; \delta, \gamma \delta^\rho\biggr) \delta^\theta
    \quad\textnormal{and}\quad W_i^\delta(s, y) = w_i\biggl(\frac{s}{\delta}, \frac{y}{\delta^\theta}; \gamma
    \delta^\rho\biggr) \delta^\theta.
\end{equation}
In the scaled geometric stopping game, $\delta$ is the usual stopping probability.
In the scaled finite-horizon game, $\delta$ is the time step and $s$ is the scaled time remaining.
As such, the value of the game is only well defined at $s = 0, \delta, 2 \delta, \ldots$
The continuum limits in both cases will be obtained by taking $\delta \downarrow 0$.
Table~\ref{fig:scaling-regimes} gives a summary of the regimes studied.

\begin{table}[htbp]
\centering
\begin{tabular}{lrrrr}
\toprule
\textbf{Regime} & $\boldsymbol{\theta}$ & $\boldsymbol{\rho}$ & \textbf{GS limit} & \textbf{FH limit} \\
\midrule
Small-cost & $1/2$ & $1/2$ & $U^{\mathrm{SC}}$ & $W^{\mathrm{SC}}$ \\
Fixed-cost & $1$ & $0$ & $U^{\mathrm{FC}}$ & $W^{\mathrm{FC}}$ \\
Large-cost & $1$ & $-1$ & $U^{\mathrm{LC}}$ & $W^{\mathrm{LC}}$ \\
\bottomrule
\end{tabular}
\caption{The scaling regimes and notation for their geometric stopping (GS) and finite-horizon (FH) limits.}\label{fig:scaling-regimes}
\end{table}

\subsection{Geometric stopping}

Substituting the scaled value into the DPP yields a scaled DPP:
\begin{equation}\label{eq:scaled-dpp}
  U_i^\delta(y) = \delta \varphi(y) + (1 - \delta)(Q^\delta U^\delta)_i(y)
\end{equation}
where $Q^\delta$ is the scaled one-round operator:
\begin{equation}
  (Q^\delta U^\delta)_i(y) = \max_{b \in \Delta 2^{[d]}} \min_{a \in \Delta [d]}
  \sum_{j, K} a(j) b(K)\left(U_j^\delta(y + \delta^\theta \mathbf{1}^K)
  - \delta^\theta [j \in K] + \gamma \delta^{\rho + \theta} [i \ne j]\right).
\end{equation}
Since for each $b$ the objective is linear in $a$, the minimum above is attained at a point mass.
This is used frequently in the sequel to minimize directly over the $d$ branches corresponding to the learner's choice of expert $j$.
Comparing \eqref{eq:scaled-dpp} for two experts $i$ and $i'$ yields the pointwise bound
\begin{equation}\label{eq:scaled-component-bound}
  \lvert U_i^\delta - U_{i'}^\delta\rvert \le(1 - \delta) \delta^{\rho + \theta} \lvert\gamma\rvert.
\end{equation}
For the formal derivation, assume that $U_j^\delta$ is smooth for each $j$ and that its third spatial derivatives are locally bounded uniformly as $\delta \downarrow 0$.
Taylor's theorem then gives
\begin{equation}
  U_j^\delta(y + h) = U_j^\delta(y) + \langle D U_j^\delta(y), h\rangle + \frac{1}{2} \langle h, D^2
    U_j^\delta(y) h\rangle + O(\lVert h\rVert^3).
\end{equation}
Substituting the Taylor expansion at $h = \delta^\theta \mathbf{1}^K$ into the scaled one-round operator yields
\begin{multline}\label{eq:scaled-dpp-taylor}
  (Q^\delta U^\delta)_i = o(\delta^{2 \theta}) + \max_{b \in \Delta 2^{[d]}} \min_{a \in \Delta [d]}
  \sum_{j, K} a(j) b(K)\biggl(\\
  U_j^\delta + \delta^\theta\left(\langle D U_j^\delta, \mathbf{1}^K\rangle - [j \in K]\right)
  + \frac{1}{2}\delta^{2 \theta}\langle\mathbf{1}^K, D^2 U_j^\delta \mathbf{1}^K\rangle
  + \gamma \delta^{\rho + \theta} [i \ne j]\biggr).
\end{multline}

\subsubsection{Small-cost scaling ($\theta = 1/2$, $\rho = 1/2$)}\label{sec:small-cost-scaling}

Set $\theta = 1/2$ and $\rho = 1/2$.
By \eqref{eq:scaled-component-bound}, the components differ by at most $O(\delta)$.
This suggests an ansatz of the form
\begin{equation}
  U_i^\delta = V^\delta + \delta \xi_i + o(\delta)
\end{equation}
where $V^\delta$ is a scalar function common to every $i$ and $\xi_i$ is a scalar function specific to $i$.
Since only the common term does not vanish, it is expected that the limiting PDE will be a single equation instead of a $d$-component system as in the large-cost case.
Let $\hat{U}^\delta = \frac{1}{d} \sum_i U_i^\delta$, $\hat{\xi} = \frac{1}{d} \sum_i \xi_i$, and $\zeta_i = \xi_i - \hat{\xi}$.
It follows that
\begin{equation}
  U_i^\delta = \hat{U}^\delta + \delta \zeta_i + o(\delta).
\end{equation}
Because $\hat{U}^\delta$ is an average of coordinatewise nondecreasing and translation-equivariant functions, it inherits those properties.
By Facts~\ref{fact:nondecreasing-derivative} and \ref{fact:translation-equivariant-derivatives}, $p = D \hat{U}^\delta$ is a probability vector at each point in its domain.
Let $A = D^2 \hat{U}^\delta$ and
\begin{equation}\label{eq:eta-definition}
  \eta_j^i = \zeta_j - \zeta_i + \gamma [i \ne j].
\end{equation}
Then, \eqref{eq:scaled-dpp-taylor} implies, setting $\varepsilon = \sqrt{\delta}$,
\begin{equation}
  (Q^\delta U^\delta)_i - U_i^\delta + o(\delta)
  = \varepsilon \max_{b \in \Delta 2^{[d]}} \min_j \sum_K b(K)\left(\langle p, \mathbf{1}^K\rangle - [j
      \in K] + \varepsilon \eta_j^i + \frac{1}{2} \varepsilon \langle\mathbf{1}^K, A
      \mathbf{1}^K\rangle\right).
\end{equation}
The game involving only leading order terms is
\begin{equation}
  \max_{b \in \Delta 2^{[d]}} \min_j \sum_K b(K)(\langle p, \mathbf{1}^K\rangle - [j \in K]) = \max_{b \in
    \Delta 2^{[d]}} \biggl\{\langle p, q(b)\rangle - \max_j q_j(b)\biggr\}
\end{equation}
where $q(b) = \mathbb{E}_{K \sim b} [\mathbf{1}^K] = \sum_K b(K) \mathbf{1}^K$ denotes the marginal distribution of an adversary $b$.
The following elementary observation, used throughout this work, resolves the outer maximum on the right-hand side of the above equation.

\begin{lemma}\label{lem:convex-conjugate}
Let $p$ be a probability vector and define $f: \mathbb{R}^n \to \mathbb{R}$ by

\begin{equation}
  f(q) = \langle p, q\rangle - \max_j q_j.
\end{equation}
Then, $f(q) \le 0$ for all $q$ and $f(q) = 0$ for all $q \in \operatorname{span}(\{\mathbf{1}\})$.
\end{lemma}

It turns out that any adversary $b$ with constant marginals $q(b) \in \operatorname{span}(\{\mathbf{1}\})$, also referred to as a balanced adversary \cite{gravin2016towards}, is a maximizer of the leading order game.
To see this, write the maximization in terms of marginals and apply Lemma~\ref{lem:convex-conjugate}:
\begin{equation}
  \max_{b \in \Delta 2^{[d]}} \biggl\{\langle p, q(b)\rangle - \max_j q_j(b)\biggr\} = \max_{q \in [0, 1]^d}
    \biggl\{\langle p, q\rangle - \max_j q_j\biggr\} = 0.
\end{equation}
Though balanced adversaries are optimal for the leading order game, they are not necessarily optimal for the game involving all terms.
For the full game, ``approximately balanced'' adversaries, those that are balanced only as $\delta \downarrow 0$, bridge the gap.
In particular, for each $J \subset [d]$, it is possible to construct an adversary $b_J$ satisfying
\begin{equation}
  q(b_J) - \varepsilon \eta^i = \frac{1}{2} \mathbf{1} \quad\textnormal{and}\quad b_J(K) = \frac{1}{2} +
    O(\varepsilon) \textnormal{ for } K \in \{J, [d] \backslash J\}.
\end{equation}
To do this, choose $B$ uniformly from $\{J, [d] \backslash J\}$.
Conditional on $B$, select experts independently with
\begin{equation}
  \mathbb{P}(j \textnormal{ is selected} \mid B) = \begin{cases}
  1 + 2 \varepsilon \min \{\eta_j^i, 0\} & \textnormal{if } j \in B \\
  2 \varepsilon \max \{\eta_j^i, 0\} & \textnormal{if } j \notin B.
\end{cases}
\end{equation}
Setting $b_J(K)$ to be the probability that the selected set is $K$ completes the construction.
Lemma~\ref{lem:convex-conjugate} implies, for sufficiently small $\varepsilon$,
\begin{multline}
  \max_{b \in \Delta 2^{[d]}} \min_j \sum_K b(K)(\langle p, \mathbf{1}^K\rangle - [j \in K] +
      \varepsilon \eta_j^i) \\
  = \max_{b \in \Delta 2^{[d]}} \biggl\{\langle p, q(b) - \varepsilon \eta^i\rangle - \max_j \{q_j(b) -
      \varepsilon \eta_j^i\}\biggr\} + \varepsilon \langle p, \eta^i\rangle = \varepsilon \langle p,
      \eta^i\rangle
\end{multline}
and hence
\begin{equation}
  (Q^\delta U^\delta)_i - U_i^\delta + o(\delta) \le \delta \langle p, \eta^i\rangle + \frac{1}{2} \delta
    \max_{b \in \Delta 2^{[d]}} \mathbb{E}_{K \sim b} [\langle\mathbf{1}^K, A \mathbf{1}^K\rangle].
\end{equation}
Conversely, the adversary is free to play any $b_J$:
\begin{equation}
  (Q^\delta U^\delta)_i - U_i^\delta + o(\delta) \ge \delta \langle p, \eta^i\rangle + \frac{1}{2} \delta
    \max_{J \subset [d]} \mathbb{E}_{K \sim b_J}[\langle\mathbf{1}^K, A \mathbf{1}^K\rangle].
\end{equation}
These inequalities form an upper and lower bound for the scaled one-round operator.
As $\delta \downarrow 0$, they are tight, yielding equality.
To see this, note that by linearity
\begin{equation}
  \max_{b \in \Delta 2^{[d]}} \mathbb{E}_{K \sim b} [\langle\mathbf{1}^K, A \mathbf{1}^K\rangle] = \max_{K
    \subset [d]} \langle\mathbf{1}^K, A \mathbf{1}^K\rangle,
\end{equation}
Moreover,
\begin{equation}
  \mathbb{E}_{K \sim b_J} [\langle\mathbf{1}^K, A \mathbf{1}^K\rangle] = \frac{1}{2} \langle\mathbf{1}^J, A
    \mathbf{1}^J\rangle + \frac{1}{2} \langle(\mathbf{1} - \mathbf{1}^J), A(\mathbf{1} -
    \mathbf{1}^J)\rangle + O(\varepsilon).
\end{equation}
Since $A$ is symmetric and, by Fact~\ref{fact:translation-equivariant-derivatives}, $A \mathbf{1} = 0$ at each point in its domain,
\begin{equation}
  \mathbb{E}_{K \sim b_J} [\langle\mathbf{1}^K, A \mathbf{1}^K\rangle] = \langle\mathbf{1}^J, A
    \mathbf{1}^J\rangle + O(\varepsilon).
\end{equation}
In summary,
\begin{equation}
  (Q^\delta U^\delta)_i - U_i^\delta + o(\delta) = \delta \langle p, \eta^i\rangle + \frac{1}{2} \delta
    \max_{K \subset [d]} \langle\mathbf{1}^K, A \mathbf{1}^K\rangle.
\end{equation}
Substituting the above into \eqref{eq:scaled-dpp}, dividing both sides of the equation by $(1 - \delta) \delta$, and employing the identity
\begin{equation}
  \langle p, \eta^i\rangle = \langle p, \zeta\rangle - \zeta_i + \gamma(1 - p_i),
\end{equation}
yields
\begin{equation}\label{eq:gs-pde2-componentwise-consistency}
  \frac{\hat{U}^\delta - \varphi}{1 - \delta} - \frac{1}{2} \max_{K \subset [d]} \langle\mathbf{1}^K, A
    \mathbf{1}^K\rangle - \gamma(1 - p_i) = \langle p, \zeta\rangle - \zeta_i + o(1).
\end{equation}
Multiplying both sides of the above by $p_i$ and summing over $i$ gives
\begin{equation}\label{eq:gs-pde2-consistency}
  \frac{\hat{U}^\delta - \varphi}{1 - \delta} + \mathcal{L}_\gamma(p, A) = o(1)
\end{equation}
where
\begin{equation}\label{eq:small-cost-operator}
  \mathcal{L}_\gamma(p, A) = - \frac{1}{2} \max_{K \subset [d]} \langle\mathbf{1}^K, A \mathbf{1}^K\rangle -
    \gamma(1 - \lVert p\rVert_2^2).
\end{equation}
Formally taking limits yields the PDE
\begin{equation*}\tag{GS-Small}\label{eq:gs-pde2}
  \boxed{
    U^{\mathrm{SC}} + \mathcal{L}_\gamma(D U^{\mathrm{SC}}, D^2 U^{\mathrm{SC}}) - \varphi = 0 \textnormal{ on }
      \mathbb{R}^d.
  }
\end{equation*}
\begin{remark}\label{rem:pde2-correction}
Combining \eqref{eq:gs-pde2-componentwise-consistency} and \eqref{eq:gs-pde2-consistency} gives an expression for the per-expert corrections:
\begin{equation}
  -\gamma(\lVert p\rVert_2^2 - p_i) = \langle p, \zeta\rangle - \zeta_i + o(1).
\end{equation}
Summing both sides over $i$ and using $\langle\zeta, \mathbf{1}\rangle = 0$ gives
\begin{equation}
  \langle p, \zeta\rangle = \gamma\biggl(\frac{1}{d} - \lVert p\rVert_2^2\biggr) + o(1).
\end{equation}
Therefore,
\begin{equation}
  \zeta_i = \gamma\biggl(\frac{1}{d} - p_i\biggr) + o(1).
\end{equation}
Formally, upon taking the limit, the error term vanishes, and $p$ can be replaced by $D U^{\mathrm{SC}}$.
\end{remark}

\subsubsection{Fixed-cost scaling ($\theta = 1$, $\rho = 0$)}

For each $\gamma \in \mathbb{R}$ and vector $p \in \mathbb{R}^d$, define $\mathsfit{T}_\gamma^p : \mathbb{R}^d \to \mathbb{R}^d$ by
\begin{equation}\label{eq:fixed-cost-operator}
  (\mathsfit{T}_\gamma^p \zeta)_i = \max_{b \in \Delta 2^{[d]}} \min_{a \in \Delta [d]} \sum_{j, K} a(j)
    b(K)(\zeta_j + \langle p, \mathbf{1}^K\rangle - [j \in K] + \gamma [i \ne j]).
\end{equation}
Set $\theta = 1$ and $\rho = 0$.
Since $\rho + \theta = 1$, \eqref{eq:scaled-component-bound} again implies that the components differ by at most $O(\delta)$.
Combining \eqref{eq:scaled-dpp} and \eqref{eq:scaled-dpp-taylor} and using the same ansatz from Section~\ref{sec:small-cost-scaling} gives
\begin{equation}\label{eq:fixed-cost-prelimit}
  \frac{U_i^\delta - \varphi}{1 - \delta} = (\mathsfit{T}_\gamma^p \zeta)_i - \zeta_i + o(1)
    \quad\textnormal{where}\quad p = D \hat{U}^\delta.
\end{equation}
If $U^\delta$ converges, \eqref{eq:scaled-component-bound} implies that its components have a common limit $U^{\mathrm{FC}}$.
The left-hand side of the above then converges to $U^{\mathrm{FC}} - \varphi$.
In this case, all components of $\mathsfit{T}_\gamma^p \zeta - \zeta$ must be equal in the limit, assuming $D \hat{U}^\delta \to D U^{\mathrm{FC}}$.
The following lemma shows that such a vector $\zeta$ exists and that the common value is unique.
\begin{lemma}\label{lem:fixed-cost-additive-eigenvalue}
For each $\gamma \in \mathbb{R}$ and $p \in \mathbb{R}^d$, the operator $\mathsfit{T}_\gamma^p$ has a unique additive eigenvalue.
That is, there is a unique scalar $\lambda$ for which there exists a vector $\zeta$ satisfying
\begin{equation}\label{eq:fixed-cost-eigenvalue-problem}
  \mathsfit{T}_\gamma^p \zeta = \zeta + \lambda \mathbf{1}.
\end{equation}
Moreover, the eigenvalue can be recovered by repeatedly applying $\mathsfit{T}_\gamma^p$ to any initial vector $h$:
\begin{equation}
  \lim_{n \to \infty} \frac{(\mathsfit{T}_\gamma^p)^n h}{n} = \lambda \mathbf{1}.
\end{equation}
\end{lemma}

\begin{proof}
It is well known that if it exists, an additive eigenvalue of a monotone and translation-equivariant operator, such as $\mathsfit{T}_\gamma^p$, is unique and can be computed by repeated applications \cite{akian2003spectral}.
Therefore, it is sufficient to prove existence.

Since
\begin{equation}
  \lvert(\mathsfit{T}_\gamma^p \zeta)_i - (\mathsfit{T}_\gamma^p \zeta)_1\rvert \le \lvert\gamma\rvert,
\end{equation}
the continuous function
\begin{equation}
  \zeta \mapsto \mathsfit{T}_\gamma^p \zeta - (\mathsfit{T}_\gamma^p \zeta)_1 \mathbf{1}
\end{equation}
maps the compact convex set
\begin{equation}
  \{\zeta \in \mathbb{R}^d : \zeta_1 = 0 \textnormal{ and } \lVert\zeta\rVert_\infty \le \lvert\gamma\rvert\}
\end{equation}
into itself.
If this function has a fixed point $\zeta$, then $\lambda = (\mathsfit{T}_\gamma^p \zeta)_1$ is an additive eigenvalue.
The desired result then follows by Brouwer's fixed-point theorem.
\end{proof}

Writing $\lambda_\gamma(p)$ for the additive eigenvalue of $\mathsfit{T}_\gamma^p$, formally taking limits in \eqref{eq:fixed-cost-prelimit} yields
\begin{equation*}\tag{GS-Fixed}\label{eq:gs-fixed-cost-pde}
  \boxed{
    U^{\mathrm{FC}} - \varphi - \lambda_\gamma(D U^{\mathrm{FC}}) = 0 \textnormal{ on } \mathbb{R}^d.
  }
\end{equation*}
The additive eigenvalue enjoys the following regularity:
\begin{lemma}\label{lem:fixed-cost-eigenvalue-lipschitz}
For each $\gamma \in \mathbb{R}$, the function $\lambda_\gamma$ is $1$-Lipschitz with respect to the $1$-norm.
\end{lemma}

\begin{proof}
Note that, for every $\zeta$,
\begin{equation}
  \lVert\mathsfit{T}_\gamma^p \zeta - \mathsfit{T}_\gamma^{p'} \zeta\rVert_\infty \le \lVert p - p'\rVert_1.
\end{equation}
Choose additive eigenvectors $\zeta$ and $\zeta'$ associated with $p$ and $p'$.
W.l.o.g., assume that $\zeta \le \zeta'$ with equality in some component $i$, since if this does not hold, one can replace $\zeta'$ by
\begin{equation}
  \zeta' + \max_j \{\zeta_j - \zeta'_j\} \mathbf{1}.
\end{equation}
By monotonicity,
\begin{equation}
  \zeta + \lambda_\gamma(p) \mathbf{1} = \mathsfit{T}_\gamma^p \zeta \le \mathsfit{T}_\gamma^p \zeta' =
    \mathsfit{T}_\gamma^{p'} \zeta' + (\mathsfit{T}_\gamma^p \zeta' - \mathsfit{T}_\gamma^{p'} \zeta') \le
    \zeta' + (\lambda_\gamma(p') + \lVert p - p'\rVert_1) \mathbf{1}.
\end{equation}
Taking the $i$-th component gives
\begin{equation}
  \lambda_\gamma(p) \le \lambda_\gamma(p') + \lVert p - p'\rVert_1.
\end{equation}
Interchanging $p$ and $p'$ yields the result.
\end{proof}

\subsubsection{Large-cost scaling ($\theta = 1$, $\rho = -1$)}

Set $\theta = 1$ and $\rho = -1$.
Suppose $\gamma \ge 0$.
Combining \eqref{eq:scaled-dpp} and \eqref{eq:scaled-dpp-taylor} and comparing the learner's switching ($j \ne i$) and continuation ($j = i$) branches yields
\begin{equation}\label{eq:pre-qvi}
  \max \biggl\{U_i^\delta - \mathcal{M}_i U^\delta, U_i^\delta - \varphi - \max_{K \subset [d]} \{\langle D
    U_i^\delta, \mathbf{1}^K\rangle - [i \in K]\}\biggr\} = o(1)
\end{equation}
where
\begin{equation}
  \mathcal{M}_i V = \min_{j \ne i} V_j + \gamma.
\end{equation}
By Facts~\ref{fact:nondecreasing-derivative} and \ref{fact:translation-equivariant-derivatives}, $p^i = D U_i^\delta$ is a probability vector at each point in its domain.
Therefore, the maximizer in \eqref{eq:pre-qvi} is $K = [d] \backslash \{i\}$.
That is, the adversary selects every expert except the one currently followed by the learner:
\begin{equation}
  \max_{K \subset [d]} \{\langle p^i, \mathbf{1}^K\rangle - [i \in K]\} = 1 - p_i^i.
\end{equation}
Substituting this back into \eqref{eq:pre-qvi} and formally taking limits yields the QVI
\begin{equation*}\tag{GS-Large}\label{eq:gs-qvi}
  \boxed{
    \max \{U_i^{\mathrm{LC}} - \mathcal{M}_i U^{\mathrm{LC}}, U_i^{\mathrm{LC}} - \varphi - \mathcal{H}_i(D
      U_i^{\mathrm{LC}})\} = 0 \textnormal{ on } \mathbb{R}^d \textnormal{ for } i \in [d],
  }
\end{equation*}
where
\begin{equation}
  \mathcal{H}_i(p) = 1 - p_i.
\end{equation}
Note that the obstacle inequality alone precludes $\gamma < 0$.
To see this, consider distinct experts $i$ and $i'$.
The obstacle implies $U_i^{\mathrm{LC}} \le U_{i'}^{\mathrm{LC}} + \gamma$ and $U_{i'}^{\mathrm{LC}} \le U_i^{\mathrm{LC}} + \gamma$.
Adding these inequalities gives $0 \le 2 \gamma$.
Indeed, when $\gamma < 0$, the learner can collect a subsidy by switching every round.
Since there are asymptotically $1/\delta$ rounds on average, the learner's total expected subsidy, measured in scaled units, is of order $-\gamma/\delta$, which diverges.

\subsection{Finite horizon}

The scaled finite-horizon DPP is
\begin{equation}\label{eq:scaled-fh-dpp}
  \begin{aligned}
    W_i^\delta(s, y) & = (Q^\delta W^\delta(s - \delta, \cdot))_i(y) \textnormal{ for } s = \delta, 2 \delta, \ldots \\
    W_i^\delta(0, y) & = \varphi(y).
  \end{aligned}
\end{equation}
The formal derivations use the same spatial expansions as in the geometric stopping case, with the step from $s$ to $s - \delta$ contributing the time derivative.
Small-cost scaling yields
\begin{equation*}\tag{FH-Small}\label{eq:fh-pde2}
  \boxed{
    \begin{aligned}
      \partial_s W^{\mathrm{SC}} + \mathcal{L}_\gamma(D_y W^{\mathrm{SC}}, D_y^2 W^{\mathrm{SC}}) & = 0 &&
        \textnormal{on }(0, \infty) \times \mathbb{R}^d \\
      W^{\mathrm{SC}}(0, \cdot) & = \varphi && \textnormal{on } \mathbb{R}^d.
    \end{aligned}
  }
\end{equation*}
Fixed-cost scaling yields
\begin{equation*}\tag{FH-Fixed}\label{eq:fh-fixed-cost-pde}
  \boxed{
    \begin{aligned}
      \partial_s W^{\mathrm{FC}} - \lambda_\gamma(D_y W^{\mathrm{FC}}) & = 0 && \textnormal{on }(0, \infty) \times
        \mathbb{R}^d \\
      W^{\mathrm{FC}}(0, \cdot) & = \varphi && \textnormal{on } \mathbb{R}^d.
    \end{aligned}
  }
\end{equation*}
Large-cost scaling yields
\begin{center}
  \fbox{\begin{minipage}{\dimexpr\linewidth-2\fboxsep-2\fboxrule\relax}
    \begin{equation*}\tag{FH-Large}\label{eq:fh-qvi}
      \begin{alignedat}{3}
        \max\{W_i^{\mathrm{LC}} - \mathcal{M}_i W^{\mathrm{LC}},
          \partial_s W_i^{\mathrm{LC}} - \mathcal{H}_i(D_y W_i^{\mathrm{LC}})\}
          &= 0       &\enspace& \textnormal{on } (0,\infty)\times\mathbb{R}^d
                     &\enspace& \textnormal{for } i\in[d] \\
        W_i^{\mathrm{LC}}(0,\cdot)
          &= \varphi &\enspace& \textnormal{on } \mathbb{R}^d
                     &\enspace& \textnormal{for } i\in[d].
      \end{alignedat}
    \end{equation*}
  \end{minipage}}
\end{center}

\section{Comparison principles}\label{sec:comparison-principles}

This section establishes a comparison principle for each of the PDEs introduced above.
These principles imply uniqueness of solutions and are a key step in proving convergence of the scaled games as $\delta \downarrow 0$.
Because the PDEs are nonlinear and may be degenerate, smooth solutions cannot generally be expected.
For this reason, the comparison principles are stated in terms of viscosity subsolutions and supersolutions, as is standard for PDEs arising from DPPs.

The PDEs encountered thus far can all be written in the form
\begin{equation*}\tag{PDE}\label{eq:fully-nonlinear-second-order-pde}
  \begin{aligned}
    F_i(z, V, D V_i, D^2 V_i) & = 0 & \textnormal{on } \mathcal{O} \textnormal{ for } i \in [m] \\
    V_i & = g & \textnormal{on } \partial_p \mathcal{O} \textnormal{ for } i \in [m]
  \end{aligned}
\end{equation*}
where $\partial_p \mathcal{O}$ is the parabolic boundary, $\operatorname{cl}(\mathcal{O}) = \mathcal{O} \sqcup \partial_p \mathcal{O}$ is a subset of $\mathbb{R}^n$, $g$ is a scalar function from $\partial_p \mathcal{O}$, and each $F_i : \mathcal{O} \times \mathbb{R}^m \times \mathbb{R}^n \times \mathbb{S}^n \to \mathbb{R}$ is proper:
\begin{equation}
  \begin{aligned}
    \varepsilon \ge 0 & \Rightarrow F_i(z, r, p, A) \le F_i(z, r + \varepsilon \mathbf{1}^i, p, A) \\
    A \preceq B & \Rightarrow F_i(z, r, p, A) \ge F_i(z, r, p, B).
  \end{aligned}
\end{equation}
Alone, the second condition is called degenerate ellipticity.
For stationary problems in this work, $n = d$, $\mathcal{O} = \mathbb{R}^d$, and $\partial_p \mathcal{O} = \emptyset$.
For time-dependent problems, $n = d + 1$, $\mathcal{O} = (0, \infty) \times \mathbb{R}^d$, $\partial_p \mathcal{O} = \{0\} \times \mathbb{R}^d$, and $z = (s, y)$ is a tuple consisting of both temporal and spatial components.
For scalar equations, $m = 1$.
For systems of equations, $m > 1$.

\begin{definition}
A componentwise upper semicontinuous (resp. lower semicontinuous) function $V : \operatorname{cl}(\mathcal{O}) \to \mathbb{R}^m$ is a viscosity subsolution (resp. supersolution) of \eqref{eq:fully-nonlinear-second-order-pde} if $V_i \le g$ (resp. $\ge g$) on $\partial_p \mathcal{O}$ for every $i \in [m]$ and if, for every $i \in [m]$, $z \in \mathcal{O}$, and smooth scalar function $\psi$ such that $V_i - \psi$ has a local maximum (resp. minimum) at $z$,
\begin{equation}
  F_i(z, V(z), D \psi(z), D^2 \psi(z)) \le 0 \textnormal{ (resp. } \ge 0\textnormal{)}.
\end{equation}
A function is a viscosity solution if it is both a viscosity subsolution and a viscosity supersolution.
\end{definition}

\begin{definition}
\eqref{eq:fully-nonlinear-second-order-pde} satisfies a linear-growth comparison principle if $V_{\mathrm{sub}} \le V_{\mathrm{sup}}$ on $\operatorname{cl}(\mathcal{O})$ for every viscosity subsolution $V_{\mathrm{sub}}$ and viscosity supersolution $V_{\mathrm{sup}}$ both of at most linear growth.
\end{definition}

For time-dependent problems, ``linear growth'' is understood to mean linear growth in space, locally uniformly in time.
That is, a function $V : [0, \infty) \times \mathbb{R}^d \to \mathbb{R}^m$ is of at most linear growth if for all $S > 0$, there exists a constant $C_S$ such that for all $y$,
\begin{equation}
  \sup_{s \in [0, S]} \lVert V(s, y)\rVert_\infty \le C_S(1 + \lVert y\rVert_\infty).
\end{equation}

\begin{proposition}\label{prop:gs-pde2-comparison}
\eqref{eq:gs-pde2} satisfies a linear-growth comparison principle.
\end{proposition}

\begin{proof}
Since the operator $\mathcal{L}_\gamma$ is continuous and degenerate elliptic and $\varphi$ is Lipschitz, the conditions of Theorem 5.1 of \cite{crandall1992user} are met, providing the desired result.
\end{proof}

\begin{proposition}\label{prop:gs-fixed-cost-comparison}
\eqref{eq:gs-fixed-cost-pde} satisfies a linear-growth comparison principle.
\end{proposition}

\begin{proof}
Since $\lambda_\gamma$ is well defined and Lipschitz continuous by Lemmas~\ref{lem:fixed-cost-additive-eigenvalue} and \ref{lem:fixed-cost-eigenvalue-lipschitz} and $\varphi$ is Lipschitz, the conditions of Theorem 5.1 of \cite{crandall1992user} are met, providing the desired result.
\end{proof}

\begin{proposition}\label{prop:gs-qvi-comparison}
If $\gamma > 0$, \eqref{eq:gs-qvi} satisfies a linear-growth comparison principle.
\end{proposition}

The proof, given in Appendix~\ref{app:proof-of-gs-qvi-comparison}, consists mostly of standard viscosity arguments.

\begin{remark}\label{rem:fh-comparison-extension}
In the time-dependent case, \eqref{eq:fully-nonlinear-second-order-pde} is specified on $\mathcal{O} = (0, \infty) \times \mathbb{R}^d$.
In particular, the time domain is a semi-infinite strip.
Comparison principles in the literature are typically stated on finite time intervals.
It is, however, routine to extend these to the semi-infinite strip in the scalar case ($m = 1$) when the operator in \eqref{eq:fully-nonlinear-second-order-pde} is continuous, nondecreasing in $\partial_s V$, and independent of $\partial_{s s}^2 V$.

To see this, consider a subsolution and supersolution both of at most linear growth in space, locally uniformly in time.
Fix $S > 0$ and restrict both to $[0, S] \times \mathbb{R}^d$.
The restrictions are of at most linear growth (uniformly in time).
Moreover, the subsolution and supersolution inequalities at points in $[0, S) \times \mathbb{R}^d$ follow from those on the original domain.
It remains to check $s = S$.

Let $V_{\mathrm{sub}}$ be a subsolution.
Let $\psi$ be a smooth test function for which there exists a closed ball $\mathcal{N}$ centered at $(S, y)$ such that $V_{\mathrm{sub}} - \psi$ attains a strict maximum at $(S, y)$ on $\mathcal{N} \cap([0, S] \times \mathbb{R}^d)$.
Define the penalized test function
\begin{equation}
  \psi_\varepsilon(s, \cdot) = \psi(s, \cdot) + \frac{\chi(s)}{\varepsilon}
\end{equation}
where $\chi$ is smooth, nondecreasing, zero when $s \le S$, and positive otherwise.
Let $(s_\varepsilon, y_\varepsilon)$ denote the maximizers of $V_{\mathrm{sub}} - \psi_\varepsilon$ in $\mathcal{N}$.
Then, $(s_\varepsilon, y_\varepsilon) \to(S, y)$ as $\varepsilon \downarrow 0$.
For sufficiently small $\varepsilon$, the maximizing point lies in the interior of $\mathcal{N}$ and hence the subsolution inequality applies there with test function $\psi_\varepsilon$.
The spatial derivatives of $\psi$ and $\psi_\varepsilon$ coincide.
Moreover,
\begin{equation}
  \partial_s \psi_\varepsilon(s, \cdot) = \partial_s \psi(s, \cdot) + \frac{\chi'(s)}{\varepsilon} \ge
    \partial_s \psi(s, \cdot).
\end{equation}
Employing the presumed monotonicity of the operator and passing to the limit gives the subsolution inequality for $\psi$ at $(S, y)$.
The argument for supersolutions is symmetric.
\end{remark}

\begin{proposition}
\eqref{eq:fh-pde2} satisfies a linear-growth comparison principle.
\end{proposition}

\begin{proof}
Since the operator $\mathcal{L}_\gamma$ is continuous and degenerate elliptic and $\varphi$ is Lipschitz, the conditions of Theorem 2.1 of \cite{giga1991comparison} are met.
Together with Remark~\ref{rem:fh-comparison-extension}, this provides the desired result.
\end{proof}

\begin{remark}
An alternative to the proof above is to use the representation
\begin{equation}
  \mathcal{L}_\gamma(p, A) = \operatorname{sign}(\gamma) \sup_{a \in \mathbb{R}^d} \{\langle2
      \lvert\gamma\rvert a, p\rangle - \lvert\gamma\rvert \lVert a\rVert_2^2 - \lvert\gamma\rvert\}
  + \inf_{K \subset [d]} \biggl\{-\operatorname{tr}\biggl(\frac{\mathbf{1}^K}{\sqrt{2}}
      \left(\frac{\mathbf{1}^K}{\sqrt{2}}\right)^\top A\biggr)\biggr\}.
\end{equation}
When $\gamma < 0$, the negative supremum may be written as an infimum.
In this form, comparison follows from Theorem 2.1 and Remark 2.2(ii)--(iii) of \cite{da2006uniqueness}.
This results in a more general quadratic-growth result that is stronger than what is needed here.
\end{remark}

\begin{proposition}
\eqref{eq:fh-fixed-cost-pde} satisfies a linear-growth comparison principle.
\end{proposition}

\begin{proof}
Since $\lambda_\gamma$ is well defined and Lipschitz continuous by Lemmas~\ref{lem:fixed-cost-additive-eigenvalue} and \ref{lem:fixed-cost-eigenvalue-lipschitz} and $\varphi$ is Lipschitz, the conditions of Theorem 2.1 of \cite{giga1991comparison} are met.
Together with Remark~\ref{rem:fh-comparison-extension}, this provides the desired result.
\end{proof}

\begin{proposition}
If $\gamma > 0$, \eqref{eq:fh-qvi} satisfies a linear-growth comparison principle.
\end{proposition}

\begin{proof}
Let $W_{\mathrm{sub}}$ be a subsolution and $W_{\mathrm{sup}}$ a supersolution of \eqref{eq:fh-qvi}, both of at most linear growth in space, locally uniformly in time.
Fix $S > 0$.
Define
\begin{equation}
  V_{\mathrm{sub}} = -W_{\mathrm{sup}} \quad\textnormal{and}\quad V_{\mathrm{sup}} = -W_{\mathrm{sub}}.
\end{equation}
Then, $V_{\mathrm{sub}}$ and $V_{\mathrm{sup}}$ are, respectively, a subsolution and a supersolution of
\begin{equation}
  \begin{aligned}
    \min \biggl\{V_i - \max_{j \ne i} \{- \gamma + V_j\}, \partial_s V_i + \partial_i V_i + 1\biggr\} & = 0
      && \textnormal{on }(0, S) \times \mathbb{R}^d && \textnormal{for } i \in [d] \\
    V_i(0, \cdot) & = -\varphi && \textnormal{on } \mathbb{R}^d && \textnormal{for } i \in [d].
  \end{aligned}
\end{equation}
With the time reversal $s \mapsto S - s$, this system falls under Theorem 1.1 and its mode-dependent extension in Remark 1.4 of \cite{lundstrom2014systems}.
To match their framework, take the control sets to be singletons so that the supremum and infimum disappear.
In the notation of that paper, set
\begin{equation}
  \sigma^i = 0, \quad a^i = -\mathbf{1}^i, \quad \nu = 0, \quad \eta^i = 0, \quad
  \psi_i = 1, \quad c_{i j} = \gamma [i \ne j], \quad\textnormal{and}\quad g_i = -\varphi.
\end{equation}
These choices satisfy their assumptions (A.1)--(A.5) uniformly in $i$: all coefficients are constant, the diffusion and jump terms vanish, and the remaining data are continuous and of at most linear growth.
The no-loop condition (A.6) holds because every switch incurs the strictly positive continuum switching cost $\gamma$.
The terminal-compatibility condition (A.7) follows from
\begin{equation}
  \max_{j \ne i} \{-\gamma - \varphi\} = -\gamma - \varphi < -\varphi.
\end{equation}
This establishes $V_{\mathrm{sub}} \le V_{\mathrm{sup}}$ on $[0, S) \times \mathbb{R}^d$ and hence $W_{\mathrm{sub}} \le W_{\mathrm{sup}}$ there too.
Since $S$ was arbitrary, the desired result follows.
\end{proof}

\section{Convergence}\label{sec:convergence}

This section proves that in the limit, the scaled games are viscosity solutions of their respective equations.
This is done using the Barles--Souganidis convergence framework \cite{barles1991convergence}, which is based on half-relaxed limits.
At a high level, this requires stability results guaranteeing that the scaled games do not grow too rapidly as $\delta \downarrow 0$, monotonicity of the one-round operator, and consistency arguments showing that the games are legitimate approximations of their limiting equations.
These properties can be used to show that the upper and lower half-relaxed limits are, respectively, a viscosity subsolution and supersolution.
The comparison principles from the preceding section then force the two limits to coincide.

\subsection{Stability}

\begin{lemma}
$\min \{c, 0\}/\delta \le u_i(x; \delta, c) - \varphi(x) \le 1/\delta$ and $n \min \{c, 0\} \le w_i(n, x; c) - \varphi(x) \le n$.
\end{lemma}

\begin{proof}
Consider the game with initial condition $(t, X_t, j_{t - 1}) = (t, x, i)$.
Suppose the adversary commits to selecting no experts on all rounds so that $X_T = x + c N_t^T \mathbf{1}$ where $N_t^T$ is the number of switches between the initial and terminal times.
By translation equivariance, the regret is
\begin{equation}
  R_T = \varphi(X_T) = \varphi(x) + c N_t^T.
\end{equation}
Thus, the learner's optimal response is to never switch when $c > 0$ and to switch on all rounds when $c < 0$.
The learner cannot affect the regret if $c = 0$.
Under this strategy, $N_t^T = [c < 0] (T - t)$ and hence
\begin{equation}\label{eq:regret-lower-bound}
  R_T = \varphi(x) + \min \{c, 0\}(T - t).
\end{equation}
Suppose instead that the learner commits to never switching.
The adversary responds optimally by selecting all but the current expert on all rounds so that $X_T \le x + (T - t) \mathbf{1}$.
By coordinatewise monotonicity and translation equivariance,
\begin{equation}\label{eq:regret-upper-bound}
  R_T \le \varphi(x) + T - t.
\end{equation}
In the finite-horizon game, substituting $T - t = n$ in \eqref{eq:regret-lower-bound} and \eqref{eq:regret-upper-bound} gives the bounds for $w_i(n, x; c)$.
In the geometric stopping game, the memoryless property implies
\begin{equation}\label{eq:stopping-time-mean}
  \mathbb{E} [T - t \mid T \ge t] = \mathbb{E} T = \frac{1 - \delta}{\delta} \le \frac{1}{\delta}.
\end{equation}
Taking conditional expectations of \eqref{eq:regret-lower-bound} and \eqref{eq:regret-upper-bound} and applying \eqref{eq:stopping-time-mean} yields lower and upper bounds for the geometric stopping game value.
\end{proof}

\begin{corollary}\label{cor:qvi-stability}
$\min \{\gamma, 0\} \delta^{\rho + \theta - 1} \le U_i^\delta - \varphi \le \delta^{\theta - 1}$ and
$s \min \{\gamma, 0\} \delta^{\rho + \theta - 1} \le W_i^\delta - \varphi \le s \delta^{\theta - 1}$.
\end{corollary}

\begin{lemma}\label{lem:pde2-stability}
In the small-cost regime, there is a constant $C$ such that
\begin{equation}
  \begin{aligned}
    \lVert U_i^\delta - \varphi\rVert_\infty \le C + \lvert\gamma\rvert \quad\textnormal{and}\quad \lVert
      W_i^\delta(s, \cdot) - \varphi\rVert_\infty & \le C(1 + s) + \lvert\gamma\rvert s.
  \end{aligned}
\end{equation}
\end{lemma}

\begin{proof}
Let $U_i^{\delta, \gamma}$ and $W_i^{\delta, \gamma}$ denote the scaled game values parameterized by $\gamma$.
Theorems 3 and 4 of \cite{drenska2020prediction} together with their inequality (4.8) establish bounds for the games without switching costs:
\begin{equation}
  \sup_\delta \lVert U_i^{\delta, 0} - \varphi\rVert_\infty \le C \quad\textnormal{and}\quad \sup_\delta \lVert
    W_i^{\delta, 0}(s, \cdot) - \varphi\rVert_\infty \le C(1 + s).
\end{equation}
Let $R_T^c$ denote the regret parameterized by the switching cost $c$ and $N_t^T$ the number of switches between the initial and terminal times.
Since $R_T^c - R_T^0 = c N_t^T$ and $N_t^T \le T - t$,
\begin{equation}
  \bigl\lvert R_T^{\gamma \sqrt{\delta}} - R_T^0\bigr\rvert \sqrt{\delta} \le \lvert\gamma\rvert \delta(T - t).
\end{equation}
In the scaled finite-horizon game, $T - t = n = s/\delta$, so the right-hand side is $\lvert\gamma\rvert s$.
In the scaled geometric stopping game, $\mathbb{E}[T - t \mid T \ge t] \le 1/\delta$ by \eqref{eq:stopping-time-mean}.
Consequently,
\begin{equation}
  \lVert U_i^{\delta, \gamma} - U_i^{\delta, 0}\rVert_\infty \le \lvert\gamma\rvert \quad\textnormal{and}\quad
    \lVert W_i^{\delta, \gamma}(s, \cdot) - W_i^{\delta, 0}(s, \cdot)\rVert_\infty \le \lvert\gamma\rvert s.
\end{equation}
The result follows by the triangle inequality.
\end{proof}

\subsection{Monotonicity}

\begin{lemma}\label{lem:scaled-one-round-operator-monotonicity}
$Q^\delta V \le Q^\delta Z$ pointwise whenever $V \le Z$ pointwise.
\end{lemma}

\begin{proof}
Since $a \in \Delta [d]$ and $b \in \Delta 2^{[d]}$ are nonnegative, every summand in $(Q^\delta Z)_i(y)$ is at least as large as the corresponding summand in $(Q^\delta V)_i(y)$.
\end{proof}

\subsection{Test functions and half-relaxed limits}

The next two results partially extend Facts~\ref{fact:nondecreasing-derivative} and \ref{fact:translation-equivariant-derivatives} to test functions.
The extension is only partial because, even when the function being touched is translation equivariant, the test function's Hessian need not annihilate the ones vector.

\begin{lemma}\label{lem:touch-gradient-nonnegative}
Let $f : \mathbb{R}^n \to \mathbb{R}$ be coordinatewise nondecreasing.
If $\psi$ is a smooth function such that $f - \psi$ has a local extremum at $y$, then $D \psi(y) \ge 0$.
\end{lemma}

\begin{proof}
Let $\psi$ be a smooth function touching $f$ at $y$ from above.
Then, for each $i$ and every sufficiently small positive scalar $r$,
\begin{equation}
  \psi(y + r \mathbf{1}^i) - \psi(y) \ge f(y + r \mathbf{1}^i) - f(y) \ge 0.
\end{equation}
Dividing by $r$ and taking the limit as $r \downarrow 0$ yields $\partial_i \psi(y) \ge 0$.
The argument for a smooth function touching from below is similar.
\end{proof}

\begin{lemma}\label{lem:touch-gradient-sum}
Let $f : \mathbb{R}^n \to \mathbb{R}$ be translation equivariant.
If $\psi$ is a smooth function such that $f - \psi$ has a local extremum at $y$, then $\langle D \psi(y), \mathbf{1}\rangle = 1$.
\end{lemma}

\begin{proof}
Let
\begin{equation}
  g(r) = f(y + r \mathbf{1}) - \psi(y + r \mathbf{1}) = f(y) + r - \psi(y + r \mathbf{1}).
\end{equation}
Since $g$ has a local extremum at $r = 0$,
$0 = g'(0) = 1 - \langle D \psi(y), \mathbf{1}\rangle$.
\end{proof}

The next result, appearing in the proof of Theorem 7 in \cite{drenska2020prediction}, permits replacing a test function by a sequence of test functions whose Hessians annihilate the ones vector.

\begin{proposition}\label{prop:kernel-test-function}
Let $f : \mathbb{R}^n \to \mathbb{R}$ be upper semicontinuous and translation equivariant.
Let $\psi$ be a smooth function such that $f - \psi$ has a local maximum at $y$.
Then, for each positive integer $m$ there is a smooth and translation-equivariant function $\psi_m$ such that $f - \psi_m$ has a local maximum at points $y_m$ with
\begin{equation}
  y_m \to y, \quad f(y_m) \to f(y), \quad D \psi_m(y_m) \to D \psi(y),
\end{equation}
and
\begin{equation}
  D^2 \psi_m(y_m) \preceq D^2 \psi(y) + I/m.
\end{equation}
\end{proposition}

\begin{definition}
Let $(V^\delta)_{\delta > 0}$ be a family of locally uniformly bounded scalar functions.
Its upper and lower half-relaxed limits are
\begin{equation}
  \overline{V}(y_0) = \limsup_{\substack{y \to y_0 \\ \delta \downarrow 0}} V^\delta(y) \quad\textnormal{and}\quad
    \underline{V}(y_0) = \liminf_{\substack{y \to y_0 \\ \delta \downarrow 0}} V^\delta(y).
\end{equation}
\end{definition}

The next result is well known and used in convergence proofs to argue that a test function which touches an upper (resp., lower) half-relaxed limit from above (resp., below) also touches the approximations from which the half-relaxed limits are constructed.
It is a slight variant of Lemma A.3 of \cite{barles1987discontinuous}; the proof is unchanged.

\begin{proposition}\label{prop:touching-sequence}
Let $\mathcal{N} \subset \mathbb{R}^n$ be open and $(V^\delta)_{\delta > 0}$ be a family of locally uniformly bounded upper semicontinuous scalar functions on $\mathcal{N}$.
If $\psi$ is a continuous scalar function such that $\overline{V} - \psi$ has a strict local maximum at $y \in \mathcal{N}$, there exists a constant $r > 0$ and sequences $\delta_n \downarrow 0$ and $y_n \to y$ such that $\operatorname{cl}(B_r(y)) \subset \mathcal{N}$ and
\begin{equation}
  y_n \in \argmax_{y' \in \operatorname{cl}(B_r(y))} \{V^{\delta_n}(y') - \psi(y')\} \quad\textnormal{and}\quad
    V^{\delta_n}(y_n) \to \overline{V}(y).
\end{equation}
\end{proposition}

The next lemma adapts Proposition~\ref{prop:touching-sequence} to test functions with corrections of order $\delta$, as in Evans' perturbed test function method \cite{evans1989perturbed}.
The adaptation relies on the monotonicity of the one-round operator.
In the small- and fixed-cost convergence proofs below, the corrections are chosen so that the limiting consistency equation is independent of the expert index.

\begin{lemma}\label{lem:corrected-touch}
Fix a vector $\zeta$ and define
\begin{equation}
  V^\delta(y) = \max_i \{U_i^\delta(y) - \delta \zeta_i\}.
\end{equation}
Let $\psi$ be a continuous function such that $\overline{V} - \psi$ has a strict local maximum at $y$ relative to an affine space $\mathcal{S}$ containing $y$.
Let $\pi_{\mathcal{S}}$ denote orthogonal projection onto $\mathcal{S}$.
Assume there exists an open neighborhood $\mathcal{N}$ of $y$ such that, for every $\delta$,
\begin{equation}\label{eq:projection-invariance}
  V^\delta - \psi = (V^\delta - \psi) \circ \pi_{\mathcal{S}} \textnormal{ on } \mathcal{N}.
\end{equation}
Then there are sequences $(\delta_n, y_n) \to(0, y)$ and an index $i$ such that $V^{\delta_n}(y_n) \to \overline{V}(y)$ and
\begin{equation}\label{eq:corrected-touch-inequality}
  \frac{U_i^{\delta_n}(y_n) - \varphi(y_n)}{1 - \delta_n} + \frac{ \Psi_i^n(y_n) - (Q^{\delta_n}
    \Psi^n)_i(y_n) }{\delta_n} \le 0,
\end{equation}
where $\Psi^n$ is the perturbed test function with components $\Psi_j^n = \psi + \delta_n \zeta_j$.
\end{lemma}

\begin{proof}
Let $x \in \mathcal{N}$ and consider sequences $\delta_n \downarrow 0$ and $x_n \to x$.
For $n$ sufficiently large, $x_n \in \mathcal{N}$ and hence, by \eqref{eq:projection-invariance},
\begin{equation}
  V^{\delta_n}(x_n) - \psi(x_n) = V^{\delta_n}(\pi_{\mathcal{S}}(x_n)) - \psi(\pi_{\mathcal{S}}(x_n)).
\end{equation}
Therefore,
\begin{equation}
  \overline{V} - \psi \le(\overline{V} - \psi) \circ \pi_{\mathcal{S}} \textnormal{ on } \mathcal{N}.
\end{equation}
It follows that $\overline{V} - \psi_{\mathcal{S}}$ has a strict local maximum at $y$, where
\begin{equation}
  \psi_{\mathcal{S}}(y') = \psi(y') + \lVert y' - \pi_{\mathcal{S}}(y')\rVert_2^2.
\end{equation}
Apply Proposition~\ref{prop:touching-sequence} to $V^\delta$ and $\psi_{\mathcal{S}}$ on $\mathcal{N}$ to obtain $r > 0$ and a maximizing sequence $(\delta_n, y_n)$.
The projection of the ball $\operatorname{cl}(B_r(y))$ onto $\mathcal{S}$ is contained in the ball itself.
To see this, note that for any $y'$ in the ball, the Pythagorean theorem gives
\begin{equation}
  \lVert y - \pi_{\mathcal{S}}(y')\rVert_2^2 \le \lVert y - \pi_{\mathcal{S}}(y')\rVert_2^2 +
    \lVert\pi_{\mathcal{S}}(y') - y'\rVert_2^2 = \lVert y - y'\rVert_2^2 \le r^2.
\end{equation}
Therefore, for any $y'$ in the ball,
\begin{multline}
  V^{\delta_n}(y_n) - \psi(y_n) \ge V^{\delta_n}(y_n) - \psi_{\mathcal{S}}(y_n) \ge
      V^{\delta_n}(\pi_{\mathcal{S}}(y')) - \psi_{\mathcal{S}}(\pi_{\mathcal{S}}(y')) \\
  = V^{\delta_n}(\pi_{\mathcal{S}}(y')) - \psi(\pi_{\mathcal{S}}(y')) = V^{\delta_n}(y') - \psi(y')
\end{multline}
and hence $y_n$ maximizes $V^{\delta_n} - \psi$ on the ball.

Let $i_n$ be a maximizing index in the definition of $V^{\delta_n}(y_n)$.
Passing to a subsequence if necessary, assume $i_n = i$ is independent of $n$.
For every $j$ and every $y' \in \operatorname{cl}(B_r(y))$,
\begin{equation}
  U_j^{\delta_n}(y') \le \Psi_j^n(y') + U_i^{\delta_n}(y_n) - \Psi_i^n(y_n).
\end{equation}
Hence, for sufficiently large $n$, Lemma~\ref{lem:scaled-one-round-operator-monotonicity} and the definition of the one-round operator yield
\begin{equation}
  (Q^{\delta_n} U^{\delta_n})(y_n) \le(Q^{\delta_n} \Psi^n)(y_n) + (U_i^{\delta_n}(y_n) - \Psi_i^n(y_n))
    \mathbf{1}.
\end{equation}
Substitution into \eqref{eq:scaled-dpp} gives \eqref{eq:corrected-touch-inequality}.
\end{proof}

The next result is well known and used to ensure local uniform convergence \cite{barles1991convergence}.

\begin{proposition}\label{prop:half-relaxed-limits-local-uniform-convergence}
Let $(V^\delta)_{\delta > 0}$ be a family of locally uniformly bounded scalar functions.
If its upper and lower half-relaxed limits coincide everywhere, their common value $V$ is continuous and $V^\delta \xrightarrow{\textnormal{loc. unif.}} V$ as $\delta \downarrow 0$.
\end{proposition}

\subsection{Consistency and passage to the limit}

\begin{theorem}
In the small-cost regime, $U_i^\delta \xrightarrow{\textnormal{loc. unif.}} U^{\mathrm{SC}}$ as $\delta \downarrow 0$ for each $i$, where $U^{\mathrm{SC}}$ is the unique viscosity solution of \eqref{eq:gs-pde2} among functions of at most linear growth.
\end{theorem}

\begin{proof}
By Lemma~\ref{lem:pde2-stability}, $\overline{U}$ and $\underline{U}$ are of at most linear growth.
Moreover, \eqref{eq:scaled-component-bound} implies that all components of $\overline{U}$ coincide with one another, and likewise for $\underline{U}$.
It will be shown that $\overline{U}_1$ and $\underline{U}_1$ are a subsolution and supersolution.
In this case, Proposition~\ref{prop:gs-pde2-comparison} implies that they coincide everywhere and the result follows by Proposition~\ref{prop:half-relaxed-limits-local-uniform-convergence}.

Let $\psi$ be a smooth function such that $\overline{U}_1 - \psi$ has a local maximum at $y$.
For brevity, let $p = D \psi(y)$, and $A = D^2 \psi(y)$.
Invoke Proposition~\ref{prop:kernel-test-function} on the upper semicontinuous function $\overline{U}_1$ and test function $\psi$ to obtain translation-equivariant test functions $\psi_m$ with touching points $y_m$.
Motivated by Remark~\ref{rem:pde2-correction}, let
\begin{equation}
  V^\delta(y') = \max_i \{U_i^\delta(y') - \delta \zeta_i\} \quad\textnormal{where}\quad \zeta_i =
    \gamma\biggl(\frac{1}{d} - p_i\biggr).
\end{equation}
Since the correction vanishes as $\delta \downarrow 0$, the upper half-relaxed limit of $V^\delta$ is $\overline{U}_1$.

Let $\mathcal{S}_m = y_m + \mathbf{1}^\perp$ and define
\begin{equation}
  \tilde{\psi}_m(y') = \psi_m(y') + \lVert\pi_{\mathcal{S}_m}(y') - y_m\rVert_2^4.
\end{equation}
The function $\tilde{\psi}_m$ is translation equivariant, has the same first two derivatives as $\psi_m$ at $y_m$, and makes the contact strict on $\mathcal{S}_m$.
Translation equivariance of $V^\delta$ and $\tilde{\psi}_m$ gives \eqref{eq:projection-invariance} for $\mathcal{S} = \mathcal{S}_m$.
Lemma~\ref{lem:corrected-touch} applied to $\tilde{\psi}_m$ with $\mathcal{S} = \mathcal{S}_m$ then gives a maximizing sequence $(\delta_{m n}, y_{m n}) \to(0, y_m)$ and a maximizing expert $i_m$.

Passing to a subsequence if necessary, assume $i_m = i$ is independent of $m$.
Let $A_{m n} = D^2 \tilde{\psi}_m(y_{m n})$ and $A_m = D^2 \psi_m(y_m)$.
By continuity, $A_{m n} \to A_m$ as $n \to \infty$, and the choice of $\psi_m$ from Proposition~\ref{prop:kernel-test-function} ensures $A_m \preceq A + I/m$.
Let $\Psi_j^{m n} = \tilde{\psi}_m + \delta_{m n} \zeta_j$.
If
\begin{equation}\label{eq:pde2-consistency-limit}
  \frac{\Psi_i^{m n}(y_{m n}) - (Q^{\delta_{m n}} \Psi^{m n})_i(y_{m n})}{\delta_{m n}} =
    \mathcal{L}_\gamma(p, A_{m n}) - r_{m n}
\end{equation}
where
\begin{equation}
  \lim_{m \to \infty} \lim_{n \to \infty} r_{m n} = 0,
\end{equation}
then, taking $n \to \infty$, \eqref{eq:corrected-touch-inequality} and degenerate ellipticity yield
\begin{equation}
  \overline{U}_1(y_m) - \varphi(y_m) + \mathcal{L}_\gamma(p, A + I/m) \le \lim_{n \to \infty} r_{m n}.
\end{equation}
The desired subsolution inequality follows as $m \to \infty$.

The supersolution case is symmetric: start with a smooth function $\psi$ such that $\underline{U}_1 - \psi$ has a local minimum, invoke a lower semicontinuous analogue of Proposition~\ref{prop:kernel-test-function} to pass to test functions $\psi_m$ whose Hessians annihilate the ones vector at touching points $y_m \to y$, replace the maximum in the definition of $V^\delta$ by a minimum, define $\tilde{\psi}_m$ by subtracting the same quartic from $\psi_m$, invoke the lower semicontinuous analogue of Lemma~\ref{lem:corrected-touch} with $\tilde{\psi}_m$ and $\mathcal{S} = \mathcal{S}_m$, apply \eqref{eq:pde2-consistency-limit}, and conclude by taking limits.

It remains to establish \eqref{eq:pde2-consistency-limit}.
Let $p_{m n} = D \tilde{\psi}_m(y_{m n})$ and $p_m = D \psi_m(y_m)$.
By continuity, $p_{m n} \to p_m$ as $n \to \infty$.
Moreover, $p_m \to p$.
By Lemmas~\ref{lem:touch-gradient-nonnegative} and \ref{lem:touch-gradient-sum}, each $p_{m n}$ is a probability vector.
Let $\varepsilon_{m n} = \sqrt{\delta_{m n}}$.
A Taylor expansion yields
\begin{equation}
  \Psi_j^{m n}(y_{m n} + \varepsilon_{m n} \mathbf{1}^K) = \tilde{\psi}_m(y_{m n}) + \varepsilon_{m n}
      \langle p_{m n}, \mathbf{1}^K\rangle
  + \, \delta_{m n} \zeta_j + \frac{1}{2} \delta_{m n} \langle\mathbf{1}^K, A_{m n} \mathbf{1}^K\rangle
      + o(\delta_{m n}).
\end{equation}
It follows that
\begin{multline}
  (Q^{\delta_{m n}} \Psi^{m n})_i(y_{m n}) - \Psi_i^{m n}(y_{m n}) + o(\delta_{m n})
  = \varepsilon_{m n} \max_{b \in \Delta 2^{[d]}} \min_j \sum_K b(K)\biggl(\\
  \langle p_{m n}, \mathbf{1}^K\rangle - [j \in K] + \varepsilon_{m n} \eta_j^i + \frac{1}{2}
      \varepsilon_{m n} \langle\mathbf{1}^K, A_{m n} \mathbf{1}^K\rangle\biggr)
\end{multline}
where $\eta^i$ is defined by \eqref{eq:eta-definition}.
An argument identical to the one in Section~\ref{sec:small-cost-scaling} employing approximately balanced adversaries and Lemma~\ref{lem:convex-conjugate} yields
\begin{equation}\label{eq:pde2-pre-consistency}
  (Q^{\delta_{m n}} \Psi^{m n})_i(y_{m n}) - \Psi_i^{m n}(y_{m n}) + o(\delta_{m n})
  = \delta_{m n} \langle p_{m n}, \eta^i\rangle + \frac{1}{2} \delta_{m n} \max_{K \subset [d]}
      \langle\mathbf{1}^K, A_{m n} \mathbf{1}^K\rangle.
\end{equation}
Since
\begin{equation}
  \langle p_{m n}, \eta^i\rangle = \gamma(1 - \langle p_{m n}, p\rangle + \langle p - p_{m n},
    \mathbf{1}^i\rangle),
\end{equation}
it follows that
\begin{equation}
  \langle p_{m n}, \eta^i\rangle - \gamma(1 - \lVert p\rVert_2^2) = \gamma \langle p - p_{m n}, \mathbf{1}^i
    + p\rangle.
\end{equation}
Therefore,
\begin{equation}
  \lim_{m \to \infty} \lim_{n \to \infty}(\langle p_{m n}, \eta^i\rangle - \gamma(1 - \lVert p\rVert_2^2)) = 0.
\end{equation}
Combining this with \eqref{eq:pde2-pre-consistency} establishes \eqref{eq:pde2-consistency-limit}.
\end{proof}

\begin{theorem}\label{thm:gs-fixed-cost-convergence}
In the fixed-cost regime, $U_i^\delta \xrightarrow{\textnormal{loc. unif.}} U^{\mathrm{FC}}$ as $\delta \downarrow 0$ for each $i$, where $U^{\mathrm{FC}}$ is the unique viscosity solution of \eqref{eq:gs-fixed-cost-pde} among functions of at most linear growth.
\end{theorem}

\begin{proof}
By Corollary~\ref{cor:qvi-stability}, $\overline{U}$ and $\underline{U}$ are of at most linear growth.
Moreover, \eqref{eq:scaled-component-bound} implies that all components of $\overline{U}$ coincide with one another, and likewise for $\underline{U}$.
It will be shown that $\overline{U}_1$ and $\underline{U}_1$ are a subsolution and supersolution.
In this case, Proposition~\ref{prop:gs-fixed-cost-comparison} implies that they coincide everywhere and the result follows by Proposition~\ref{prop:half-relaxed-limits-local-uniform-convergence}.

Let $\psi$ be a smooth function such that $\overline{U}_1 - \psi$ has a local maximum at $y$.
For brevity, let $p = D \psi(y)$.
By Lemma~\ref{lem:fixed-cost-additive-eigenvalue}, there is a vector $\zeta$ such that
\begin{equation}
  \mathsfit{T}_\gamma^p \zeta = \zeta + \lambda_\gamma(p) \mathbf{1}.
\end{equation}
Let
\begin{equation}
  V^\delta(y') = \max_i \{U_i^\delta(y') - \delta \zeta_i\}.
\end{equation}
Since the correction vanishes as $\delta \downarrow 0$, the upper half-relaxed limit of $V^\delta$ is $\overline{U}_1$.
W.l.o.g., assume the maximum of $\overline{U}_1 - \psi$ at $y$ is strict and apply Lemma~\ref{lem:corrected-touch} with $\mathcal{S} = \mathbb{R}^d$ to obtain a maximizing sequence $(\delta_n, y_n) \to(0, y)$ and a fixed maximizing expert $i$.
Set $\Psi_j^n = \psi + \delta_n \zeta_j$.
Let $p_n = D \psi(y_n)$.
By continuity, $p_n \to p$.
Consequently,
\begin{equation}
  \lVert\mathsfit{T}_\gamma^{p_n} \zeta - \mathsfit{T}_\gamma^p \zeta\rVert_\infty \le \lVert p_n -
    p\rVert_1 = o(1).
\end{equation}
Along with the Taylor expansion
\begin{equation}
  \Psi_j^n(y_n + \delta_n \mathbf{1}^K) = \psi(y_n) + \delta_n \langle p_n, \mathbf{1}^K\rangle + \delta_n
    \zeta_j + o(\delta_n),
\end{equation}
this implies
\begin{equation}\label{eq:fixed-cost-consistency-limit}
  \frac{(Q^{\delta_n} \Psi^n)_i(y_n) - \Psi_i^n(y_n)}{\delta_n} = (\mathsfit{T}_\gamma^{p_n} \zeta)_i -
    \zeta_i + o(1) = \lambda_\gamma(p) + o(1).
\end{equation}
Substituting the above into \eqref{eq:corrected-touch-inequality} and taking $n \to \infty$ yields the desired subsolution inequality:
\begin{equation}
  \overline{U}_1(y) - \varphi(y) - \lambda_\gamma(D \psi(y)) \le 0.
\end{equation}

The supersolution case is symmetric: start with a smooth function $\psi$ such that $\underline{U}_1 - \psi$ has a local minimum, choose an additive eigenvector associated with $p = D \psi(y)$, replace the maximum in the definition of $V^\delta$ by a minimum, invoke a lower semicontinuous analogue of Lemma~\ref{lem:corrected-touch}, apply \eqref{eq:fixed-cost-consistency-limit}, and conclude by taking limits.
\end{proof}

\begin{theorem}\label{thm:gs-qvi-convergence}
In the large-cost regime, if $\gamma > 0$, $U^\delta \xrightarrow{\textnormal{loc. unif.}} U^{\mathrm{LC}}$ as $\delta \downarrow 0$, where $U^{\mathrm{LC}}$ is the unique viscosity solution of \eqref{eq:gs-qvi} among functions of at most linear growth.
\end{theorem}

\begin{proof}
By Corollary~\ref{cor:qvi-stability}, $\overline{U}$ and $\underline{U}$ are of at most linear growth.
It will be shown that $\overline{U}$ and $\underline{U}$ are a subsolution and supersolution.
In this case, Proposition~\ref{prop:gs-qvi-comparison} implies that they coincide everywhere and the result follows by Proposition~\ref{prop:half-relaxed-limits-local-uniform-convergence}.

Choosing the learner's switching branch ($j \ne i$) in the scaled DPP \eqref{eq:scaled-dpp} yields
\begin{equation}
  U_i^\delta \le \delta \varphi + (1 - \delta)(U_j^\delta + \delta + \gamma) = U_j^\delta + \gamma + O(\delta).
\end{equation}
Passing to half-relaxed limits gives
\begin{equation}
  \overline{U}_i \le \overline{U}_j + \gamma.
\end{equation}
Taking minimums over $j \ne i$ on both sides and rearranging yields the switching branch of the subsolution inequality:
\begin{equation}
  \overline{U}_i - \mathcal{M}_i \overline{U} \le 0.
\end{equation}
Choosing the learner's continuation branch ($j = i$) in the scaled DPP \eqref{eq:scaled-dpp} yields
\begin{equation}
  U_i^\delta(y) \le \delta \varphi(y) + (1 - \delta) \max_{K \subset [d]} \{U_i^\delta(y + \delta
    \mathbf{1}^K) - \delta [i \in K]\}.
\end{equation}
By coordinatewise monotonicity and translation equivariance, the maximum is attained at $K = [d] \backslash \{i\}$.
Since $\mathbf{1}^{[d] \backslash \{i\}} = \mathbf{1} - \mathbf{1}^i$, translation equivariance yields
\begin{equation}
  U_i^\delta(y) \le \delta \varphi(y) + (1 - \delta)(U_i^\delta(y - \delta \mathbf{1}^i) + \delta).
\end{equation}
Next, fix a particular $y$ and let $\psi$ be a smooth function such that $\overline{U}_i - \psi$ has a local maximum at $y$.
W.l.o.g., assume this maximum is strict.
Invoke Proposition~\ref{prop:touching-sequence} with $V^\delta = U_i^\delta$ to obtain a maximizing sequence $(\delta_n, y_n) \to(0, y)$.
For $n$ sufficiently large,
\begin{equation}
  U_i^{\delta_n}(y_n) \le \delta_n \varphi(y_n) + (1 - \delta_n)(U_i^{\delta_n}(y_n) + \psi(y_n - \delta_n
    \mathbf{1}^i) - \psi(y_n) + \delta_n).
\end{equation}
Rearranging, dividing by $\delta_n$, and passing to the limit yields the continuation branch of the subsolution inequality:
\begin{equation}
  \overline{U}_i(y) - \varphi(y) - \mathcal{H}_i(D_y \psi(y)) = \overline{U}_i(y) - \varphi(y) - 1 +
    \partial_i \psi(y) \le 0.
\end{equation}
Therefore, both branches of the subsolution inequality hold for $\overline{U}$.

For the supersolution inequality, only one branch needs to hold.
Therefore, proceed by assuming the switching branch fails in order to establish the other.
That is, suppose that for some $y$,
\begin{equation}
  \underline{U}_i(y) < (\mathcal{M}_i \underline{U})(y) = \min_{j \ne i} \underline{U}_j(y) + \gamma.
\end{equation}
Let $\psi$ be a smooth function such that $\underline{U}_i - \psi$ has a local minimum at $y$.
W.l.o.g., assume this minimum is strict.
A lower half-relaxed limit analogue of Proposition~\ref{prop:touching-sequence} yields a minimizing sequence $(\delta_n, y_n) \to(0, y)$.
By the lower half-relaxed limit definition, there is a positive scalar $\varepsilon$ such that for sufficiently large $n$,
\begin{equation}
  U_i^{\delta_n}(y_n) + \varepsilon \le \min_{j \ne i} U_j^{\delta_n}(y_n) + \gamma.
\end{equation}
By coordinatewise monotonicity and translation equivariance, for all $K \subset [d]$,
\begin{equation}
  U_j^{\delta_n}(y_n + \delta_n \mathbf{1}^K) - \delta_n [j \in K] + \gamma - (U_i^{\delta_n}(y_n + \delta_n
    \mathbf{1}^K) - \delta_n [i \in K]) \ge \varepsilon - 2 \delta_n.
\end{equation}
Since the right-hand side of the above is eventually positive, continuation is eventually optimal in the scaled DPP \eqref{eq:scaled-dpp} evaluated along the minimizing sequence:
\begin{equation}
  U_i^{\delta_n}(y_n) = \delta_n \varphi(y_n) + (1 - \delta_n) \max_{K \subset[d]} \{U_i^{\delta_n}(y_n +
    \delta_n \mathbf{1}^K) - \delta_n [i \in K]\}.
\end{equation}
The remainder is analogous to establishing the continuation branch of the subsolution inequality: substitute the maximizer $K = [d] \backslash i$, use the minimizing sequence to obtain an inequality involving $\psi$, divide by $\delta_n$, and take limits.
\end{proof}

Next, analogous convergence results for finite-horizon games are summarized.
Recall that $W_i^\delta(s, \cdot)$ is not well defined off the time grid $s = 0, \delta, 2 \delta, \ldots$
As such, for finite-horizon games, local uniform convergence is understood along time grids.
That is, for scalar functions $V^\delta$ and $V$ of time and space, $V^\delta \xrightarrow{\textnormal{loc. unif.}} V$ means that for every $S > 0$ and compact $K \subset \mathbb{R}^d$,
\begin{equation}
  \lim_{\delta \downarrow 0} \sup \{\lvert V^\delta(s, y) - V(s, y)\rvert : s \in [0, S] \cap \{0, \delta,
    2\delta, \ldots\} \textnormal{ and } y \in K\} = 0.
\end{equation}

\begin{theorem}\label{thm:fh-small-cost-convergence}
In the small-cost regime, $W_i^\delta \xrightarrow{\textnormal{loc. unif.}} W^{\mathrm{SC}}$ as $\delta \downarrow 0$ for each $i$, where $W^{\mathrm{SC}}$ is the unique viscosity solution of \eqref{eq:fh-pde2} among functions of at most linear growth.
\end{theorem}

\begin{theorem}\label{thm:fh-fixed-cost-convergence}
In the fixed-cost regime, $W_i^\delta \xrightarrow{\textnormal{loc. unif.}} W^{\mathrm{FC}}$ as $\delta \downarrow 0$ for each $i$, where $W^{\mathrm{FC}}$ is the unique viscosity solution of \eqref{eq:fh-fixed-cost-pde} among functions of at most linear growth.
\end{theorem}

\begin{theorem}\label{thm:fh-qvi-convergence}
In the large-cost regime, if $\gamma > 0$, $W^\delta \xrightarrow{\textnormal{loc. unif.}} W^{\mathrm{LC}}$ as $\delta \downarrow 0$, where $W^{\mathrm{LC}}$ is the unique viscosity solution of \eqref{eq:fh-qvi} among functions of at most linear growth.
\end{theorem}

\begin{addition}
The proofs follow the arguments for geometric stopping, with additional care required to establish convergence at the initial time.
In particular, in the small-cost regime, we establish the uniform estimate
\begin{equation}\label{eq:fh-initial-estimate}
  \lVert W_i^{\delta,\gamma}(s,\cdot)-\varphi\rVert_\infty
  \le 2C\sqrt{s}+\lvert\gamma\rvert s.
\end{equation}
The complete proofs are provided in Appendix~\ref{app:fh-convergence}.
\end{addition}

\section{\added{Fixed costs and the additive eigenvalue}}\label{sec:fixed-cost-hopf-formula-and-eigenvalue}

\subsection{\added{The finite-horizon Hopf formula}}

The eigenvalue $\lambda_\gamma$ appears in both \eqref{eq:gs-fixed-cost-pde} and \eqref{eq:fh-fixed-cost-pde}.
The latter is an evolutionary Hamilton--Jacobi equation with initial datum $\varphi$.
Consequently, when $\varphi$ is convex, its solution can be recovered by the Hopf formula \cite{hopf1965generalized} involving the convex dual of $\varphi$:
\begin{equation}
  \varphi^\star(p) = \sup_{y \in \mathbb{R}^d} \{\langle p, y\rangle - \varphi(y)\}.
\end{equation}

\begin{lemma}\label{lem:regret-convex-dual-domain}
Let $\partial \varphi(y)$ be the subdifferential of $\varphi$ at a point $y$.
Then
\begin{equation}
  \varphi^\star(p) = \begin{cases}
  0 & \textnormal{if } p \in \partial \varphi(\mathbf{0}) \\
  \infty & \textnormal{otherwise}.
\end{cases}
\end{equation}
\end{lemma}

\begin{proof}
Since $\varphi(\mathbf{0}) = 0$ by Fact~\ref{fact:homogeneous-implies-zero-at-the-origin}, the subdifferential at the origin can be written as
\begin{equation}\label{eq:regret-subgradient-at-zero}
  \partial \varphi(\mathbf{0}) = \{p \in \mathbb{R}^d : \langle p, y\rangle - \varphi(y) \le 0 \textnormal{ for
    all } y\}.
\end{equation}
Moreover,
\begin{equation}
  \varphi^\star(p) \ge \langle p, \mathbf{0}\rangle - \varphi(\mathbf{0}) = 0.
\end{equation}
If $p \in \partial \varphi(\mathbf{0})$, \eqref{eq:regret-subgradient-at-zero} implies the reverse inequality and hence $\varphi^\star(p) = 0$.
If $p \notin \partial \varphi(\mathbf{0})$, there exists a vector $x$ such that $\langle p, x\rangle - \varphi(x) > 0$.
For any positive scalar $r$,
\begin{equation}
  \varphi^\star(p) \ge \langle p, r x\rangle - \varphi(r x) = r(\langle p, x\rangle - \varphi(x)).
\end{equation}
Taking $r \to \infty$ yields $\varphi^\star(p) = \infty$.
\end{proof}

\begin{corollary}\label{cor:subgradient-at-zero-containment}
$\partial \varphi(\mathbf{0}) \subset \Delta [d]$.
\end{corollary}

\begin{proof}
By Lemma~\ref{lem:regret-convex-dual-domain}, it is sufficient to show that $\varphi^\star(p) = \infty$ whenever $p \notin \Delta[d]$.
To this end, let $r$ be a scalar.
By positive homogeneity and translation equivariance,
\begin{equation}
  \varphi^\star(p) \ge \langle p, r \mathbf{1}\rangle - \varphi(r \mathbf{1}) = r(\langle p,
    \mathbf{1}\rangle - 1).
\end{equation}
By coordinatewise monotonicity, for any index $i$,
\begin{equation}
  \varphi^\star(p) \ge \langle p, -\lvert r\rvert \mathbf{1}^i\rangle - \varphi(-\lvert r\rvert
    \mathbf{1}^i) \ge - \lvert r\rvert p_i.
\end{equation}
If $p \ge 0$ but its components do not sum to one, the first inequality gives the result by taking $r$ to positive or negative infinity based on the sign of $\langle p, \mathbf{1}\rangle - 1$.
Otherwise, some component $p_i$ is negative, and the second inequality gives the result as $\lvert r\rvert \to \infty$.
\end{proof}

\begin{theorem}\label{thm:fh-fixed-cost-hopf-formula}
If $\varphi$ is convex, the fixed-cost limit of the finite-horizon game is
\begin{equation}\label{eq:fh-fixed-cost-hopf-formula}
  W^{\mathrm{FC}}(s, y) = \max_{p \in \partial \varphi(\mathbf{0})} \{\langle p, y\rangle + s \lambda_\gamma(p)\}.
\end{equation}
\end{theorem}

\begin{proof}
By Theorem~\ref{thm:fh-fixed-cost-convergence}, it suffices to characterize the unique viscosity solution of \eqref{eq:fh-fixed-cost-pde}.
The Hamiltonian is $-\lambda_\gamma$ and the initial datum is $\varphi$.
The former is continuous by Lemma~\ref{lem:fixed-cost-eigenvalue-lipschitz} while the latter is convex and, by the standing assumptions, uniformly Lipschitz.
Thus, the conditions of Theorem 3.1 of \cite{bardi1984hopf} are met, establishing the Hopf formula
\begin{equation}
  W^{\mathrm{FC}}(s, y) = \sup_{p \in \mathbb{R}^d} \{\langle p, y\rangle - \varphi^\star(p) + s
    \lambda_\gamma(p)\}.
\end{equation}
By Lemma~\ref{lem:regret-convex-dual-domain}, the supremum can be restricted to $\partial \varphi(\mathbf{0})$, on which $\varphi^\star$ is zero.
\end{proof}

\begin{addition}
The value is positively homogeneous jointly in time and space, even without convexity.
Indeed, for $r>0$, $r^{-1} W^{\mathrm{FC}}(rs,ry)$ solves \eqref{eq:fh-fixed-cost-pde} with the same initial datum, so uniqueness gives $W^{\mathrm{FC}}(rs,ry)=rW^{\mathrm{FC}}(s,y)$.

\subsection{A variational formula for geometric stopping}\label{sec:gs-simplex}

Suppose $\varphi$ is convex. By Corollary~\ref{cor:subgradient-at-zero-containment} and \eqref{eq:fh-fixed-cost-hopf-formula} at time zero,
$P=\partial\varphi(\mathbf{0})$ is a compact convex subset of $\Delta[d]$ and $\varphi(y)=\max_{r\in P}\langle r,y\rangle$.
We obtain the geometric value by iterating a maximization over this same set.
\begin{theorem}\label{thm:gs-simplex}
Fix $\gamma\in\mathbb R$, $0<h<1$ and $q=1-h$. On $P$ set $F_0=\lambda_\gamma$ and iterate
\begin{equation}\label{eq:gs-simplex-step}
 F_{n+1}(p)=h\lambda_\gamma(p)+q
 \max\left\{\sum_{\ell=1}^{d+1} a_\ell F_n(p_\ell):
   \ p=hr+q\sum_{\ell=1}^{d+1}a_\ell p_\ell,\quad
   r,p_\ell\in P,\quad a\in\Delta[d+1]\right\}.
\end{equation}
Set $V_{h,n}(y)=\max_{p\in P}\{\langle p,y\rangle+F_n(p)\}$. Then
\begin{equation}\label{eq:gs-simplex-bound}
 \boxed{\displaystyle U^{\mathrm{FC}}(y)=\sup_{0<h<1,\ n\ge0}V_{h,n}(y)},\qquad
 0\le U^{\mathrm{FC}}(y)-V_{h,n}(y)\le 2h+2q^n .
\end{equation}
In particular, the iteration starts at the finite-horizon value $W^{\mathrm{FC}}(1,y)$ and increases to within $2h$ of the geometric stopping value, uniformly in $y$.
\end{theorem}

\begin{proof}
The constraint is feasible by choosing every vector equal to $p$.
The operator in \eqref{eq:gs-simplex-step} preserves bounded upper semicontinuous functions. Indeed, the feasible sets are compact and any limit of feasible choices along $p^k\to p$ is feasible at $p$. Taking a convergent subsequence of maximizers gives the upper semicontinuity.
The operator is monotone and contracts the uniform norm by $q$.
The constant choice above gives $F_1\ge F_0$, so the iterates increase to a fixed point $F$ uniformly. They all lie between the extrema of $\lambda_\gamma$ on $P$, whose difference is at most $2$ by Lemma~\ref{lem:fixed-cost-eigenvalue-lipschitz}.
Thus $0\le F-F_n\le 2q^n$.

Write $V(y)=\max_{p\in P}(\langle p,y\rangle+F(p))$.
For any bounded upper semicontinuous intercept function, the directional derivative of such a maximum in direction $v$ is the maximum of $\langle p,v\rangle$ over its active slopes at $y$.
Indeed, each active slope gives a lower bound, and a convergent subsequence of maximizers at $y+tv$, $t\downarrow0$, gives the reverse bound since its limit is active at $y$.
Consequently at an upper contact every active slope equals the test gradient, by testing $v$ and $-v$.
At a lower contact the test gradient belongs to the convex hull of the active slopes by separation.

At an upper contact take the active slope $p$ and a maximizing decomposition in \eqref{eq:gs-simplex-step} for $F$. Then
\begin{equation}
 V(y)=h(\langle r,y\rangle+\lambda_\gamma(p))
       +q\sum_\ell a_\ell(\langle p_\ell,y\rangle+F(p_\ell))
 \le h(\varphi(y)+\lambda_\gamma(p))+q V(y).
\end{equation}
This is the subsolution inequality for \eqref{eq:gs-fixed-cost-pde}.
At a lower contact write the test gradient as $p=\sum_\ell a_\ell p_\ell$ using at most $d+1$ active slopes, by Carath\'eodory's theorem.
Choose $r$ with $\langle r,y\rangle=\varphi(y)$ and put $p'=hr+qp$.
Using this feasible decomposition at $p'$ gives
\begin{equation}
 V(y)\ge\langle p',y\rangle+F(p')
 \ge h(\varphi(y)+\lambda_\gamma(p'))+qV(y).
\end{equation}
Since $\lVert p'-p\rVert_1\le 2h$, $V+2h$ is a supersolution.
Both functions have at most linear growth. Proposition~\ref{prop:gs-fixed-cost-comparison} gives $V\le U^{\mathrm{FC}}\le V+2h$.
The uniform estimate on $F-F_n$ implies \eqref{eq:gs-simplex-bound}, and Theorem~\ref{thm:fh-fixed-cost-hopf-formula} identifies $V_{h,0}$.
\end{proof}

For later use, $V_{h,n}$ itself is a subsolution and $V_{h,n}+2h+2q^n/h$ is a supersolution.
In the upper-contact argument replace $F$ on the left by $F_n$ and use $F_n\le F_{n+1}$ before decomposing.
In the lower-contact argument use $F_n\ge F_{n+1}-2q^n$ at $p'$ and divide the resulting inequality by $h$.

\begin{corollary}\label{cor:fixed-cost-limit-at-tie}
If $\varphi$ is convex, then, for every $y\in\mathbb R^d$,
\begin{equation}
 W^{\mathrm{FC}}(1,y)\le U^{\mathrm{FC}}(y)\le\varphi(y)+W^{\mathrm{FC}}(1,\mathbf{0}).
\end{equation}
Both bounds are equal when all scores are tied.
\end{corollary}
\begin{proof}
The iterates start at $V_{h,0}=W^{\mathrm{FC}}(1,\cdot)$ and satisfy $F_n\le\max_P\lambda_\gamma=W^{\mathrm{FC}}(1,\mathbf0)$.
Take the supremum in \eqref{eq:gs-simplex-bound} and use translation equivariance at a tie.
\end{proof}
\end{addition}

\subsection{Characterizing the eigenvalue}\label{sec:characterizing-the-eigenvalue}

Fix $p \in \Delta [d]$ and consider the operator $\mathsfit{T}_\gamma^p$ defined in \eqref{eq:fixed-cost-operator}.
By the minimax theorem, its maximum and minimum can be interchanged.
As in Section~\ref{sec:small-cost-scaling}, the resulting maximum over the adversary can be replaced by a maximum over its marginals:
\begin{equation}
  (\mathsfit{T}_\gamma^p \zeta)_i = \min_{a \in \Delta [d]} \max_{q \in [0, 1]^d} \{\langle a, \zeta\rangle
    + \langle p - a, q\rangle + \gamma(1 - a_i)\}.
\end{equation}
The maximum above is attained at the vector $q$ with components $q_i = [p_i > a_i]$.
Moreover, for any vector $x$ whose components sum to zero,
\begin{equation}\label{eq:zero-sum-l1-identity}
  \lVert x\rVert_1 = 2 \sum_i \max \{x_i, 0\}.
\end{equation}
Substituting the maximizing $q$ and applying the above identity with $x = p - a$ yields
\begin{equation}\label{eq:fixed-cost-bellman-operator}
  (\mathsfit{T}_\gamma^p \zeta)_i = \min_{a \in \Delta [d]} \biggl\{\langle a, \zeta\rangle + \frac{1}{2}
    \lVert a - p\rVert_1 + \gamma(1 - a_i)\biggr\}.
\end{equation}
In this form, it is clear that $\mathsfit{T}_\gamma^p$ is a Bellman operator associated with an undiscounted MDP.
In state $i$, the action $a$ specifies the distribution of the next state and incurs the one-step cost
\begin{equation}\label{eq:fixed-cost-one-step-cost}
  \frac{1}{2} \lVert a - p\rVert_1 + \gamma(1 - a_i).
\end{equation}
An average-cost MDP is an undiscounted MDP whose objective is to minimize the long-run average of the one-step costs.
Under this criterion, the additive eigenvalue equation \eqref{eq:fixed-cost-eigenvalue-problem} is the corresponding Bellman equation, and $\lambda_\gamma(p)$ is the optimal long-run average cost \cite{puterman1994markov}.

For a Markov chain with transition matrix $P$ and stationary distribution $\pi$, the associated flow matrix is $F = \operatorname{diag}(\pi) P$ \cite{seabrook2023tutorial}.
Its $(i, j)$-th entry is the probability that, when the chain is stationary, it is in state $i$ at one time step and in state $j$ at the next.
Consequently, a flow matrix is nonnegative, has total mass one, and has equal row and column marginals because $F \mathbf{1} = \pi = F^\top \mathbf{1}$.
Accordingly, define the set of flows by
\begin{equation}
  \mathcal{F} = \{F \in \mathbb{R}^{d \times d} : F \ge 0, \langle\mathbf{1}, F \mathbf{1}\rangle = 1, F
    \mathbf{1} = F^\top \mathbf{1}\}.
\end{equation}
For $F \in \mathcal{F}$, let $\pi(F) = F \mathbf{1}$ denote the stationary distribution associated with $F$.
The quantity $\operatorname{tr}(F)$ is the stationary probability that the state remains unchanged over one step.
Let $\operatorname{TV}(\mu, \nu)$ denote the total variation distance between probability distributions $\mu$ and $\nu$.
If the measures are defined on a countable sample space $\Omega$, then
\begin{equation}
  \operatorname{TV}(\mu, \nu) = \frac{1}{2} \sum_{\omega \in \Omega} \lvert\mu(\omega) - \nu(\omega)\rvert.
\end{equation}
Nonnegative matrices with total mass one, such as elements of $\mathcal{F}$, can be interpreted as probability distributions on pairs $(i, j)$.
Under this interpretation, define $\mathcal{D}^p : \mathcal{F} \to \mathbb{R}$ by
\begin{equation}
  \mathcal{D}^p(F) = \operatorname{TV}(F, \pi(F) p^\top) = \frac{1}{2} \langle\mathbf{1}, \lvert F - \pi(F)
    p^\top\rvert \mathbf{1}\rangle
\end{equation}
where the absolute value is taken entrywise.
Further define
\begin{equation}
  \operatorname{cost}_\gamma^p(F) = \mathcal{D}^p(F) + \gamma(1 - \operatorname{tr}(F)).
\end{equation}
Note that $\operatorname{cost}_\gamma^p(F)$ is nothing other than the stationary average of the one-step cost \eqref{eq:fixed-cost-one-step-cost} with the flow $F$ determining the action $a$ for each state $i$ with positive stationary mass.
Indeed, given a flow $F$ and a stochastic matrix $P$ satisfying $F = \operatorname{diag}(\pi(F)) P$,
\begin{equation}\label{eq:fixed-cost-stationary-average-cost}
  \operatorname{cost}_\gamma^p(F) = \biggl\langle\pi(F), \frac{1}{2} \lvert P - \mathbf{1} p^\top\rvert
    \mathbf{1} + \gamma(\mathbf{1} - \operatorname{diag}(P))\biggr\rangle
\end{equation}
where $\operatorname{diag}(P)$ denotes the vector of diagonal entries of $P$.

\begin{lemma}\label{lem:fixed-cost-flow-representation}
For each $\gamma \in \mathbb{R}$ and $p \in \Delta [d]$, $\lambda_\gamma(p) = \min_{F \in \mathcal{F}} \operatorname{cost}_\gamma^p(F)$.
\end{lemma}

\begin{proof}
Fix a flow $F$ and let $P$ be a stochastic matrix satisfying $F = \operatorname{diag}(\pi(F)) P$.
The balance condition gives
\begin{equation}
  P^\top \pi(F) = F^\top \mathbf{1} = F \mathbf{1} = \pi(F),
\end{equation}
so $\pi(F)$ is stationary for $P$.
Let $\zeta$ be an additive eigenvector.
Since $P$ is stochastic, its $i$-th row is an admissible control for \eqref{eq:fixed-cost-bellman-operator}.
Substituting that row for $a$ gives an expression that bounds $\lambda_\gamma(p) + \zeta_i$ from above.
Collecting these bounds over $i$ gives
\begin{equation}\label{eq:fixed-cost-bellman-bound}
  \lambda_\gamma(p) \mathbf{1} + \zeta \le P \zeta + \frac{1}{2} \lvert P - \mathbf{1} p^\top\rvert
    \mathbf{1} + \gamma(\mathbf{1} - \operatorname{diag}(P)).
\end{equation}
Left-multiplying by $\pi(F)^\top$ and using the identities $\pi(F)^\top P = \pi(F)^\top$ and \eqref{eq:fixed-cost-stationary-average-cost} gives $\lambda_\gamma(p) \le \operatorname{cost}_\gamma^p(F)$.
Since the flow $F$ was arbitrary, this proves $\lambda_\gamma(p) \le \min_{F \in \mathcal{F}} \operatorname{cost}_\gamma^p(F)$.

For the reverse inequality, let $P$ be a stochastic matrix whose $i$-th row attains the minimum in \eqref{eq:fixed-cost-bellman-operator}.
Let $\pi$ be a stationary distribution of $P$ and set $F = \operatorname{diag}(\pi) P$.
Then $F$ is a flow and \eqref{eq:fixed-cost-bellman-bound} holds with equality because every row of $P$ minimizes the corresponding Bellman expression.
Left-multiplying by $\pi^\top$ and using stationarity as before proves the reverse inequality.
\end{proof}

\begin{remark}
By linearizing the entrywise absolute value in $\mathcal{D}^p$, the minimization in Lemma~\ref{lem:fixed-cost-flow-representation} can be written as a linear program.
This is the main advantage of optimizing over flows $F$.
By contrast, optimizing over $(P, \pi)$ introduces the nonlinear stationarity constraint $P^\top \pi = \pi$.
\end{remark}

The next three results establish that the flow representation admits explicit solutions in three regimes, with thresholds that depend only on $\gamma$.
These regimes have optimal flows corresponding to always switching, drawing an expert independently from $p$ each round, and never switching.
Table~\ref{fig:fixed-cost-optimal-flows} gives a summary.

\begin{table}[htbp]
\centering
\begin{tabularx}{\linewidth}{@{}cXX@{}}
\toprule
 & \textbf{Optimal flow} $F$ & \textbf{Intuition} \\
\midrule
$\gamma \le -\frac{3}{2}$ & Minimizes $\mathcal{D}^p$ subject to $\operatorname{tr}=0$ & Always switch to collect the subsidy \\
\midrule
$-\frac{1}{2} \le \gamma \le +\frac{1}{2}$ & $p p^\top$ & Set $P=\mathbf{1} p^\top$ in \eqref{eq:fixed-cost-stationary-average-cost} to avoid the relatively large distributional cost \\
\midrule
$+1 \le \gamma$ & $\mathbf{1}^i(\mathbf{1}^i)^\top$ where $p_i=\lVert p\rVert_\infty$ & Never switch to avoid the high cost \\
\bottomrule
\end{tabularx}
\caption{Optimal flows in three explicit regimes.}\label{fig:fixed-cost-optimal-flows}
\end{table}

\begin{lemma}\label{lem:fixed-cost-always-switch-regime}
Fix $p \in \Delta [d]$ and let $F^{\mathrm{opt}}$ be a minimizer of $\mathcal{D}^p$ among all flows with trace zero.
Then, $\mathcal{D}^p(F^{\mathrm{opt}}) \le 1/2$.
Moreover, if $\gamma \le -3/2$, then
\begin{equation}\label{eq:fixed-cost-always-switch-regime}
  \lambda_\gamma(p) = \operatorname{cost}_\gamma^p(F^{\mathrm{opt}}) \le \frac{1}{2} + \gamma.
\end{equation}
\end{lemma}

\begin{proof}
Choose $i$ such that $p_i < 1$ and let $q_i = 0$ and $q_j = p_j/(1 - p_i)$ for each $j \ne i$.
It follows that $\langle q, \mathbf{1}\rangle = 1$.
Define the flow $F$ by
\begin{equation}
  2 F = \mathbf{1}^i q^\top + q(\mathbf{1}^i)^\top.
\end{equation}
A direct computation reveals that
\begin{equation}
  2(F - \pi(F) p^\top) = p_i \mathbf{1}^i q^\top + (1 - p_i) q(\mathbf{1}^i)^\top - p_i
    \mathbf{1}^i(\mathbf{1}^i)^\top - (1 - p_i) q q^\top.
\end{equation}
The four matrices $\mathbf{1}^i q^\top$, $q(\mathbf{1}^i)^\top$, $\mathbf{1}^i(\mathbf{1}^i)^\top$, and $q q^\top$ have disjoint supports.
Moreover, they each have entries summing to one.
Therefore,
\begin{equation}
  4 \mathcal{D}^p(F) = p_i + (1 - p_i) + p_i + (1 - p_i) = 2.
\end{equation}
Since $\operatorname{tr}(F) = 0$, this establishes $\mathcal{D}^p(F^{\mathrm{opt}}) \le 1/2$ and hence the rightmost inequality in \eqref{eq:fixed-cost-always-switch-regime}.

To establish the leftmost equality in \eqref{eq:fixed-cost-always-switch-regime}, suppose $\gamma \le -3/2$ and fix an arbitrary flow $F$.
If $\operatorname{tr}(F) = 1$, then
\begin{equation}
  \operatorname{cost}_\gamma^p(F) = \mathcal{D}^p(F) \ge 0 \ge \operatorname{cost}_\gamma^p(F^{\mathrm{opt}}).
\end{equation}
Suppose now that $\operatorname{tr}(F) < 1$.
Define a new flow $F'$ by zeroing the diagonal of $F$ and normalizing the result.
That is,
\begin{equation}
  (1 - \operatorname{tr}(F)) F' = F - \operatorname{diag}(\operatorname{diag}(F)).
\end{equation}
Here, the inner $\operatorname{diag}$ in $\operatorname{diag}(\operatorname{diag}(\cdot))$ extracts the diagonal as a vector while the outer $\operatorname{diag}$ forms the diagonal matrix with that vector.
By construction, $\operatorname{tr}(F') = 0$.
Moreover,
\begin{equation}
  (1 - \operatorname{tr}(F)) \pi(F') = \pi(F) - \operatorname{diag}(F).
\end{equation}
Since $F^{\mathrm{opt}}$ minimizes $\mathcal{D}^p$ among trace-zero flows, the triangle inequality gives
\begin{multline}
  (1 - \operatorname{tr}(F)) \mathcal{D}^p(F^{\mathrm{opt}})
  \le(1 - \operatorname{tr}(F)) \mathcal{D}^p(F')
  \le \mathcal{D}^p(F) + \frac{1}{2} \sum_{i, j} \lvert F_{i i} [i = j] - F_{i i} p_j\rvert \\
  = \mathcal{D}^p(F) + \sum_i F_{i i}(1 - p_i) \le \mathcal{D}^p(F) + \operatorname{tr}(F).
\end{multline}
Therefore,
\begin{equation}
  \begin{aligned}
    \operatorname{cost}_\gamma^p(F) & \ge(1 - \operatorname{tr}(F)) \mathcal{D}^p(F^{\mathrm{opt}}) -
      \operatorname{tr}(F) + \gamma(1 - \operatorname{tr}(F)) \\
    & = \mathcal{D}^p(F^{\mathrm{opt}}) + \gamma + \operatorname{tr}(F)(- \mathcal{D}^p(F^{\mathrm{opt}}) -
      1 - \gamma) \ge \operatorname{cost}_\gamma^p(F^{\mathrm{opt}}).
  \end{aligned}\qedhere
\end{equation}
\end{proof}

\begin{lemma}\label{lem:fixed-cost-product-regime}
Fix $p \in \Delta [d]$.
Then,
\begin{equation}
  \operatorname{cost}_\gamma^p(p p^\top) = \gamma(1 - \lVert p\rVert_2^2).
\end{equation}
Moreover, if $\lvert\gamma\rvert \le 1/2$, the value of $\lambda_\gamma(p)$ coincides with the above.
\end{lemma}

\begin{proof}
It is well known that total variation is nonexpansive under pushforward \cite{canonne2022topics}.
Specifically, for any probability distributions $\mu$ and $\nu$ on a countable set $\Omega$ and any map $f$ from $\Omega$,
\begin{equation}
  \operatorname{TV}(\mu, \nu) \ge \operatorname{TV}(\mu \circ f^{-1}, \nu \circ f^{-1}).
\end{equation}
Take $f(i, j) = j$.
The pushforwards of $F$ and $\pi(F) p^\top$ are $\pi(F)$ and $p$, respectively.
Therefore,
\begin{equation}\label{eq:fixed-cost-tv-marginal-bound}
  2 \mathcal{D}^p(F) \ge \lVert\pi(F) - p\rVert_1.
\end{equation}
Next, take $f(i, j) = [i = j]$.
The pushforwards of $F$ and $\pi(F) p^\top$ assign probabilities $\operatorname{tr}(F)$ and $\langle\pi(F), p\rangle$ to one, respectively.
Therefore,
\begin{equation}\label{eq:fixed-cost-tv-diagonal-bound}
  \mathcal{D}^p(F) \ge \lvert\operatorname{tr}(F) - \langle\pi(F), p\rangle\rvert.
\end{equation}
Note that for any vector $x$ whose components sum to zero,
\begin{equation}
  \lvert\langle x, p\rangle\rvert \le \sum_i \max \{x_i, 0\}.
\end{equation}
Setting $x = \pi(F) - p$ in the above and invoking \eqref{eq:zero-sum-l1-identity} yields
\begin{equation}\label{eq:fixed-cost-inner-product-bound}
  2 \lvert\langle\pi(F), p\rangle - \lVert p\rVert_2^2\rvert \le \lVert\pi(F) - p\rVert_1.
\end{equation}
Let $r = \lVert p\rVert_2^2$.
Combining \eqref{eq:fixed-cost-tv-marginal-bound}, \eqref{eq:fixed-cost-tv-diagonal-bound}, and \eqref{eq:fixed-cost-inner-product-bound} yields
\begin{equation}
  2 \mathcal{D}^p(F) \ge \lvert r - \operatorname{tr}(F)\rvert.
\end{equation}
Therefore, if $\lvert\gamma\rvert \le 1/2$,
\begin{equation}
  \operatorname{cost}_\gamma^p(F) \ge \lvert\gamma r - \gamma \operatorname{tr}(F)\rvert + \gamma(1 -
    \operatorname{tr}(F)) \ge \gamma(1 - r).
\end{equation}
Moreover, since $\mathcal{D}^p(p p^\top) = 0$ and $\operatorname{tr}(p p^\top) = r$, the above holds with equality at $F = p p^\top$.
\end{proof}

\begin{lemma}\label{lem:fixed-cost-no-switch-regime}
Fix $p \in \Delta [d]$ and an index $i \in [d]$.
Then,
\begin{equation}
  \operatorname{cost}_\gamma^p(\mathbf{1}^i(\mathbf{1}^i)^\top) = 1 - p_i.
\end{equation}
Moreover, if $\gamma \ge 1$ and $p_i = \lVert p\rVert_\infty$, the value of $\lambda_\gamma(p)$ coincides with the above.
\end{lemma}

\begin{proof}
If $\gamma \ge 1$, then, by \eqref{eq:fixed-cost-tv-diagonal-bound},
\begin{equation}
  \operatorname{cost}_\gamma^p(F) \ge \mathcal{D}^p(F) + 1 - \operatorname{tr}(F) \ge 1 - \langle\pi(F),
    p\rangle \ge 1 - \lVert p\rVert_\infty.
\end{equation}
Let $F^i = \mathbf{1}^i(\mathbf{1}^i)^\top$.
Since $\mathcal{D}^p(F^i) = 1 - p_i$ and $\operatorname{tr}(F^i) = 1$, the above holds with equality at $F = F^i$ when the index $i$ is chosen such that $p_i = \lVert p\rVert_\infty$.
\end{proof}

\begin{addition}
\paragraph{Two experts.} The flow representation also gives the complete dependence on the switching cost in dimension two.

\begin{lemma}\label{lem:gs-2max-fixed-cost-eigenvalue}
If $0 \le p \le 1/2$, then
\begin{equation}
  \lambda_\gamma(p, 1 - p) = \min \biggl\{\frac{1}{2} + \gamma, \frac{(1 - p)(1 - p + 2 \gamma)}{2 - p}, 2
    \gamma p(1 - p), p\biggr\}.
\end{equation}
For $\gamma>0$ this reduces to $\min\{2\gamma p(1-p),p\}$. Symmetry determines the other half of the simplex.
\end{lemma}

\begin{proof}
Every flow in $\mathcal{F}$ can be written as
\begin{equation}
  F = \begin{pmatrix}r - b & b \\ b & 1 - r - b\end{pmatrix} \quad\textnormal{where}\quad 0 \le r \le 1
    \quad\textnormal{and}\quad 0 \le b \le \min \{r, 1 - r\}.
\end{equation}
Its stationary distribution is $\pi(F) = (r, 1 - r)$.
A direct computation gives
\begin{equation}\label{eq:gs-2max-fixed-cost-flow-objective}
  \operatorname{cost}_\gamma^{(p, 1 - p)}(F) = \lvert b - r(1 - p)\rvert + \lvert b - (1 - r) p\rvert + 2 \gamma b.
\end{equation}
For fixed $0\le b\le1/2$, the first absolute value is minimized over $r\in[b,1-b]$ at
$r_*=\min\{b/(1-p),1-b\}$. Moving away from $r_*$ increases this term by $(1-p)|r-r_*|$ and decreases the second by at most $p|r-r_*|$. Hence $r_*$ minimizes their sum.
After substitution the cost is piecewise affine in $b$.
The expression for $r_*$ changes at $b=(1-p)/(2-p)$ and the argument of the second absolute value vanishes at $b=p(1-p)$.
Evaluating at $b=1/2,(1-p)/(2-p),p(1-p),0$ gives the four terms in the stated order.
For $\gamma>0$, the last two suffice because the cost at $\gamma=0$ is nonnegative and both larger values of $b$ have slope at least $2p(1-p)$.
\end{proof}

For $0<p<1/2$ the four terms attain the minimum successively as $\gamma$ increases through
$p-3/2$, $-1/(2(1-p))$ and $1/(2(1-p))$. Indeed, the slopes decrease and the three consecutive intersections occur in this order.
The formula also covers $p=0,1/2$, where some branches coincide or meet at the same cost.
\end{addition}

\begin{addition}
\subsection{Optimal actions in the one-round game}\label{sec:strategies-gs-frozen}

For $p\in\Delta[d]$ choose an eigenvector $\zeta(p)$ in \eqref{eq:fixed-cost-eigenvalue-problem} with $\lVert\zeta(p)\rVert_\infty\le|\gamma|$, as in Lemma~\ref{lem:fixed-cost-additive-eigenvalue}.
In state $i$, take any mixed saddle point $(a_i^p,b_i^p)$, learner first, for the matrix with entries
\begin{equation}\label{eq:cell-saddle-payoff}
 M_i^p(j,K)=\langle p,\mathbf{1}^K\rangle-[j\in K]+\gamma[i\ne j]
             +\zeta_j(p)-\zeta_i(p).
\end{equation}
Its value is $\lambda_\gamma(p)$. Thus $a_i^p$ ensures conditional expected payoff at most $\lambda_\gamma(p)$ against any reward law and $b_i^p$ ensures the reverse bound against any learner.
All selections below may be fixed separately at each finite history since the binary game has countably many histories.

\begin{proposition}\label{prop:intermediate-eigenvalue}
For $0<\gamma<1$, the following choices give an eigenvector that is Lipschitz in $p$ on $\Delta[d]$ and a saddle point of \eqref{eq:cell-saddle-payoff} in each state $i$.

If $0<\gamma\le1/2$, set $\zeta(p)=-\gamma p$. The learner draws from $p$ and the adversary rewards experts independently with probabilities $q_j=\gamma(1-p_j+[i\ne j])$.

If $1/2<\gamma<1$, relabel the experts so that $p_1\ge\cdots\ge p_d$.
Write $z_+=\max\{z,0\}$. Set $z_d=0$ and, for $i=d-1,\ldots,1$, solve
\begin{equation}\label{eq:backward-eigenvalue}
 z_i-\sum_{j>i}p_j(z_i-z_j-(1-\gamma))_+=\gamma(p_i-p_d).
\end{equation}
Then $\zeta_i=-z_i$ and $\lambda_\gamma(p)=\gamma(1-p_d)-\langle p,z\rangle$ solve the additive eigenvalue problem.
Put $D_{ij}=\gamma[i\ne j]+z_i-z_j$.
In row $i$ the learner starts with $p$ and transfers the mass $p_j$ of each $j$ with $D_{ij}>1$ to $i$.
The adversary can reward each $j$ independently with probability $\min\{1,D_{ij}\}$.
\end{proposition}
\begin{proof}
For $0<\gamma\le1/2$ we have $0\le q_j\le2\gamma\le1$. Drawing from $p$ equalizes the expected payoff at $\gamma(1-\lVert p\rVert_2^2)$ for every reward set.
The stated marginals yield the same value against each $j$, since $-q_j+\gamma[i\ne j]+\zeta_j(p)=-\gamma$.

Now take $1/2<\gamma<1$.
The left side of \eqref{eq:backward-eigenvalue}, as a function of the unknown, is piecewise linear with slopes at least $\sum_{j\le i}p_j>0$.
Inductively suppose $\gamma\ge z_{i+1}\ge\cdots\ge z_d=0$.
At $z_{i+1}$ the left side is $\gamma(p_{i+1}-p_d)$ by the previous equation, also when $i+1=d$.
At $\gamma$ it is at least $\gamma\sum_{j\le i}p_j$.
Thus there is a unique root in $[z_{i+1},\gamma]$.
In particular $D_{ij}\ge0$ and $D_{ij}>1$ can occur only for $j>i$.
By the recursion,
\begin{equation}
 \sum_j p_j\min\{1,D_{ij}\}
 =\gamma(1-p_i)+z_i-\langle p,z\rangle
   -\sum_{j>i}p_j(D_{ij}-1)_+
 =\gamma(1-p_d)-\langle p,z\rangle.
\end{equation}
Against the stated reward marginals the expected payoff in \eqref{eq:cell-saddle-payoff} for any learner choice $j$ is this common value plus $(D_{ij}-1)_+$.
Conversely, for arbitrary reward marginals $q_j\in[0,1]$, the proposed learner's expected payoff in \eqref{eq:cell-saddle-payoff} is
\begin{equation}
 \sum_{j:D_{ij}\le1}p_j D_{ij}
 +\sum_{j:D_{ij}>1}p_j(q_j-q_i)
 \le\sum_j p_j\min\{1,D_{ij}\}.
\end{equation}
These inequalities prove the saddle property in every state and hence the eigenvalue formula.
Equivalently, with $S_k=\sum_{j\le k}p_j$ the recursion uses only finite maxima,
\begin{equation}
 z_i=\max_{i\le k\le d}
 \frac{\gamma(p_i-p_d)-\sum_{j>k}p_j(z_j+1-\gamma)}{S_k}.
\end{equation}
Indeed, the positive terms in \eqref{eq:backward-eigenvalue} form a suffix in $j$.
Thus the left-hand side at $t$ is the minimum over $k\ge i$ of $S_k t+\sum_{j>k}p_j(z_j+1-\gamma)$.
The first $t$ at which all these lines reach or exceed the required level is the displayed maximum.

On each ordered region the maximum formula makes $z$ Lipschitz by backward induction, since $S_k\ge1/d$.
If $p_i=p_{i+1}$, evaluating the recursion at $z_{i+1}$ gives $z_i=z_{i+1}$.
The relabeled vector therefore agrees across ties, and splitting a line segment at each change of order gives the global Lipschitz bound.
\end{proof}
\end{addition}

\begin{addition}
\section{Large costs and optimal switching}\label{sec:large-cost-optimal-time-allocation}
\subsection{Time allocation over a finite horizon}

When the horizon is known, the value depends only on the time allocated to each expert.
Following each selected expert for a single block minimizes the number of switches for that allocation.

\begin{theorem}\label{thm:fh-qvi-solution}
For $\gamma>0$ and every regret function satisfying \eqref{eq:regret-assumptions},
\begin{equation}\label{eq:fh-qvi-solution}
 W_i^{\mathrm{LC}}(s,y;\gamma)
 =s+\min_{a\in\Delta[d]}\left\{\varphi(y-sa)+\gamma\sum_{j\ne i}[a(j)>0]\right\}.
\end{equation}
For $\delta\le\gamma$, uniformly over the time grid, all score gaps and all initial experts,
\begin{equation}\label{eq:large-rate}
 -(d-1)\delta\le W_i^\delta(s,y)-W_i^{\mathrm{LC}}(s,y;\gamma)\le\delta .
\end{equation}
\end{theorem}

We prove the formula and rate together by comparing the two players' guarantees in the discrete game.
Write $V_i(s,y;\gamma)$ for the right-hand side of \eqref{eq:fh-qvi-solution}. The minimum exists by lower semicontinuity on the compact simplex.
For $T$ rounds with $c=\gamma T$, let $a$ minimize the objective at $(1,x/T)$.
Round $Ta$ to integer counts $r$ by taking floors, then adding one to as many distinct coordinates with a fractional part as needed to make the sum $T$.
The sum of the fractional parts is an integer, so this preserves the support constraint $r(j)=0$ whenever $a(j)=0$.
The learner follows each expert $j$ for $r(j)$ consecutive rounds, starting with $i$ if $r(i)>0$.

\begin{proposition}\label{prop:fh-allocation-finite-game-bound}
Let $\hat w_i$ denote the worst-case expected regret of this rounding strategy. For $\gamma>0$,
\begin{equation}
 w_i(T,x;\gamma T)\le\hat w_i(T,x;\gamma T)\le T V_i(1,x/T;\gamma)+1 .
\end{equation}
If $\gamma T\ge1$, then $w_i(T,x;\gamma T)\ge T V_i(1,x/T;\gamma)-(d-1)$.
In particular, the rounding strategy is within $d$ of optimality in this case.
\end{proposition}

\begin{proof}
Before charges, expert $j$ gains at most $T-r(j)$ points relative to the learner.
By monotonicity, translation equivariance and homogeneity, the payoff is at most
\begin{equation}
 \varphi(x+T\mathbf1-r)+c\sum_{j\ne i}[a(j)>0]
 \le T+\varphi(x-Ta)+1+c\sum_{j\ne i}[a(j)>0]=TV_i(1,x/T;\gamma)+1.
\end{equation}
For the reverse bound let the adversary reward all experts except the one followed on the previous round.
Let $m(j)$ count rounds on which $j$ was that expert, $N$ the number of switches and $M=\sum_{j\ne i}[m(j)>0]$.
The learner earns one point per switch before charges and expert $j$ earns $T-m(j)$.
As $M\le\min\{N,d-1\}$, for $c\ge1$ the payoff is at least
\begin{equation}
 T+\varphi(x-m)+(c-1)N
 \ge T+\varphi(x-m)+cM-(d-1)\ge TV_i(1,x/T;\gamma)-(d-1),
\end{equation}
where we used $m/T\in\Delta[d]$.
\end{proof}

\begin{proof}[Proof of Theorem~\ref{thm:fh-qvi-solution}]
At $s=n\delta>0$ take $T=n$, $x=y/\delta$ and $c=\gamma/\delta$ in Proposition~\ref{prop:fh-allocation-finite-game-bound}, using $c/T=\gamma/s$ as its cost parameter.
For $\delta\le\gamma$ we have $c\ge1$. Multiplying by $\delta$ and using
$sV_i(1,y/s;\gamma/s)=V_i(s,y;\gamma)$ gives \eqref{eq:large-rate} with $V_i$ in place of $W_i^{\mathrm{LC}}$.
At $s=0$ the two values equal $\varphi(y)$.
For fixed $s>0$ let $\delta=s/n$ tend to zero. Theorem~\ref{thm:fh-qvi-convergence} identifies $V_i=W_i^{\mathrm{LC}}$, proving both assertions.
\end{proof}

\begin{proposition}
If $\gamma \ge s$, the minimum in \eqref{eq:fh-qvi-solution} is attained at $a = \mathbf{1}^i$, corresponding to never switching.
If $\gamma > s > 0$, any $a \ne \mathbf{1}^i$ is strictly suboptimal.
\end{proposition}

\begin{proof}
Let $a \ne \mathbf{1}^i$ be a time allocation with at least one switch.
Since $a \le \mathbf{1}^i + \mathbf{1}$, the coordinatewise monotonicity and translation equivariance of $\varphi$ yield
\begin{equation}
  \varphi(y - s a) + \gamma \sum_{j \ne i} [a(j) > 0] \ge \varphi(y - s \mathbf{1}^i) + \gamma - s
\end{equation}
and the desired result follows.
\end{proof}

Equivalently, one can first select a set $J$ containing $i$ and then allocate time among its members.
Extending $a\in\Delta J$ by zero outside $J$ gives
\begin{equation}\label{eq:fh-qvi-alternate-solution}
 W_i^{\mathrm{LC}}(s,y)=s+\min_{i\in J\subseteq[d]}\left\{\gamma(|J|-1)+\min_{a\in\Delta J}\varphi(y-sa)\right\},
\end{equation}
since an unused expert other than $i$ can be removed from $J$.

\subsection{Switching schedules under geometric stopping}\label{sec:gs-schedule}

Under geometric stopping, the order of visits matters because the game may end at any time.
For any regret function satisfying \eqref{eq:regret-assumptions}, let $J$ be a deterministic, right-continuous, piecewise constant schedule of experts, with $J(0-)=i$ and finitely many switches on compact intervals.
Write $\tau_k$ for its successive switching times, including a switch at zero if present, and put
\begin{equation}
 A_J(t)=\int_0^t\mathbf{1}^{J(s)}\,\mathrm{d}s,\qquad
 g_J(t)=\varphi(y+t\mathbf{1}-A_J(t)),\qquad D_J=\sum_k e^{-\tau_k}.
\end{equation}

\begin{theorem}\label{thm:gs-schedule}
For $\gamma>0$ and $d\ge2$,
\begin{equation}\label{eq:gs-schedule}
 \boxed{\displaystyle U_i^{\mathrm{LC}}(y)=
 \min_J\left\{\int_0^\infty e^{-t}g_J(t)\,\mathrm{d}t+\gamma D_J\right\}.}
\end{equation}
Let $0<\delta<1$, $\delta\le\gamma$, $c=\gamma/\delta$ and $X_0=y/\delta$.
With $h=-\log(1-\delta)$, the learner $\alpha^*$ follows $j_n=J(nh)$ for a minimizing schedule and the adversary $\beta^*$ rewards all experts except $j_{n-1}$.
Then
\begin{equation}\label{eq:gs-schedule-rate}
 U_i^{\mathrm{LC}}(y)-\delta(1+1/\gamma)
 \le\inf_\alpha\delta\mathbb E^{\alpha,\beta^*}R_T
 \le\sup_\beta\delta\mathbb E^{\alpha^*,\beta}R_T
 \le U_i^{\mathrm{LC}}(y)+\delta/\gamma .
\end{equation}
\end{theorem}

\begin{proof}
Write $V_i(y)$ for the infimum in \eqref{eq:gs-schedule}.
Since $\varphi(y)\le g_J(t)\le\varphi(y)+t$, staying gives $\varphi(y)\le V_i(y)\le\varphi(y)+1$.
A minimizing sequence with $D_J\le2/\gamma$ has at most $2e^t/\gamma$ switches by time $t$.
Pad finite lists by times $+\infty$ and extract a diagonal subsequence along which each switching time converges in $[0,\infty]$ and each label stabilizes.
Merge coincident finite switches into a single change to the last label, suppressing redundant changes.
The resulting schedule is locally finite and is the almost everywhere limit of the subsequence.
Dominated convergence for the occupation vectors and the running costs, and Fatou's lemma for the charges, give a minimizer with $D_J\le1/\gamma$.

Independently of play generated without stopping, couple $T$ to a unit exponential variable $S$ by setting
\begin{equation}\label{eq:geometric-coupling}
 S\sim\operatorname{Exp}(1),\qquad h=-\log(1-\delta),\qquad T=\lfloor S/h\rfloor,
 \qquad \mathbb E(S-\delta T)=\delta .
\end{equation}
Indeed $\mathbb P(T\ge n)=(1-\delta)^n$, and $\delta T\le S$ since $\delta\le h$.

Set $J_h(t)=J(h\lfloor t/h\rfloor)$.
On each round following $j$ the score gaps before charges increase by at most $\mathbf{1}-\mathbf{1}^j$ componentwise.
Since $\delta\le h$ and $hT\le S$, the learner's scaled regret before charges is at most $g_{J_h}(S)$.
By the Lipschitz bound and Tonelli's theorem,
\begin{equation}
 \mathbb E|g_{J_h}(S)-g_J(S)|
 \le\int_0^\infty e^{-t}[J_h(t)\ne J(t)]\,\mathrm{d}t
 \le\sum_k\int_{\tau_k}^{\tau_k+h}e^{-t}\,\mathrm{d}t=\delta D_J .
\end{equation}
Each sampled change at $nh$ requires a distinct switch by $nh$ and is paid only if $T\ge n+1$, with probability $e^{-(n+1)h}$.
Thus expected scaled charges are at most $\gamma D_J$, proving the upper bound with $V_i$.

Conversely, condition on the learner's infinite play against $\beta^*$ and set $J(t)=j_{\lfloor t/h\rfloor-1}$.
Each switch in round $n$ appears at $(n+1)h$, so $D_J$ is the conditional expected number of paid switches.
The scaled expert reward vector $\delta\sum_{n<T}(\mathbf{1}-\mathbf{1}^{j_{n-1}})$ differs from $S\mathbf{1}-A_J(S)$ by at most $S-\delta T$ in the infinity norm.
The learner earns one point per switch and zero otherwise.
Since $\mathbb E(S-\delta T)=\delta$ and $\delta\le\gamma$, conditional expected scaled regret is at least
\begin{equation}
 \mathbb E g_J(S)+(\gamma-\delta)D_J-\delta
 \ge (1-\delta/\gamma)V_i(y)+(\delta/\gamma)\varphi(y)-\delta
 \ge V_i(y)-\delta(1+1/\gamma).
\end{equation}
Average over play and let $\delta\downarrow0$.
Theorem~\ref{thm:gs-qvi-convergence} identifies $V_i=U_i^{\mathrm{LC}}$, proving both claims.
\end{proof}

For computation, restrict \eqref{eq:gs-schedule} to at most $m$ switches and denote the minimum by $V_i^m(y)$.
With $b_i=\mathbf{1}-\mathbf{1}^i$, we have $V_i^0(y)=\int_0^\infty e^{-t}\varphi(y+tb_i)\,\mathrm{d}t$.
Splitting at the first switch gives
\begin{equation}
 V_i^{m+1}(y)=\min_{0\le t\le\infty}
 \left\{\int_0^t e^{-s}\varphi(y+sb_i)\,\mathrm{d}s
   +e^{-t}\left(\gamma+\min_{j\ne i}V_j^m(y+tb_i)\right)\right\},
\end{equation}
where the last term vanishes at infinity.
Indeed, the compactness argument above applies to the restricted class, and concatenating schedules at $t$ gives the displayed cost up to savings from merging coincident switches.
Truncating an optimal schedule after $m$ switches changes its occupation vector at $S$ by at most $(S-\tau_{m+1})_+$ in the infinity norm.
Since $\mathbb E(S-\tau_{m+1})_+=e^{-\tau_{m+1}}$ and $(m+1)e^{-\tau_{m+1}}\le D_J\le1/\gamma$,
\begin{equation}
 0\le V_i^m(y)-U_i^{\mathrm{LC}}(y)\le\frac{1}{\gamma(m+1)}.
\end{equation}

\begin{corollary}\label{cor:gs-no-switch}
For $\gamma\ge1$, staying with $i$ is optimal, and together with $\beta^*$ it gives an exact discrete saddle point for $c=\gamma/\delta$.
\end{corollary}

\begin{proof}
If the first switch occurs at $t$, the saving in the running cost is at most $\mathbb E(S-t)_+=e^{-t}$ by the truncation argument with $m=0$. The first charge alone is $\gamma e^{-t}$.
In the discrete game $\beta^*$ maximizes regret pathwise against staying.
Condition on infinite play against $\beta^*$ with first switch in round $n$.
Relative to staying, the expert reward vector changes only after that round, so its contribution to scaled regret can decrease by at most $\delta(T-n-1)_+$.
Its mean is $(1-\delta)^{n+2}$ by the geometric tail formula.
The first switch alone contributes $(\gamma-\delta)(1-\delta)^{n+1}$ in expectation net of the learner's reward.
This covers the decrease, and subsequent net charges are nonnegative.
\end{proof}
\end{addition}

\section{Solutions under external regret}\label{sec:solutions-under-external-regret}

This section studies solutions under external regret, given by $\varphi(y)=\max_i y_i$.

\begin{addition}
We treat geometric stopping first and then a finite horizon, with fixed costs followed by large costs in each case.
Since $\varphi(y)=\max_{p\in\Delta[d]}\langle p,y\rangle$, we have $\partial\varphi(\mathbf{0})=\Delta[d]$ and \eqref{eq:fh-fixed-cost-hopf-formula} specializes to
\begin{equation}\label{eq:fh-max-fixed-cost-hopf-formula}
 W^{\mathrm{FC}}(s,y)=\max_{p\in\Delta[d]}\{\langle p,y\rangle+s\lambda_\gamma(p)\}.
\end{equation}
For both fixed-cost games, order the scores so that $y_1\ge\cdots\ge y_d$ and extend by symmetry. The following cases can be treated simultaneously.

\begin{theorem}\label{thm:fh-max-fixed-cost-nonpositive}\label{thm:fh-max-fixed-cost-positive-tie}
For $\gamma\le0$, put $m_\gamma=\min\{1/2+\gamma,0\}$. Then
\begin{equation}
 W^{\mathrm{FC}}(s,y)=y_1+s m_\gamma,\qquad U^{\mathrm{FC}}(y)=y_1+m_\gamma .
\end{equation}
For $\gamma>0$ and any $a\in\mathbb R$,
\begin{equation}
 W^{\mathrm{FC}}(s,a\mathbf{1})-a
 =s\bigl(U^{\mathrm{FC}}(a\mathbf{1})-a\bigr)
 =s(1-1/d)\min\{\gamma,1\}.
\end{equation}
\end{theorem}

\begin{proof}
For $\gamma\le0$, testing a trace-zero flow from Lemma~\ref{lem:fixed-cost-always-switch-regime} and the product flow $pp^\top$ in Lemma~\ref{lem:fixed-cost-flow-representation} gives $\lambda_\gamma(p)\le m_\gamma$.
For $p=\mathbf{1}^1$ and any flow $F$, $\mathcal D^p(F)=1-\pi_1(F)$ since this is the mass outside column one.
The off-diagonal mass $b=1-\operatorname{tr}(F)$ is at most $2(1-\pi_1(F))$ since each off-diagonal pair has at least one index other than one.
Thus $\operatorname{cost}_\gamma^p(F)\ge(1/2+\gamma)b\ge m_\gamma$.
This $p$ therefore maximizes both terms in \eqref{eq:fh-max-fixed-cost-hopf-formula}.

For $\gamma>0$, testing the product flow and a constant choice of a most probable expert gives
$\lambda_\gamma(p)\le\min\{\gamma(1-\lVert p\rVert_2^2),1-\lVert p\rVert_\infty\}\le(1-1/d)\min\{\gamma,1\}$.
At $p=\mathbf{1}/d$, \eqref{eq:fixed-cost-tv-diagonal-bound} gives
$\operatorname{cost}_\gamma^p(F)\ge\lvert 1-1/d-b\rvert+\gamma b\ge(1-1/d)\min\{\gamma,1\}$
for every flow.
This proves the finite-horizon formulas. In each case the bounds in Corollary~\ref{cor:fixed-cost-limit-at-tie} coincide, giving the geometric values.
\end{proof}

\subsection{Fixed-cost limit of the geometric stopping game}\label{sec:laplace}

Theorem~\ref{thm:gs-simplex} gives the value for arbitrary $d$ and $\gamma$.
For $0<\gamma\le1/2$ and for $\gamma\ge1$ we can evaluate it explicitly by separating the dependence on the ordered score gaps.
Set
\begin{equation}\label{eq:level-times}
 t_0=0,\qquad t_k=\sum_{j=1}^k(y_j-y_{k+1}),\qquad
 w_k=\frac{1}{k(k+1)},\qquad 1\le k<d .
\end{equation}
In particular, $t_k-t_{k-1}=k(y_k-y_{k+1})\ge0$.
Let $u_k$ be the uniform distribution on the first $k$ experts and set $v_k=u_k-u_{k+1}$ for $k<d$.
Each $v_k$ has zero sum and is supported on the first $k+1$ coordinates, where $u_d$ and all $v_\ell$ with $\ell>k$ are constant.
Thus $u_d,v_1,\ldots,v_{d-1}$ are mutually orthogonal, with $\lVert v_k\rVert_2^2=w_k$ and $\langle v_k,y\rangle=w_k t_k$.

Each $p\in\Delta[d]$ with $p_1\ge\cdots\ge p_d$ has the representation
\begin{equation}\label{eq:ordered-weights}
 p=\sum_{k=1}^d(r_{k-1}-r_k)u_k
   =u_1-\sum_{k=1}^{d-1}r_kv_k,\qquad 1=r_0\ge r_1\ge\cdots\ge r_d=0 .
\end{equation}
Indeed, with $p_{d+1}=0$, the weights $k(p_k-p_{k+1})$ are nonnegative, sum to one and recover $p$ by telescoping. Conversely every such mixture is ordered.
Since $u_1=u_d+\sum_{k<d}v_k$ and $\langle u_1,v_k\rangle=w_k$, we obtain
\begin{equation}\label{eq:ordered-identities}
 \begin{aligned}
 y_1-\langle p,y\rangle&=\sum_{k<d}w_k t_k r_k,\\
 1-\lVert p\rVert_2^2&=\sum_{k<d}w_k(2r_k-r_k^2),\qquad
 1-\lVert p\rVert_\infty=\sum_{k<d}w_k r_k .
 \end{aligned}
\end{equation}

\paragraph{The scalar profiles.}
For a continuously differentiable $f$ on $[0,\infty)$ with $r=-f'$ nonincreasing, $r(0)=1$ and $r\ge0$, write
$F(y)=y_1+\sum_{k<d}w_k f(t_k)$, $r_k=r(t_k)$ for $0\le k<d$ and $r_d=0$.
Since $w_k D t_k=v_k$ inside the ordered region, we have
\begin{equation}\label{eq:rank-mixture}
 DF(y)=u_1-\sum_{k<d}r_kv_k=\sum_{k=1}^d(r_{k-1}-r_k)u_k .
\end{equation}
When $y_k=y_{k+1}$, $t_k=t_{k-1}$ and the weight of $u_k$ vanishes.
Thus the gradient is independent of the order within each tie.
The finitely many orderings give the same first-order expansion on their common boundaries, so the symmetric extension is continuously differentiable everywhere.
For geometric stopping we use \eqref{eq:ordered-identities} to evaluate the Hamiltonian at $DF$.

\begin{theorem}\label{thm:gs-exponential}
If $\gamma\ge1$, then
\begin{equation}\label{eq:all-d-geometric}
 U^{\mathrm{FC}}(y)=y_1+\sum_{k<d}w_k e^{-t_k}.
\end{equation}
\end{theorem}

\begin{proof}
With $f(t)=r(t)=e^{-t}$, Lemma~\ref{lem:fixed-cost-no-switch-regime} and \eqref{eq:ordered-identities} give
$\lambda_\gamma(DF)=1-\lVert DF\rVert_\infty=\sum_{k<d}w_k r_k=F-\varphi$.
As $F-\varphi$ is bounded, uniqueness in Theorem~\ref{thm:gs-fixed-cost-convergence} proves the claim.
\end{proof}

For instance, when $d=3$ and $\gamma\ge1$,
\begin{equation}
 U^{\mathrm{FC}}(y)=y_1+\tfrac12 e^{-(y_1-y_2)}+\tfrac16 e^{-(y_1+y_2-2y_3)}.
\end{equation}
After sorting, one pass through the partial sums in \eqref{eq:level-times} evaluates \eqref{eq:all-d-geometric} in $O(d)$ time.

\begin{theorem}\label{thm:all-d-product-geometric}
For $\gamma>0$ and $t\ge0$, define $r(t)\in(0,1]$ by
\begin{equation}\label{eq:rank-lambert}
 t=2\gamma(-\log r+r-1),\qquad
 r(t)=-\mathsfit{W}_0\bigl(-\exp(-1-t/(2\gamma))\bigr),
\end{equation}
where $\mathsfit{W}_0$ is the principal branch of the Lambert $W$ function.
If $0<\gamma\le1/2$, then with $r_k=r(t_k)$ for $k<d$ and $r_d=0$,
\begin{equation}\label{eq:lambert-all-d}
 \boxed{\displaystyle U^{\mathrm{FC}}(y)=y_1+\gamma\sum_{k<d}w_k(2r_k-r_k^2).}
\end{equation}
Its gradient is given by \eqref{eq:rank-mixture}, including at ties.
\end{theorem}

\begin{proof}
In \eqref{eq:rank-lambert} the expression for $t$ decreases continuously from infinity to zero as $r$ increases from zero to one. Rearrangement gives the stated branch.
For $f(t)=\gamma(2r(t)-r(t)^2)$, differentiation gives $f'(t)=-r(t)$ for $t>0$.
Continuity and the mean value theorem give $f'(0+)=-1$.
Hence \eqref{eq:rank-mixture} applies and, by Lemma~\ref{lem:fixed-cost-product-regime} and \eqref{eq:ordered-identities},
$\lambda_\gamma(DF)=\gamma(1-\lVert DF\rVert_2^2)=\gamma\sum_{k<d}w_k(2r_k-r_k^2)=F-\varphi$.
Again $F-\varphi$ is bounded and uniqueness proves the claim.
\end{proof}

\paragraph{Two experts at intermediate costs.}
The only remaining range is $1/2<\gamma<1$.
For two experts write $a=y_1-y_2$, $U^{\mathrm{FC}}(y)=y_1+g(a)$ and $p=-g'(a)$.
For $0\le p\le1/2$, Lemma~\ref{lem:gs-2max-fixed-cost-eigenvalue} reduces \eqref{eq:gs-fixed-cost-pde} to
\begin{equation}\label{eq:gs-2max-positive-fixed-cost-eigenvalue}
 g=\min\{2\gamma p(1-p),p\},\qquad p(0)=1/2 .
\end{equation}
The condition at zero makes the symmetric extension differentiable at a tie.
With $w_1=1/2$ and $t_1=a$, the Lambert and exponential profiles solve the respective branches, up to translation of the argument of the exponential.
We join them where $2\gamma p(1-p)=p$ with $p>0$.

\begin{theorem}\label{thm:gs-2max-fixed-cost-solution}
For $d=2$ and $1/2<\gamma<1$, put $a=y_1-y_2$, $p_\gamma=1-1/(2\gamma)$ and
$a_\gamma=2\gamma(-\log(2p_\gamma)+2p_\gamma-1)$.
With $r$ as in \eqref{eq:rank-lambert},
\begin{equation}\label{eq:gs-2max-positive-fixed-cost-profile}
 U^{\mathrm{FC}}(y)=y_1+
 \begin{cases}
  \gamma r(a)(1-r(a)/2) & 0\le a\le a_\gamma,\\
  p_\gamma\exp(a_\gamma-a) & a\ge a_\gamma .
 \end{cases}
\end{equation}
\end{theorem}

\begin{proof}
On the first branch $p=r(a)/2$ decreases from $1/2$ to $p_\gamma$, and $g=2\gamma p(1-p)$.
On the second $p=g$ decreases from $p_\gamma$ to zero.
Since $2\gamma p_\gamma(1-p_\gamma)=p_\gamma$, both values and derivatives agree at $a_\gamma$.
At a tie $g'(0+)=-1/2$, so the symmetric extension has gradient $(1/2,1/2)$ there.
Thus the gradient is $(1-p,p)$ throughout the ordered region and Lemma~\ref{lem:gs-2max-fixed-cost-eigenvalue} gives
$\lambda_\gamma(1-p,p)=\min\{2\gamma p(1-p),p\}=g(a)$ on both branches.
This verifies \eqref{eq:gs-fixed-cost-pde} with at most linear growth, proving the result by uniqueness.
\end{proof}

For $d\ge3$ a closed form at arbitrary initial score gaps remains open in this intermediate range.
\end{addition}

\begin{addition}
\subsection{Large-cost limit of the geometric stopping game}\label{sec:gs-large-external}

In the large-cost regime the learner's current expert remains part of the state.
For any number of experts, Theorem~\ref{thm:gs-schedule} reduces the game to an optimal switching problem.
For $\gamma\ge1$ the learner stays with $i$ by Corollary~\ref{cor:gs-no-switch}.
With $M_i=\max_{j\ne i}y_j$, integrating the running payoff along this schedule yields
\begin{equation}\label{eq:no-switch-external}
 U_i^{\mathrm{LC}}(y)=\int_0^\infty e^{-t}\max\{y_i,M_i+t\}\,\mathrm{d}t
 =\max\{y_i,M_i\}+\exp(-(y_i-M_i)_+).
\end{equation}

\paragraph{The two-expert switching threshold.}
For $0<\gamma<1$ the learner may return to an expert after switching away.
With two experts the optimal policy is determined by a single threshold.
Let $z=y_1-y_2$ be the lead of expert 1.
Translation equivariance and symmetry give
\begin{equation}\label{eq:gs-2max-qvi-reduction}
 U_1^{\mathrm{LC}}(y)=y_2+f(z),\qquad U_2^{\mathrm{LC}}(y)=y_1+f(-z).
\end{equation}
Thus \eqref{eq:gs-qvi} reduces to $\max\{f(z)-f(-z)-z-\gamma,\ f(z)-z_+-1+f'(z)\}=0$.

\begin{theorem}\label{thm:gs-2max-qvi-solution}
For $0<\gamma<1$ put $h_\gamma=\operatorname{arsech}(1-\gamma)$ and $B=(1+\tanh h_\gamma)/2$.
Then
\begin{equation}\label{eq:gs-2max-qvi-solution}
 f(z)=
 \begin{cases}
  \gamma+Be^z & z\le-h_\gamma,\\
  1+(B-1)e^{-z} & -h_\gamma<z<0,\\
  z+Be^{-z} & z\ge0.
 \end{cases}
\end{equation}
Switching as soon as the current expert trails by at least $h_\gamma$ is optimal.
\end{theorem}

\begin{proof}
Write $a=h_\gamma$.
Solving $f'+f=1+z_+$ on $z>-a$ and imposing $f(z)=\gamma+z+f(-z)$ on $z\le-a$ gives the three branches, with continuity at zero.
Matching value and derivative at $-a$ gives
$Be^{-a}=(1-B)e^a=(1-\gamma)/2$, which yields the stated $a$ and $B$.

The function $D(z)=f(z)-f(-z)-z$ is odd and equals $-\gamma$ for $z\ge a$.
For $0<z<a$ we have $D'(z)=(1-B)e^z-Be^{-z}<0$ since $B/(1-B)=e^{2a}$.
Thus $D\le\gamma$, with equality on $z\le-a$, where the continuation residual $\gamma-1+2Be^z$ is nonpositive.
This verifies the QVI everywhere for a continuously differentiable function of at most linear growth.
Uniqueness follows from Theorem~\ref{thm:gs-qvi-convergence}.

Along the proposed schedule the current lead decreases at unit speed between switches, and after a switch it is at least $a$, so successive switches are separated by at least $2a$.
Put $Y(t)=y+t\mathbf{1}-A_J(t)$.
Between switches $e^{-t}U_{J(t)}^{\mathrm{LC}}(Y(t))$ has derivative $-e^{-t}g_J(t)$, and at each switch it drops by $\gamma e^{-t}$.
Integrating from $0-$ to infinity, where the discounted value tends to zero, gives equality in \eqref{eq:gs-schedule}.
\end{proof}

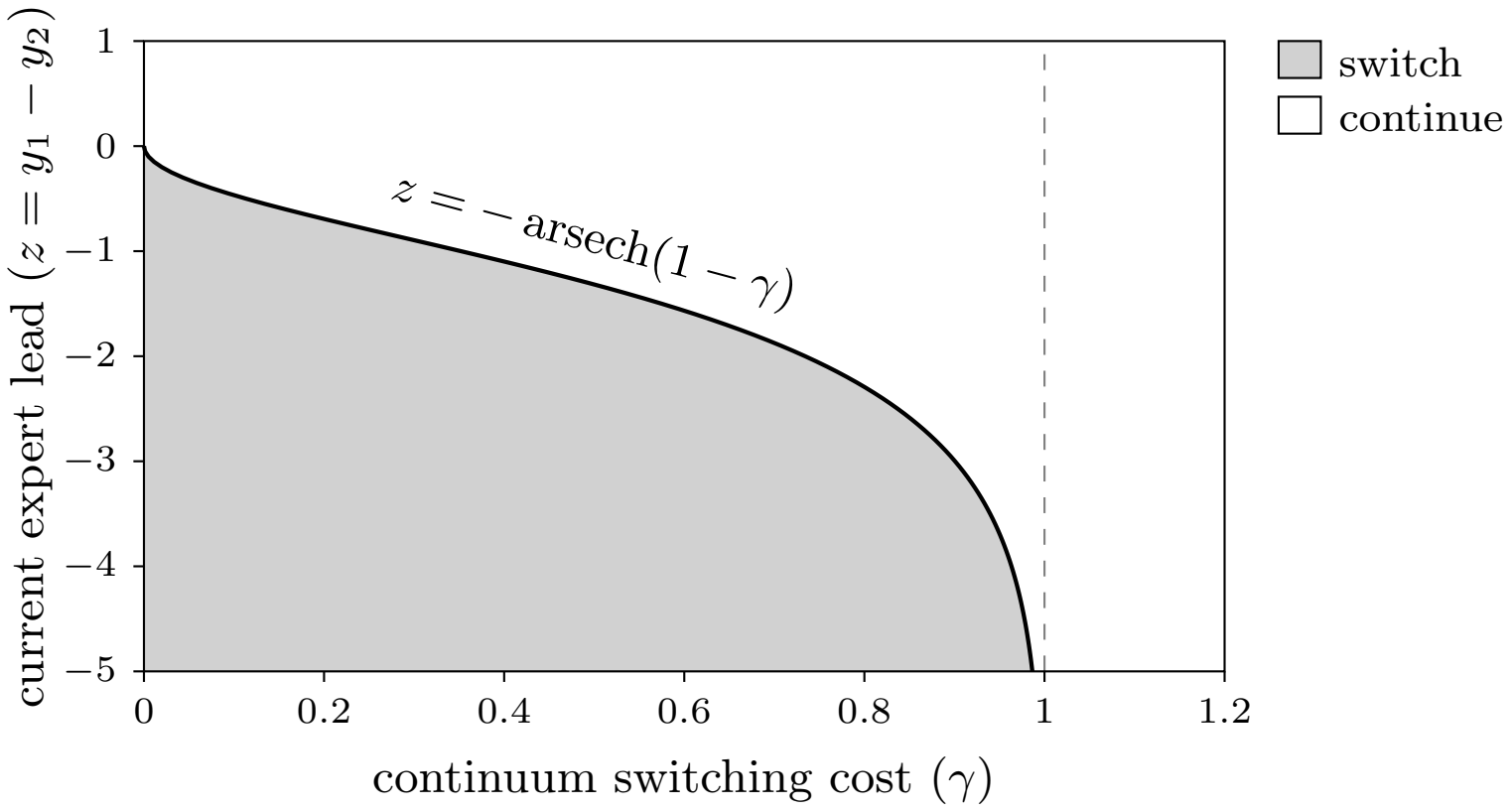
\begin{figure}[!htbp]
\centering
\begin{tikzpicture}[x=6cm,y=.7cm,font=\scriptsize,inner sep=1pt]
  \fill[black!18] plot[domain=0:5,samples=101]
    ({1-2/(exp(\x)+exp(-\x))},{-\x}) -- (0,-5) -- cycle;
  \draw[gray,dashed] (1,-5) -- (1,1);
  \draw[thick] plot[domain=0:5,samples=101] ({1-2/(exp(\x)+exp(-\x))},{-\x});
  \draw (0,-5) rectangle (1.2,1);
  \foreach \g in {0,0.2,0.4,0.6,0.8,1,1.2}
    \draw (\g,-5) -- ++(0,-2pt) node[below=2pt] {$\g$};
  \foreach \z in {-5,-4,-3,-2,-1,0,1}
    \draw (0,\z) -- ++(-2pt,0) node[left=2pt] {$\z$};
  \node[align=center,rotate=90,font=\small] at (-.125,-2) {current expert lead ($z=y_1-y_2$)};
  \node[below,font=\small] at (.6,-5.75) {continuum switching cost ($\gamma$)};
  \node[rotate=-15,font=\small] at (.5,-.9) {$z=-\operatorname{arsech}(1-\gamma)$};
  \foreach \shade/\labeltext/\y in {18/switch/1,0/continue/.47}{
    \draw[fill=black!\shade] (1.26,\y) rectangle ++(8pt,-7pt);
    \node[anchor=north west,font=\footnotesize] at (1.32,\y) {\labeltext};
  }
\end{tikzpicture}

\caption{Optimal policy in the large-cost limit of the 2-expert geometric stopping game. The learner switches in the shaded region and continues elsewhere.}\label{fig:gs-2max-policy}
\end{figure}

As $\gamma\uparrow1$, $h_\gamma\to\infty$ and $B\to1$, recovering the no-switch value \eqref{eq:no-switch-external}.

\begin{remark}
The limits $\delta\downarrow0$ and $\gamma\downarrow0$ need not commute.
For two experts starting from a tie, set $v(\delta,\gamma)=\delta u_1(\mathbf{0};\delta,\gamma/\delta)$.
Then
\begin{equation}
 \lim_{\gamma\downarrow0}\lim_{\delta\downarrow0}v(\delta,\gamma)=\tfrac12,
 \qquad
 \lim_{\delta\downarrow0}\lim_{\gamma\downarrow0}v(\delta,\gamma)=0 .
\end{equation}
The first limit follows from $f(0)=B\to1/2$.
For the second, $0\le v(\delta,\gamma)-v(\delta,0)\le\gamma\mathbb E T$ since there is at most one switch per round, and $v(\delta,0)=\delta(1-\delta)/(2\sqrt{1-(1-\delta)^2})$ by \cite{gravin2016towards}.
The limiting profile $z_++e^{-|z|}/2$ still solves the reduced QVI at $\gamma=0$ by direct substitution.
\end{remark}
\end{addition}

\begin{addition}
\subsection{Fixed-cost limit of the finite-horizon game}\label{sec:fh-fixed-external}

With a known horizon, the Hopf formula \eqref{eq:fh-max-fixed-cost-hopf-formula} gives the value for every $d$ and $\gamma$.
Theorem~\ref{thm:fh-max-fixed-cost-nonpositive} already gives the value at nonpositive costs and at a full tie.
For the remaining explicit cases, the coordinates in \eqref{eq:ordered-weights} reduce the maximization to a sequence of scalar problems.
\begin{theorem}\label{thm:fh-max-fixed-cost-product-regime}\label{thm:fh-max-fixed-cost-no-switch-regime}
If $0<\gamma\le1/2$ and $s>0$, then
\begin{equation}
 \begin{aligned}
 W^{\mathrm{FC}}(s,y)
 &=y_1+\gamma s\sum_{k<d}w_k\left(1-\frac{t_k}{2\gamma s}\right)_+^2\\
 &=\gamma s+\frac{\lVert y\rVert_2^2}{4\gamma s}
   -\gamma s\,\operatorname{dist}\left(\frac{y}{2\gamma s},\Delta[d]\right)^2 ,
 \end{aligned}
\end{equation}
where $\operatorname{dist}$ denotes Euclidean distance.
At $s=0$ the value is $y_1$.
If $\gamma\ge1$ and $s\ge0$, then
\begin{equation}\label{eq:piecewise-time}
 W^{\mathrm{FC}}(s,y)=y_1+\sum_{k<d}w_k(s-t_k)_+=s+\tau(s,y),
\end{equation}
where
\begin{equation}\label{eq:score-level}
 \tau(s,y)=\max_{1\le k\le d}\frac{\sum_{j=1}^k y_j-s}{k}
 =\min\left\{\ell\in\mathbb R:\sum_{j=1}^d(y_j-\ell)_+\le s\right\}.
\end{equation}
\end{theorem}

\begin{proof}
The flow formula is invariant under simultaneous relabeling of the experts and the coordinates of $p$.
By rearrangement we may therefore restrict \eqref{eq:fh-max-fixed-cost-hopf-formula} to ordered $p$.
For $0<\gamma\le1/2$, Lemma~\ref{lem:fixed-cost-product-regime} and \eqref{eq:ordered-identities} reduce the excess over $y_1$ to the maximum of
$\sum_{k<d}w_k\{\gamma s(2r_k-r_k^2)-t_k r_k\}$.
For $s>0$ the separate maximizers $r_k=(1-t_k/(2\gamma s))_+$ for $1\le k<d$ satisfy \eqref{eq:ordered-weights}, giving the first expression.
Completing the square in $\langle p,y\rangle-\gamma s\lVert p\rVert_2^2$ gives the second and identifies the unique maximizer as the Euclidean projection of $y/(2\gamma s)$ onto $\Delta[d]$.

For $\gamma\ge1$, Lemma~\ref{lem:fixed-cost-no-switch-regime} gives the objective $y_1+\sum_{k<d} w_k(s-t_k)r_k$.
Choosing $r_k=[s>t_k]$ for $1\le k<d$ maximizes every summand and gives a single $u_k$ in \eqref{eq:ordered-weights}.
Evaluating \eqref{eq:fh-max-fixed-cost-hopf-formula} at each $u_k$ yields $s+\tau(s,y)$.
Finally $\sum_j(y_j-\ell)_+=\max_{0\le k\le d}\sum_{j=1}^k(y_j-\ell)$, so the constraint in \eqref{eq:score-level} is equivalent to all $d$ lower bounds on $\ell$.
\end{proof}

\paragraph{Relation between the two stopping rules.}
The Laplace transform relates the finite and geometric values in the four-expert game without switching costs \cite{bayraktar2020finite}.
For fixed costs the same relation holds in two ranges of $\gamma$ for every $d$.

\begin{corollary}\label{thm:laplace}
If $\gamma\le0$ or $\gamma\ge1$, then
\begin{equation}\label{eq:laplace}
 U^{\mathrm{FC}}(y)=\int_0^\infty e^{-s}W^{\mathrm{FC}}(s,y)\,\mathrm{d}s .
\end{equation}
\end{corollary}
\begin{proof}
For $\gamma\le0$, integrate the affine function of time in Theorem~\ref{thm:fh-max-fixed-cost-nonpositive}.
For $\gamma\ge1$, integrate \eqref{eq:piecewise-time} term by term using
$\int_0^\infty e^{-s}(s-t)_+\,\mathrm{d}s=e^{-t}$ for $t\ge0$ and apply \eqref{eq:all-d-geometric}.
\end{proof}

\begin{remark}\label{rem:laplace-fails}
Let $S$ be exponential with mean one and set $F(y)=\mathbb E[W^{\mathrm{FC}}(S,y)]$, the right-hand side of \eqref{eq:laplace}.
For $0<\gamma\le1/2$ and any $d\ge2$, the residual in \eqref{eq:gs-fixed-cost-pde} is given by the variance identity
\begin{equation}\label{eq:laplace-variance}
 \boxed{\lambda_\gamma(DF(y))-\bigl(F(y)-\varphi(y)\bigr)
 =\gamma\,\mathbb E\bigl[\lVert D_y W^{\mathrm{FC}}(S,y)-DF(y)\rVert_2^2\bigr].}
\end{equation}
In particular, $F(y)<U^{\mathrm{FC}}(y)$ unless all scores are equal.

Indeed, $\lambda_\gamma(p)=\gamma(1-\lVert p\rVert_2^2)$ on $\Delta[d]$ by Lemma~\ref{lem:fixed-cost-product-regime}.
For $s>0$ the unique maximizer $p_s$ in \eqref{eq:fh-max-fixed-cost-hopf-formula} is the Euclidean projection of $y/(2\gamma s)$ onto $\Delta[d]$ by the proof of Theorem~\ref{thm:fh-max-fixed-cost-product-regime}.
Since this projection is continuous, bounding difference quotients by the maximizing slopes at their endpoints gives $D_y W^{\mathrm{FC}}(s,y)=p_s$ and $\partial_s W^{\mathrm{FC}}(s,y)=\lambda_\gamma(p_s)$.
These derivatives are bounded, so dominated convergence and integration by parts give
\begin{equation}
 DF(y)=\mathbb E[p_S],\qquad
 F(y)-\varphi(y)=\mathbb E[\lambda_\gamma(p_S)].
\end{equation}
Expanding the square gives \eqref{eq:laplace-variance}.
For all sufficiently large $s$, the projection onto $\sum_j p_j=1$ has positive coordinates, so $p_s=\mathbf{1}/d+(y-\bar y\mathbf{1})/(2\gamma s)$, where $\bar y=d^{-1}\sum_j y_j$.
Hence the variance is positive whenever the scores are not all equal, including at partial ties.

By \eqref{eq:laplace-variance} and $0\le F-\varphi\le\gamma$, $F$ is a subsolution of at most linear growth.
Proposition~\ref{prop:gs-fixed-cost-comparison} gives $F\le U^{\mathrm{FC}}$.
At equality the two gradients agree because $F$ and $U^{\mathrm{FC}}$ are differentiable by the preceding calculation and Theorem~\ref{thm:all-d-product-geometric}. Equations \eqref{eq:gs-fixed-cost-pde} and \eqref{eq:laplace-variance} then force the variance to vanish.
At a full tie, both values equal $\varphi(y)+\gamma(1-1/d)$ by \eqref{eq:fh-max-fixed-cost-hopf-formula} and \eqref{eq:lambert-all-d}.

For two experts the strict inequality at unequal scores extends to $1/2<\gamma<1$.
Suppose $y_1>y_2$, put $a=y_1-y_2$, and set $g(q)=\min\{2\gamma q(1-q),q\}$ on $[0,1/2]$.
By symmetry a maximizing weight of the second expert in \eqref{eq:fh-max-fixed-cost-hopf-formula} is at most $1/2$, and Lemma~\ref{lem:gs-2max-fixed-cost-eigenvalue} gives
\begin{equation}
 W^{\mathrm{FC}}(s,y)=y_1+\max_{0\le q\le1/2}\{s g(q)-a q\}.
\end{equation}
Put $q_*=1-1/(2\gamma)$. The function $g$ is linear on $[0,q_*]$ and strictly concave on $[q_*,1/2]$.
For $s<a$ the unique maximizer is zero since $g(q)\le q$.
For $s>a$ the linear part of the objective has positive slope, and maximizing the quadratic part gives the unique maximizer
$q_s=\max\{q_*,1/2-a/(4\gamma s)\}$.
Write $q_s=0$ for $s<a$ and choose any maximizer at $s=a$.
At every $s\ne a$ the spatial derivatives are $(1-q_s,q_s)$ and the time derivative is $g(q_s)$, by bounding each difference quotient using the maximizers at its two endpoints and taking limits.

Since the spatial Lipschitz bound is uniform in $s$, dominated convergence gives $DF=(1-\bar q,\bar q)$ with $\bar q=\int_0^\infty e^{-s}q_s\,\mathrm{d}s$.
The time profile is Lipschitz, so integration by parts and Jensen's inequality yield
\begin{equation}
 F(y)-y_1=\int_0^\infty e^{-s}g(q_s)\,\mathrm{d}s
 < g(\bar q)=\lambda_\gamma(DF(y)).
\end{equation}
Indeed, $g$ is concave and $q_s$ varies over a nontrivial interval in its strictly concave part for large $s$.
In fact $F<U^{\mathrm{FC}}$ throughout this chamber.
By translation equivariance their difference depends only on $a$. It is zero at $a=0$ by Corollary~\ref{cor:fixed-cost-limit-at-tie} and homogeneity of $W^{\mathrm{FC}}$.
It tends to zero as $a\to\infty$, by Theorem~\ref{thm:gs-2max-fixed-cost-solution} for $U^{\mathrm{FC}}$ and dominated convergence for $F$ (the integrand before discounting, after subtracting $y_1$, vanishes for $s<a$ and lies in $[0,s]$).
If the difference were nonnegative anywhere with $a>0$, it would attain a nonnegative maximum at an interior point.
There the two gradients would agree, contradicting the strict inequality above and the equation for $U^{\mathrm{FC}}$.
\end{remark}
\end{addition}

\begin{addition}
\subsection{Large-cost limit of the finite-horizon game}\label{sec:fh-large-external}

At large costs the allocation problem \eqref{eq:fh-qvi-solution} reduces to choosing a single level.
Recall the least feasible level $\tau(s,y)$ from \eqref{eq:score-level}.

\begin{theorem}\label{thm:fh-max-qvi-solution}
For $\gamma>0$ and $s\ge0$,
\begin{equation}\label{eq:fh-max-level-representation}
 W_i^{\mathrm{LC}}(s,y)
 =s+\min_{\ell\ge\tau(s,y)}
 \bigl\{\ell+\gamma\,\lvert\{j\ne i:y_j>\ell\}\rvert\bigr\}.
\end{equation}
Given a minimizing level $\ell$, spend $(y_j-\ell)_+$ units of time on each $j\ne i$ and the remaining time on $i$, starting with $i$ if its allocation is positive.
The value and an optimal allocation can be computed in $O(d\log d)$ time.
\end{theorem}

\begin{proof}
To bring every $y_j-sa(j)$ down to at most $\ell$ requires at least $(y_j-\ell)_+$ time on expert $j$.
These requirements sum to at most $s$ precisely when $\ell\ge\tau(s,y)$.
Every noninitial expert above $\ell$ must be visited, and the stated allocation visits each of them once with no other switches.
This proves \eqref{eq:fh-max-level-representation}.
For a fixed set $J$ containing $i$ in \eqref{eq:fh-qvi-alternate-solution}, the least feasible level is $\max\{\tau(s,y),\max_{j\notin J}y_j\}$, with $\max\varnothing=-\infty$.

Sort the scores and compute $\tau(s,y)$ from the prefix sums in \eqref{eq:score-level} (cf.\ the water-filling algorithm in \cite[Example~5.2]{vandenberghe2004convex}).
Between consecutive scores the objective increases with slope one.
Start at $\tau(s,y)$ and scan the distinct higher scores in increasing order, removing all noninitial experts at each level from the count before evaluating the objective there.
Retain a minimizing level and use the allocation above.
The scan and allocation take linear time after sorting.
\end{proof}

\paragraph{The two-expert allocation.}
For two experts with $i=1$ and $s>0$, put $z=y_1-y_2$ and let $q$ be the fraction of time spent on expert 2.
Then
\begin{equation}
 \frac{W_1^{\mathrm{LC}}(s,y)-y_2}{s}
 =1+\min_{0\le q\le1}\left\{\max\{z/s-1+q,-q\}+\frac{\gamma}{s}[q>0]\right\}.
\end{equation}
The maximum of the two affine terms is minimized at $q=\min\{1,\max\{0,(1-z/s)/2\}\}$.
Comparing with $q=0$ gives Figure~\ref{fig:fh-2max-policy}.
For $\gamma<s$, switch immediately if $z\le-s$, switch after $(s+z)/2$ units of time if $-s<z<s-2\gamma$, and stay otherwise.
For $\gamma\ge s$, staying is optimal.
Figure~\ref{fig:fh-3max-policy} shows the corresponding regions for three experts.

\begin{figure}[H]
\centering
\begin{tikzpicture}[x=6cm,y=1.3125cm,font=\scriptsize,inner sep=1pt]
  \fill[black!11] (0,-1) -- (0,1) -- (1,-1) -- cycle;
  \fill[black!24] (0,-2) rectangle (1,-1);
  \draw[thick] (0,-1) -- (1,-1);
  \draw[semithick] (0,1) -- (1,-1) -- (1,-2);
  \draw (0,-2) rectangle (1.2,1.2);
  \foreach \c in {0,0.2,0.4,0.6,0.8,1,1.2}
    \draw (\c,-2) -- ++(0,-2pt) node[below=2pt] {$\c$};
  \foreach \q in {-2,-1.5,-1,-0.5,0,0.5,1}
    \draw (0,\q) -- ++(-2pt,0) node[left=2pt] {$\q$};
  \node[align=center,rotate=90,font=\small] at (-.20,-.4)
    {normalized current-expert lead\\($z/s=(y_1-y_2)/s$)};
  \node[below,font=\small] at (.6,-2.4) {normalized continuum switching cost ($\gamma/s$)};
  \node[above,rotate=-24,font=\small] at (.48,.19) {$z/s=1-2\gamma/s$};
  \foreach \shade/\labeltext/\y in {24/switch now/1.2,11/switch later/.92,0/no switch/.64}{
    \draw[fill=black!\shade] (1.26,\y) rectangle ++(8pt,-7pt);
    \node[anchor=north west,font=\footnotesize] at (1.32,\y) {\labeltext};
  }
\end{tikzpicture}

\caption{Optimal policy in the large-cost limit of the 2-expert finite-horizon game under external regret.}\label{fig:fh-2max-policy}
\end{figure}
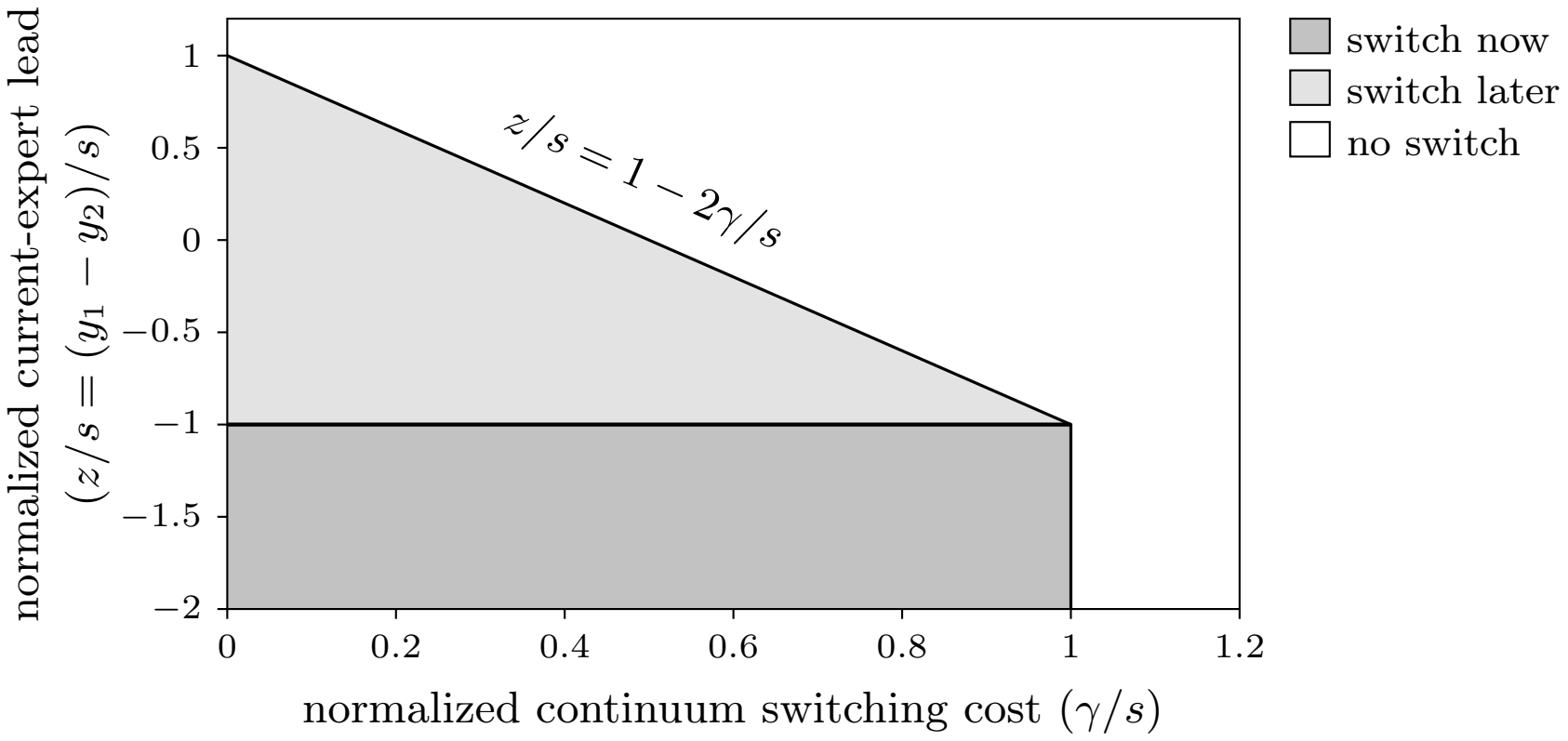
\end{addition}

\begin{addition}
\section{Strategies for the discrete fixed-cost games}\label{sec:explicit-strategies}

The large-cost strategies follow from the allocations and schedules of Section~\ref{sec:large-cost-optimal-time-allocation}.
We now give the two players' strategies when the cost per switch stays fixed.
Write $c=\gamma$, $X_0=x$ and $H=\mathbb E T$. Thus $H=T$ for a deterministic horizon and $H=(1-\delta)/\delta$ for geometric stopping.
At round $t$ put $r_t=\mathbf{1}^{K_t}$ and $g_t=r_t(j_t)-\gamma[j_{t-1}\ne j_t]$.
The strategies below use the saddle points $(a_i^p,b_i^p)$ of \eqref{eq:cell-saddle-payoff} and the value formulas of Section~\ref{sec:solutions-under-external-regret}.
We compare the players' guarantees to the benchmark
\begin{equation}
 A(x)=
 \begin{cases}
 W^{\mathrm{FC}}(T,x;\gamma) & \text{for a deterministic horizon},\\
 \delta^{-1}U^{\mathrm{FC}}(\delta x;\gamma) & \text{for geometric stopping}.
 \end{cases}
\end{equation}

\subsection{Guarantees for both stopping rules}
\begin{theorem}\label{thm:fixed-strategies}
Under external regret, for every $\gamma\in\mathbb R$, $d\ge2$ and $H\ge1$, the strategies below guarantee
\begin{equation}\label{eq:fixed-strategies}
 A(x)-C\sqrt H
 \le \inf_\alpha\mathbb E^{\alpha,\beta^*}R_T
 \le \sup_\beta\mathbb E^{\alpha^*,\beta}R_T
 \le A(x)+C\sqrt H
\end{equation}
for every vector $x$ of initial score gaps and previous expert, with $C$ depending only on $d,\gamma$.
For a deterministic horizon the adversary can guarantee $A(x)-2|\gamma|$.
At tied scores, and at arbitrary initial scores for $\gamma\le0$, the simpler rules in the proof give \eqref{eq:tie-guarantees}.
For $\gamma\ge1$ the block rule with block length $b$ gives the bounds
\begin{equation}\label{eq:all-scores-block}
 \mathbb E W^{\mathrm{FC}}(T,x;\gamma)
 \le\inf_\alpha\mathbb E^{\alpha,\beta^*}R_T
 \le\sup_\beta\mathbb E^{\alpha^*,\beta}R_T
 \le\mathbb E W^{\mathrm{FC}}(T,x;\gamma)+b+\gamma(1+H/b).
\end{equation}
\end{theorem}

\begin{proof}
For the deterministic horizon, fix a maximizer $p$ in \eqref{eq:fh-max-fixed-cost-hopf-formula} at $(T,x)$.
The adversary uses $b_i^p$ from \eqref{eq:cell-saddle-payoff} each round with $i=j_{t-1}$.
Since $R_T\ge\langle p,x\rangle+\sum_{t<T}(\langle p,r_t\rangle-g_t)$, summing the saddle inequality telescopes the eigenvector terms and gives the claimed lower bound by $\lVert\zeta(p)\rVert_\infty\le|\gamma|$.

\smallskip\noindent\emph{Exponential weights.}
For a nonempty set $I\subset[d]$, use probabilities $p_t(j)$ proportional to $\exp(\eta\sum_{k<t}v_k(j))$ on $I$ and zero elsewhere, with learning rate $\eta>0$. We take $\eta=H^{-1/2}$ unless specified otherwise.
If the coordinates of each $v_t$ on $I$ lie in an interval of length $R$, then pathwise
\begin{equation}\label{eq:weights-estimate}
 \max_{j\in I}\sum_{t<n}v_t(j)-\sum_{t<n}\langle p_t,v_t\rangle
 \le \frac{\log d}{\eta}+\frac{n\eta R^2}{8},
 \qquad \lVert p_{t+1}-p_t\rVert_\infty\le\eta R/4 .
\end{equation}
Indeed the first two derivatives of $\log\sum_j p_t(j)e^{u v_t(j)}$ are the tilted mean and variance.
The variance is at most $R^2/4$ by centering at the midpoint, so Taylor's inequality and telescoping the log of the sum of weights give the first bound.
Each tilted probability $p(j)$ has derivative $p(j)(v_t(j)-\langle p,v_t\rangle)$ of absolute value at most $Rp(j)(1-p(j))\le R/4$.

\smallskip\noindent\emph{Nonpositive costs and tied scores.}
The following simple strategies apply to both games for $\gamma\le0$ at any $x$, and for $0<\gamma<1$ when all scores are tied.
Put $M=\max_j x_j$ and $L=W^{\mathrm{FC}}(1,\mathbf{0};\gamma)$.
By the formulas above, $L=\min\{\gamma+1/2,0\}$ for $\gamma\le0$ and $L=(1-1/d)\min\{\gamma,1\}$ for $\gamma>0$.
For these cases and for $\gamma\ge1$ at a tie, we obtain
\begin{equation}\label{eq:tie-guarantees}
 M+HL-\tfrac12
 \le \inf_\alpha\mathbb E^{\alpha,\beta^*}R_T
 \le \sup_\beta\mathbb E^{\alpha^*,\beta}R_T
 \le M+HL+C\sqrt H .
\end{equation}
In these cases $A(x)=M+HL$ for a deterministic horizon and $A(x)=M+(H+1)L$ for geometric stopping.

Condition on $T=n$ using independence of the stopping coins and keep the parameters based on $H$.
Write $N$ for the number of switches.
For $\gamma\le0$ the adversary rewards a fixed initial leader each round.
If the learner misses that leader $m$ times, then $N\le2m+1$ since each switch after round zero is adjacent to a miss.
Thus $R_T\ge M+m+\gamma N\ge M+nL-1/2$.
For $0<\gamma<1$ the adversary rewards all experts except $j_{t-1}$ with probability $\gamma$ and nobody otherwise, independently each round.
The learner's conditional expected net gain is zero for each action and the best expert earns at least the average, giving the lower bound $M+nL$.

The learner takes $I=[d]$ and $v_t=r_t$.
For $-1/2<\gamma<1$ draw from $p_t$, so the conditional expected reward given $H_t,r_t$ is $\langle p_t,r_t\rangle$.
Nonpositive switching costs only help.
For $0<\gamma<1$ and $t\ge1$, \eqref{eq:weights-estimate} gives
\begin{equation}
 \mathbb E p_t(j_{t-1})\ge \mathbb E\lVert p_{t-1}\rVert_2^2-\eta/4\ge 1/d-\eta/4 ,
\end{equation}
so $\mathbb E N\le1+n(1-1/d+\eta/4)$.
For $\gamma\le-1/2$ draw from $p_t$ conditioned on switching, which costs at most $p_t(j_{t-1})$ in conditional expected reward.
Since consecutive choices differ, $p_t(j_{t-1})+p_{t+1}(j_t)\le1+\eta/4$.
Indeed, $p_t(j_{t-1})+p_t(j_t)\le1$ and the last term changes by at most $\eta/4$. Pairing rounds bounds the cumulative expected loss relative to the weights by $n/2+n\eta/8+1$, and the learner earns the subsidy every round.
Using \eqref{eq:weights-estimate} with $R=1$, bounding initial scores by $M$ and averaging over $n$ proves \eqref{eq:tie-guarantees}.

\smallskip\noindent\emph{Costs $\gamma\ge1$.}
For either game use blocks of $b$ rounds, truncating the last one.
At each block start, follow a maximizer of $x_j-n_j$, where $n_j$ counts rounds spent following expert $j$ so far.
Use a fixed tie order starting with the initial expert.
From equal scores this cycles through the experts in that order.
The adversary always rewards all experts except the previous one.

On a path of length $n>0$ let $\tau=\tau(n,x)$ from \eqref{eq:score-level}, ordering the initial scores for this calculation.
Against this adversary let $m_j$ count rounds with previous expert $j$.
Then $R_T=n+\max_j(x_j-m_j)+(\gamma-1)N\ge n+\tau$ since $\sum_jm_j=n$.
For the learner let $\ell=\max_j(x_j-n_j)$ at the end.
This maximum never increases, so at the start of its last block each used expert had level at least $\ell$ and subsequently lost at most $b$ units.
Thus $n_j\le(x_j-\ell+b)_+$ for all $j$.
Summing gives $\ell\le\tau+b$.
Each expert gains at most one point relative to the learner on each round when it is not followed, before charges.
Hence $R_T\le n+\ell+\gamma(1+n/b)$.
Since $n+\tau=W^{\mathrm{FC}}(n,x;\gamma)$ and the bounds hold directly for $n=0$, averaging proves \eqref{eq:all-scores-block}.
At a tie $n+\tau=M+nL$, proving \eqref{eq:tie-guarantees} also for $\gamma\ge1$ with $b=\lceil\sqrt H\rceil$.

For geometric stopping use the coupling \eqref{eq:geometric-coupling}. By \eqref{eq:score-level} the finite-horizon value is nondecreasing and $1$-Lipschitz in time.
Joint homogeneity and Corollary~\ref{thm:laplace} therefore give $0\le U^{\mathrm{FC}}(\delta x)-\delta\mathbb E W^{\mathrm{FC}}(T,x;\gamma)\le\delta$.
In particular, uniformly in $i,y$,
\begin{equation}\label{eq:all-scores-block-rate}
 -\delta\le U_i^\delta(y)-U^{\mathrm{FC}}(y)\le\delta b+\gamma\delta(1+H/b).
\end{equation}
Taking $b=\lceil\sqrt H\rceil$ proves \eqref{eq:fixed-strategies} in this range.

\smallskip\noindent\emph{Finite horizon with $0<\gamma<1$.}
Use $I=\{j:x_j\ge M-T\}$, since experts outside $I$ cannot catch an initial leader.
Put $z=(x-M\mathbf{1})/T$ and use the weights with $v_t=r_t+z$.
The learner samples from $a_i^{p_t}$ in \eqref{eq:cell-saddle-payoff} with $i=j_{t-1}$.
By \eqref{eq:weights-estimate} with $R=2$,
\begin{equation}
 R_T\le M+\sum_{t<T}\bigl(\langle p_t,r_t+z\rangle-g_t\bigr)+C\sqrt T .
\end{equation}
In expectation the saddle inequality bounds each summand by the expectation of
$\langle p_t,z\rangle+\lambda_\gamma(p_t)+\zeta_{j_{t-1}}(p_t)-\zeta_{j_t}(p_t)$.
The first two terms sum to at most $(A(x)-M)/T$ on each round by \eqref{eq:fh-max-fixed-cost-hopf-formula}.
Using the Lipschitz eigenvector from Proposition~\ref{prop:intermediate-eigenvalue} and \eqref{eq:weights-estimate}, the total contribution of the remaining terms is at most
\begin{equation}
 2\gamma+\sum_{t=1}^{T-1}\lVert\zeta(p_t)-\zeta(p_{t-1})\rVert_\infty
 \le 2\gamma+C T\eta .
\end{equation}
This proves the finite-horizon upper bound.
For geometric stopping with $0<\gamma<1$, Theorem~\ref{thm:sharp-geometric} below proves \eqref{eq:fixed-strategies} since $\delta^{-1}=H+1$.
\end{proof}

\begin{proposition}\label{prop:fh-block-guarantee}
For external regret, a deterministic horizon and any fixed $\gamma$, the learner can update $p$ only every $m=\lceil T^{1/3}\rceil$ rounds and guarantee $A(x)+C_{d,\gamma}T^{2/3}$.
The adversary's rule in Theorem~\ref{thm:fixed-strategies} still guarantees $A(x)-2|\gamma|$.
\end{proposition}
\begin{proof}
Use the same set $I$ and adjusted rewards $v_t=r_t+z$ as in the finite-horizon proof.
Set $\eta=(mT)^{-1/2}$ and update the weights with $D_B=\sum_{t\in B}v_t$ after each block $B$, shortening the last block if necessary.
Play $a_i^{p_B}$ with the current expert $i$ and the distribution $p_B$ at the start of the block.
The coordinate range of $D_B$ on $I$ is at most $2|B|$, so \eqref{eq:weights-estimate} costs at most
$(\log d)/\eta+\eta\sum_B|B|^2/2\le(\log d)/\eta+\eta mT/2$.
Within each block the eigenvector terms telescope at a cost of at most $2|\gamma|$.
The Hopf bound on $\langle p_B,z\rangle+\lambda_\gamma(p_B)$ is unchanged, so the total error is at most
$(\log d)/\eta+\eta mT/2+2|\gamma|(1+T/m)$.
\end{proof}

\subsection{Geometric stopping with convex regret}

Write $U=U^{\mathrm{FC}}$, $y=\delta X_t$, $i=j_{t-1}$, $j=j_t$, $w=r_t-g_t\mathbf{1}$ and $q=1-\delta$.
We use the following verification for functions $Z_i$ of at most linear growth.
If the learner ensures
\begin{equation}\label{eq:discounted-verification}
 \delta\varphi(y)+q\mathbb E[Z_j(y+\delta w)\mid H_t]-Z_i(y)\le e ,
\end{equation}
then $\delta\mathbb E R_T\le Z_{j_{-1}}(\delta x)+e/\delta$.
Indeed, sum the inequalities along the game without stopping with weights $q^t$.
The continuation terms telescope, the last one vanishes in the limit by bounded increments and linear growth, and the stopping terms sum in expectation to $\mathbb E\varphi(\delta X_T)=\delta\mathbb E R_T$.
The reverse inequalities hold for the adversary.

\begin{theorem}\label{thm:sharp-geometric}
For any convex regret satisfying \eqref{eq:regret-assumptions} and $0<\gamma<1$, the following strategies guarantee
\begin{equation}
 U(\delta x)-C\sqrt\delta
 \le\inf_\alpha\delta\mathbb E^{\alpha,\beta^*}R_T
 \le\sup_\beta\delta\mathbb E^{\alpha^*,\beta}R_T
 \le U(\delta x)+C\sqrt\delta ,
\end{equation}
uniformly over initial states, with $C$ depending only on $d,\gamma$.
Set $\varepsilon=\sqrt\delta$, $n=\lceil 2\log(1/\delta)/\delta\rceil$ and use $F_n$ and $V=V_{\delta,n}$ from Theorem~\ref{thm:gs-simplex} with $h=\delta$.
At each round the learner plays $a_i^p$ with $p=(y-u)/\varepsilon$ for the minimizer $u$ in
\begin{equation}
 B(y)=\min_u\{V(u)+\lVert u-y\rVert_2^2/(2\varepsilon)\}.
\end{equation}
The adversary plays $b_i^p$ for any maximizer in
\begin{equation}
 G_i(y)=\max_{p\in P}\{\langle p,y\rangle+F_n(p)+\delta\zeta_i(p)+\varepsilon\lVert p\rVert_2^2\},
 \qquad P=\partial\varphi(\mathbf{0}).
\end{equation}
\end{theorem}

\begin{proof}
In the one-round estimates all expectations are conditional on $H_t$.
Since $q^n\le\delta^2$, Theorem~\ref{thm:gs-simplex} and the estimate following its proof give
$\lVert V-U\rVert_\infty\le4\delta$ and $V+4\delta$ is a supersolution of \eqref{eq:gs-fixed-cost-pde}.

The minimum defining $B$ exists and is unique by coercivity and strong convexity.
Optimality gives $p=p(y)\in\partial V(u)\subset P$.
For two such pairs, monotonicity of the subgradient yields $\langle p-p',y-y'\rangle\ge\varepsilon\lVert p-p'\rVert_2^2$, so $p$ is $1/\varepsilon$-Lipschitz.
The quadratic touching $V$ from below at $u$ gives $V(u)\ge\varphi(u)+\lambda_\gamma(p)-4\delta$.
Since $V,\varphi$ are $1$-Lipschitz in Euclidean norm, completing the square gives
\begin{equation}
 V(y)-\varepsilon/2\le B(y)\le V(y),\qquad
 B(y)\ge\varphi(y)+\lambda_\gamma(p)-4\delta-\varepsilon/2.
\end{equation}
Testing the same $u$ at $y+\delta w$ gives
$B(y+\delta w)\le B(y)+\delta\langle p,w\rangle+C\delta^2/\varepsilon$.
Thus for $Z_i(y)=B(y)+\delta\zeta_i(p(y))$, the Lipschitz bound on $\zeta$ and the learner's saddle inequality in \eqref{eq:cell-saddle-payoff} yield
$\mathbb E Z_j(y+\delta w)-Z_i(y)\le\delta\lambda_\gamma(p)+C\delta^2/\varepsilon$.
The preceding bounds imply \eqref{eq:discounted-verification} with $e=C\delta^{3/2}$.

For the adversary the maximum exists by upper semicontinuity.
Choose a maximizing decomposition in \eqref{eq:gs-simplex-step} for $F_{n+1}(p)$ at the selected $p$.
Let $p'$ have the corresponding finite law, independently of this round's play.
Then $p=\delta r+q\mathbb E p'$ and $F_n(p)\le F_{n+1}(p)=\delta\lambda_\gamma(p)+q\mathbb E F_n(p')$.
Test $G_j(y+\delta w)$ at $p'$.
The terms linear in $y$ leave $\delta(\varphi(y)-\langle r,y\rangle)\ge0$.
Replacing $p'$ by $p$ in $\langle p',w\rangle+\zeta_j(p')$ costs at most $C\lVert p'-p\rVert_2$.
Since $\mathbb E[\langle p,w\rangle+\zeta_j(p)]\ge\lambda_\gamma(p)+\zeta_i(p)$ and both terms on the right are bounded,
\begin{equation}
 \begin{aligned}
 \delta\varphi(y)+q\mathbb E G_j(y+\delta w)-G_i(y)
 &\ge\varepsilon(q\mathbb E\lVert p'\rVert_2^2-\lVert p\rVert_2^2)\\
 &\quad-C\delta q\mathbb E\lVert p'-p\rVert_2-C\delta^2 .
 \end{aligned}
\end{equation}
The coefficient of $\varepsilon$ equals $q\mathbb E\lVert p'-p\rVert_2^2+\delta(\lVert p\rVert_2^2-2\langle p,r\rangle)$.
Completing the square bounds the right-hand side below by $-C(\varepsilon\delta+\delta^2/\varepsilon)=-C\delta^{3/2}$.
Both $G_i$ and $Z_i$ differ from $U$ by at most $C\sqrt\delta$ uniformly.
Discounted summation proves the claim.
\end{proof}

\begin{proposition}\label{prop:lambert-feedback}
For external regret and $0<\gamma\le1/2$, the guarantees of Theorem~\ref{thm:sharp-geometric} also hold with the following explicit strategies.
At each round compute $p=DU(y)$ by \eqref{eq:rank-mixture}.
The learner draws from $p$ and the adversary rewards each expert $k$ independently with probability $\gamma(1-p_k+[i\ne k])$.
\end{proposition}

\begin{proof}
In Proposition~\ref{prop:intermediate-eigenvalue} these actions equalize the payoff \eqref{eq:cell-saddle-payoff} for $\zeta(p)=-\gamma p$.
The gradient $DU$ is globally $1/2$-H\"older.
Indeed for $0\le t<t'$, \eqref{eq:rank-lambert} gives
\begin{equation}
 t'-t=2\gamma\int_{r(t')}^{r(t)}(1/u-1)\,\mathrm{d}u
 \ge 2\gamma\int_{r(t')}^{r(t)}(r(t)-u)\,\mathrm{d}u
 =\gamma(r(t)-r(t'))^2.
\end{equation}
Use \eqref{eq:rank-mixture} on each region of fixed ordering, where the $t_k$ are linear.
A line segment splits into at most $1+\binom d2$ such pieces, so continuity and Cauchy--Schwarz give the global bound.
For $Z_i(y)=U(y)+\delta\zeta_i(DU(y))$, integrating the gradient along the segment yields
\begin{equation}
 Z_j(y+\delta w)-Z_i(y)
 =\delta\bigl(\langle p,w\rangle+\zeta_j(p)-\zeta_i(p)\bigr)+O_{d,\gamma}(\delta^{3/2}).
\end{equation}
Under either rule the conditional mean of the parenthesis is $\lambda_\gamma(p)=U(y)-\varphi(y)$.
Hence the left-hand side of \eqref{eq:discounted-verification} is $O_{d,\gamma}(\delta^{3/2})$.
Since $\lVert Z_i-U\rVert_\infty\le\gamma\delta$, discounted summation concludes the proof.
\end{proof}

\subsection{Geometric stopping for general regret functions}

The following block strategies apply at every fixed cost and for every regret function satisfying \eqref{eq:regret-assumptions}.
They use the limiting value even at points where it is not differentiable.

\begin{theorem}\label{thm:gs-frozen-strategy}
Fix $\gamma\in\mathbb R$, put $U=U^{\mathrm{FC}}$, and let $m=\lceil\delta^{-1/3}\rceil$ and $\varepsilon=\delta^{1/3}$.
Use $\sigma=1$ for the learner and $\sigma=-1$ for the adversary.
At the start of each block of $m$ rounds, given the current scaled score differences $y$, choose a minimizer $x$ in
\begin{equation}\label{eq:gs-frozen-envelope}
  \sigma F_\sigma(y)=\min_{x\in\mathbb R^d}
  \biggl\{\sigma U(x)+\frac{\lVert x-y\rVert_2^2}{2\varepsilon}\biggr\},
  \qquad p=\frac{\sigma(y-x)}{\varepsilon}.
\end{equation}
Keep $p$ fixed throughout that block. On each round with previous expert $i$, the learner uses $a_i^p$ for its choice of $p$, and the adversary uses $b_i^p$ for its own choice of $p$.

Against any opposing strategy, the player using this rule guarantees
\begin{equation}
  \sigma\bigl(\delta\mathbb E R_T-U(y_0)\bigr)\le C_{d,\gamma}\delta^{1/3}
\end{equation}
for initial state $(X_0,j_{-1})=(y_0/\delta,i_0)$ and all sufficiently small $\delta$.
In particular, $\sup_{i,y}\lvert U_i^\delta(y)-U(y)\rvert=O_{d,\gamma}(\delta^{1/3})$.
\end{theorem}

\begin{proof}
The scaled discrete values and hence $U$ are coordinatewise nondecreasing, translation equivariant and $1$-Lipschitz in the infinity norm.
Consequently the minimum in \eqref{eq:gs-frozen-envelope} is attained and
$-\varepsilon/2\le\sigma(F_\sigma-U)\le0$ by completing the square.
At a minimizer $x$, the function
$z\mapsto F_\sigma(y)-\sigma\lVert z-y\rVert_2^2/(2\varepsilon)$ touches $U$ from below for $\sigma=1$ and from above for $\sigma=-1$.
Its gradient at $x$ is $p$, so Lemmas~\ref{lem:touch-gradient-nonnegative} and~\ref{lem:touch-gradient-sum} give $p\in\Delta[d]$.
Writing $\lambda=\lambda_\gamma(p)$, the viscosity inequality gives $\sigma(U(x)-\varphi(x)-\lambda)\ge0$.
Using the Lipschitz bound on $\varphi$ and testing \eqref{eq:gs-frozen-envelope} at the same $x$ for $y+h$ yields
\begin{equation}\label{eq:gs-frozen-envelopes}
  \begin{aligned}
    \sigma(F_\sigma(y)-\varphi(y)-\lambda)&\ge-\varepsilon/2,\\
    \sigma(F_\sigma(y+h)-F_\sigma(y)-\langle p,h\rangle)
       &\le\lVert h\rVert_2^2/(2\varepsilon).
  \end{aligned}
\end{equation}

Condition on the history at the start of a block. Write $Y_r$ for the scaled score differences after $r$ more rounds, with $Y_0=y$, and $I_r$ for the expert then in use. First consider the $m$ rounds without stopping.
Since $\langle p,\mathbf{1}\rangle=1$, the saddle inequality for \eqref{eq:cell-saddle-payoff} gives, conditionally on the history before the next round,
\begin{equation}
 \sigma\mathbb E_r\biggl[
  \frac{\langle p,Y_{r+1}-Y_r\rangle}{\delta}
       +\zeta_{I_{r+1}}(p)-\zeta_{I_r}(p)-\lambda
 \biggr]\le0 .
\end{equation}
Sum over $0\le r<m$. The corrections telescope, $\lVert\zeta(p)\rVert_\infty\le|\gamma|$, and
$\lVert Y_r-y\rVert_\infty\le(1+|\gamma|)r\delta$.
Thus, with $a=m\delta$ and constants $C$ depending only on $d,\gamma$, \eqref{eq:gs-frozen-envelopes} implies
\begin{equation}
 \sigma\mathbb E[F_\sigma(Y_m)-F_\sigma(y)-a\lambda]
     \le C(\delta+a^2/\varepsilon).
\end{equation}
If the game stops after $r<m$ rounds, the first inequality in \eqref{eq:gs-frozen-envelopes} gives
$\sigma(\varphi(Y_r)-F_\sigma(y))\le-\sigma\lambda+\varepsilon/2+Ca$.

Let $q=(1-\delta)^m$ be the probability of completing the block. By independence and memorylessness, the expected payoff of this block with continuation $F_\sigma$ is
$B=\sum_{r=0}^{m-1}\delta(1-\delta)^r\mathbb E\varphi(Y_r)+q\mathbb E F_\sigma(Y_m)$.
Since $qa\le1-q\le a$ by the geometric sum and $|\lambda|\le1+|\gamma|$ by \eqref{eq:cell-saddle-payoff} at extremal components of $\zeta$, we have $0\le(1-q)-qa\le a(1-q)$ and hence
\begin{equation}
 \sigma(B-F_\sigma(y))
 \le C\bigl((1-q)(\varepsilon+a)+\delta+a^2/\varepsilon\bigr).
\end{equation}
Iterating over blocks multiplies the bound by $\sum_{k\ge0}q^k=1/(1-q)$.
Indeed the continuation after $k$ blocks has expected absolute contribution bounded by a constant times $q^k(1+\lVert y_0\rVert_\infty+ka)$, which tends to zero. The stopped payoff is $\varphi(\delta X_T)=\delta R_T$.
As $1-q\ge a/(1+a)$ and $\sigma(F_\sigma-U)\le0$, the resulting error is at most $C(\varepsilon+a+1/m+a/\varepsilon)=O_{d,\gamma}(\delta^{1/3})$.
\end{proof}

For convex regret the strategies can use a finite iteration in place of $U$.
Take $h=\delta^{1/3}$, $n=\lceil 2\log(1/h)/h\rceil$ and use $V_{h,n}$ from Theorem~\ref{thm:gs-simplex} in \eqref{eq:gs-frozen-envelope}.
Then $(1-h)^n\le h^2$.
The slopes of $V_{h,n}$ belong to $\Delta[d]$, so the same spatial bounds hold.
By the inequalities following that theorem the viscosity estimate at $x$ now has lower bound $-4h$ in place of zero.
This adds at most $4h(1-q)$ to the one-block bound, where $q=(1-\delta)^m$, and at most $4h$ after summation.
Finally $\lVert V_{h,n}-U\rVert_\infty\le2h+2h^2$, so both strategies retain the stated rate.
\end{addition}

\appendix
\section{Proof of Proposition~\ref{prop:dpp}}\label{app:proof-of-dpp}

\begin{proof}
Since $X$ accrues at most $(1 + \lvert c\rvert)$ units per time, the linear-growth bound on $\varphi$ implies
\begin{equation}
  \mathbb{E} [\lvert R_T\rvert \mid T \ge t] \le \lVert x\rVert_\infty + (1 + \lvert c\rvert) \mathbb{E} T < \infty
\end{equation}
establishing that the lower and upper values are well defined for both finite-horizon and geometric stopping games.

Let $w_i^{\mathrm{lo}}(n, x)$ and $w_i^{\mathrm{hi}}(n, x)$ denote the lower and upper values of the finite-horizon game.
With zero rounds remaining, $w_i^{\mathrm{lo}}(0, x) = w_i^{\mathrm{hi}}(0, x) = \varphi(x)$.
Suppose the game with $n$ rounds remaining has value $w_j(n, y)$ for every state $(y, j)$.
In the game with $n + 1$ rounds remaining, fix $(x, i)$ and define the continuation payoff
\begin{equation}
  M(j, K) = w_j(n, x + \mathbf{1}^K - [j \in K] \mathbf{1} + c [i \ne j] \mathbf{1}).
\end{equation}
Using strategy pasting arguments, it can be established that
\begin{equation}
  w_i^{\mathrm{lo}}(n + 1, x) = \max_{b \in \Delta 2^{[d]}} \min_{a \in \Delta [d]} \sum_{j, K} a(j) b(K) M(j, K)
\end{equation}
and
\begin{equation}
  w_i^{\mathrm{hi}}(n + 1, x) = \min_{a \in \Delta [d]} \max_{b \in \Delta 2^{[d]}} \sum_{j, K} a(j) b(K) M(j, K).
\end{equation}
Von Neumann's minimax theorem establishes that these two quantities are identical.
Since $(x, i)$ was arbitrary, induction gives the value and DPP for every $n$.

It remains to establish the geometric stopping results.
By the memoryless property of $T$ and the time homogeneity of the game, it suffices to consider the geometric stopping game started at time zero.
Let $\wedge$ denote the binary minimum operator.
Consider the game in which $T$ is a geometric random variable but where the regret $R_T$ is replaced with the truncated regret $R_{T \wedge N}$ for some positive integer $N$.
This is a finite-horizon game and hence arguments similar to those used in the previous paragraph yield a recursion for $u^N$, the value of the game at time zero.
Let
\begin{equation}
  (S v)_i = \delta \varphi + (1 - \delta)(Q v)_i.
\end{equation}
The recursion is
\begin{equation}
  \begin{aligned}
    u^{n + 1} & = S u^n & \textnormal{for } n = 0, \ldots, N - 1 \\
    u^0 & = \varphi.
  \end{aligned}
\end{equation}
Since $Q$ is nonexpansive in the infinity norm, $S$ is a contraction:
\begin{equation}
  \frac{\lVert S v - S v'\rVert_\infty}{1 - \delta} \le \lVert Q v - Q v'\rVert_\infty \le \lVert v -
    v'\rVert_\infty.
\end{equation}
With a slight abuse of notation, write $\varphi$ to mean both the ordinary function and its ``broadcasted'' version $(\varphi, \ldots, \varphi)$.
The Lipschitz continuity of $\varphi$ gives
\begin{equation}
  \frac{\lVert S v - \varphi\rVert_\infty}{1 - \delta} = \lVert Q v - \varphi\rVert_\infty \le \lVert Q v -
    Q \varphi\rVert_\infty + \lVert Q \varphi - \varphi\rVert_\infty \le \lVert v - \varphi\rVert_\infty + 1
    + \lvert c\rvert.
\end{equation}
Consider the affine space of functions $v$ satisfying $\lVert v - \varphi\rVert_\infty < \infty$.
By the Banach fixed-point theorem, $u^N$ converges to the unique fixed point $u$ of $S$ in this affine space.
It remains to identify $u$ with the value of the geometric stopping game.
Note that
\begin{equation}
  \mathbb{E}_{0, x, i}^{\alpha, \beta} \lvert R_T - R_{T \wedge N}\rvert \le \mathbb{E}_{0, x, i}^{\alpha,
    \beta} \lVert X_T - X_{T \wedge N}\rVert_\infty \le(1 + \lvert c\rvert) \mathbb{E} \max \{T - N, 0\} \to
    0.
\end{equation}
Because the truncation error is uniform over strategy pairs, the result follows.
\end{proof}

\section{Continuum limits of the interval-reward game}\label{app:binary-and-interval-rewards}

The \emph{binary-reward} game introduced in Section~\ref{sec:discrete-game} involves an adversary which rewards experts with scores in $\{0, 1\}^d$.
Allowing the adversary to reward experts with scores in $[0, 1]^d$ yields the corresponding \emph{interval-reward} game.
This section details why these two games, despite having possibly different values, yield the same continuum limits.
For the fixed- and large-cost limits, the agreement is unconditional.
In the small-cost regime, the limits agree whenever $\varphi$ is convex.

Let $\mathcal{P}([0, 1]^d)$ be the set of Borel probability measures on the cube.
For the interval-reward game with a translation-equivariant continuation value $v$, the corresponding one-round operator is
\begin{equation}
  (Q_{[0, 1]} v)_i(x) = \max_{\nu \in \mathcal{P}([0, 1]^d)} \min_{j \in [d]} \biggl\{\int_{[0, 1]^d}(v_j(x
    + r) - r_j) \,\mathrm{d} \nu(r) + c [i \ne j]\biggr\}.
\end{equation}
For the interval-reward game, the DPP in Proposition~\ref{prop:dpp} holds with $Q$ replaced by $Q_{[0, 1]}$.
\begin{addition}
Indeed, the continuation values are $1$-Lipschitz in the infinity norm, by induction from $\varphi$, since the one-round operator preserves this bound.
Approximating the cube by a finite grid of mesh $\epsilon$ in that norm changes every expected one-round payoff by at most $2\epsilon$ upon rounding the reward to a nearest grid point.
Thus finite minimax gives equality of the lower and upper one-round values as $\epsilon\downarrow0$, with extrema attained by compactness of the simplex and weak compactness of the set of reward laws.
For either player, choosing the first $\epsilon$-optimal action in a countable dense family of mixed actions gives a Borel decision rule, since the guaranteed payoffs are continuous in the state and action.
Pasting these rules in a game truncated at $N$ rounds costs at most $N\epsilon$ in the guarantee of either player.
Letting $\epsilon\downarrow0$ proves the finite recursion, and the uniform truncation estimate in Appendix~\ref{app:proof-of-dpp} applies unchanged to geometric stopping.
\end{addition}

\begin{proposition}
If $\varphi$ is convex, the binary- and interval-reward games admit the same small-cost limits.
\end{proposition}

\begin{proof}
The small-cost equations for the interval-reward game are obtained by replacing the binary maximum in the operator $\mathcal{L}_\gamma$ in \eqref{eq:small-cost-operator} with $\max_{r \in [0, 1]^d} \langle r, A r\rangle$.
The resulting operator is continuous and degenerate elliptic and hence comparison (Proposition~\ref{prop:gs-pde2-comparison}) continues to hold.

\begin{addition}
We first justify this identification for the interval game under both stopping rules.
Write $Q^\delta_I$ for its scaled one-round operator.
Convolve $\varphi$ with a smooth probability kernel supported in the unit ball and rescaled to radius $h>0$, obtaining $\varphi_h$.
Then $\lVert\varphi_h-\varphi\rVert_\infty\le h$, $D\varphi_h\in\Delta[d]$ by monotonicity and translation equivariance, and $\lVert D^2\varphi_h\rVert_\infty\le C_d/h$ by differentiating the convolution of the bounded weak gradient with the kernel.
Using $D\varphi_h$ as the learner's distribution cancels the linear term for every reward vector.
Using zero rewards gives a lower bound, so, increasing $C_d$ if necessary,
\begin{equation}
  \lVert Q^\delta_I\varphi_h-\varphi_h\rVert_\infty
  \le \delta(C_d/h+\lvert\gamma\rvert).
\end{equation}
At $s=n\delta>0$, nonexpansivity bounds the distance of the scaled value from $\varphi$ by $2h+s(C_d/h+\lvert\gamma\rvert)$.
Taking $h=\sqrt{s}$ gives stability and the initial condition.
For geometric stopping take $h=1$.
The residual of $\varphi_1$ in the scaled DPP is at most $\delta(1+C_d+\lvert\gamma\rvert)$ in the infinity norm, so contraction with factor $1-\delta$ bounds the distance to $\varphi_1$ by $1+C_d+\lvert\gamma\rvert$.

For consistency, consider the spatial calculation in \eqref{eq:pde2-pre-consistency}, with $p\in\Delta[d]$, $A\mathbf{1}=0$, $\eta^i$ as in \eqref{eq:eta-definition}, and $\varepsilon=\sqrt{\delta}$.
The Taylor remainder is uniform on the cube.
For a reward law with mean $q$, the corrected linear contribution, before multiplication by $\varepsilon$, is
\begin{equation}
  \langle p,q\rangle-\max_j(q_j-\varepsilon\eta_j^i)
  \le \varepsilon\langle p,\eta^i\rangle.
\end{equation}
Choose $r$ maximizing $\langle r,Ar\rangle$ on the cube and let $R$ be equally likely to be $r$ or $\mathbf{1}-r$.
Set $M=\lVert\eta^i\rVert_\infty$ and play
\begin{equation}
  R'=(1-2\varepsilon M)R+\varepsilon(M\mathbf{1}+\eta^i).
\end{equation}
For $2\varepsilon M\le1$, $R'$ belongs to the cube and its mean is $\mathbf{1}/2+\varepsilon\eta^i$, giving equality in the linear bound.
The two possible values of $R$ give the same quadratic form since $A\mathbf{1}=0$.
As $\lVert R'-R\rVert_\infty\le2\varepsilon M$, we have $\mathbb{E}\langle R',AR'\rangle=\langle r,Ar\rangle+O(\varepsilon)$ for bounded $A$ and $M$.
This proves the interval analogue of \eqref{eq:pde2-pre-consistency}.
The component bound, monotonicity and contact arguments of Section~\ref{sec:convergence} and Appendix~\ref{app:fh-convergence} are unchanged.
Comparison for both equations follows as in Section~\ref{sec:comparison-principles}, so the scaled interval games converge to their respective solutions.
It remains to show that these solutions agree with the binary ones.
\end{addition}

Fix $0 < \delta < 1$.
Define
\begin{equation}\label{eq:second-order-approximation}
  B V(x) = \sup_{r \in [0, 1]^d} \frac{ V\bigl(x + \sqrt{\delta} r\bigr) + V\bigl(x - \sqrt{\delta} r\bigr) }{2}.
\end{equation}
For $\gamma \ne 0$, let
\begin{equation}
  C V(x) = \gamma \delta + \gamma \inf_{z \in \mathbb{R}^d} E V(x, z) \quad\textnormal{where}\quad E V(x, z) =
    \frac{V(x + z)}{\gamma} + \frac{\lVert z\rVert_2^2}{4 \gamma^2 \delta}
\end{equation}
and, for $\gamma = 0$, let $C V(x) = V(x)$.
If $V$ is smooth and of at most linear growth, substituting its Taylor series centered at $x$ into the above reveals that
\begin{equation}\label{eq:average-operator-taylor-expansion}
  B V(x) = V(x) + \frac{\delta}{2} \sup_{r \in [0, 1]^d} \langle r, D^2 V(x) r\rangle + o(\delta)
\end{equation}
and
\begin{equation}
  C V(x) = V(x) + \gamma \delta(1 - \lVert D V(x)\rVert_2^2) + o(\delta).
\end{equation}
\begin{addition}
For clarity, when $\gamma\ne0$ and $V$ is $L$-Lipschitz, comparing a minimizer of $E V(x,\cdot)$ with zero yields
$\lVert z\rVert_2^2/(4\lvert\gamma\rvert\delta)\le L\lVert z\rVert_2$.
Thus the minimizing displacement is at most $4\lvert\gamma\rvert L\delta$ in Euclidean norm.
For smooth tests of at most linear growth the same estimate holds locally with a local Lipschitz constant, since the quadratic penalty first forces the minimizers to tend to zero uniformly on compact sets.
Completing the square in the linearized objective gives $z=-2\gamma\delta D V(x)$ for that objective and proves the expansion for $C$ locally uniformly.
Consequently the expansions for $B$ and $C$ add under composition.
At contacts one can cut off the test outside a neighborhood, since both its optimizing displacements and those of the $1$-Lipschitz iterates tend to zero.
\end{addition}
Using the operators above, consider the following consistent approximation scheme for the interval-reward geometric stopping equation:
\begin{equation}
  \begin{aligned}
    U^{n + 1} & = S U^n \textnormal{ for } n = 0, 1, \ldots \quad\textnormal{where}\quad S V = \delta \varphi + (1 -
      \delta) B C V \\
    U^0 & = \varphi.
  \end{aligned}
\end{equation}
The corresponding binary-reward scheme restricts each coordinate of $r$ in $B$ to $\{0, 1\}$.
Denote the resulting operator by $B_{\{0, 1\}}$.
Expanding $B_{\{0, 1\}}$ as in \eqref{eq:average-operator-taylor-expansion} shows that the scheme is consistent with the binary-reward geometric stopping equation.

If $V$ is convex and continuous, Bauer's maximum principle ensures that the supremum in \eqref{eq:second-order-approximation} is attained at a vertex, so $B V = B_{\{0, 1\}} V$.
Let
\begin{equation}
  \mathcal{X} = \{V: V \textnormal{ is convex, 1-Lipschitz in the infinity norm, and } \lVert V -
    \varphi\rVert_\infty < \infty\}.
\end{equation}
Since $\varphi \in \mathcal{X}$, it suffices to show that $B$ and $C$ map $\mathcal{X}$ into itself to conclude that the two schemes have identical iterates.

Suppose $V$ is convex.
For each fixed $r$, the objective in the supremum in \eqref{eq:second-order-approximation} is convex in $x$ since it is an average of two translations of $V$.
Taking the pointwise supremum over $r$ preserves convexity, and hence $B V$ is convex.
If $\gamma > 0$, then $E V$ is jointly convex in its arguments and hence $C V$ is convex due to
\begin{equation}
  \begin{aligned}
    \inf_z E V(\theta x + (1 - \theta) x', z) & = \inf_{z, z'} E V(\theta x + (1 - \theta) x', \theta z + (1
      - \theta) z') \\
    & \le \theta \inf_z E V(x, z) + (1 - \theta) \inf_{z'} E V(x', z').
  \end{aligned}
\end{equation}
If $\gamma < 0$, $C V$ is a pointwise supremum of convex functions and hence convex.
If $\gamma = 0$, $C V$ is trivially convex.

Since $B$ is nonexpansive,
\begin{equation}
  \lVert B V - \varphi\rVert_\infty \le \lVert B V - B \varphi\rVert_\infty + \lVert B \varphi -
    \varphi\rVert_\infty \le \lVert V - \varphi\rVert_\infty + \lVert B \varphi - \varphi\rVert_\infty.
\end{equation}
Since $C$ is also nonexpansive, the same inequality holds with $B$ replaced by $C$.
Since $\varphi$ is 1-Lipschitz, $\lVert B \varphi - \varphi\rVert_\infty \le \sqrt{\delta}$.
If $\gamma > 0$, the 1-Lipschitz property of $\varphi$ gives
\begin{equation}
  C \varphi(x) - \varphi(x) = \gamma \delta + \inf_z \biggl\{\varphi(x + z) - \varphi(x) + \frac{\lVert
    z\rVert_2^2}{4 \gamma \delta}\biggr\} \ge \gamma \delta + \inf_z \biggl\{-\lVert z\rVert_\infty +
    \frac{\lVert z\rVert_2^2}{4 \gamma \delta}\biggr\}
\end{equation}
and hence the difference $C \varphi(x) - \varphi(x)$ is in $[0, \gamma \delta]$.
If $\gamma < 0$, a similar argument puts the difference in $[\gamma \delta, 0]$.
If $\gamma = 0$, the difference is zero.
Together, this implies $\lVert C \varphi - \varphi\rVert_\infty \le \lvert\gamma\rvert \delta$.
Therefore, both $B V - \varphi$ and $C V - \varphi$ are uniformly bounded whenever $V - \varphi$ is.

Lastly, note that if $V$ is 1-Lipschitz, it is straightforward to show that both $B V$ and $C V$ are too.
Thus, $B$ and $C$ map $\mathcal{X}$ into itself, as desired.
Consequently, $S$ maps $\mathcal{X}$ into itself and its iterates coincide with those of the binary-reward scheme.
Moreover, since both $B$ and $C$ are nonexpansive, $S$ is a contraction.
Then, by the same argument in the proof of Proposition~\ref{prop:dpp}, $U^n$ converges to the unique fixed point of $S$ in $\mathcal{X}$, denoted $U^\delta$ to stress its dependence on $\delta$.

Both schemes are monotone.
If the common fixed points $U^\delta$ are of at most linear growth uniformly in $\delta$, comparison and the Barles--Souganidis convergence framework \cite{barles1991convergence} give convergence of each scheme to the solution of its respective equation.
Since the fixed points coincide for every $\delta$, the limiting solutions coincide as well.

To obtain the linear-growth bound, it is sufficient to bound $\lVert U^n - \varphi\rVert_\infty$ independently of $\delta$.
Let $\psi(x) = \mathbb{E}[\varphi(x + Y)]$ where $Y$ is a random variable with smooth density and support $\lVert Y\rVert_\infty \le 1$.
Since $\varphi$ is 1-Lipschitz, so too is $\psi$.
Moreover, as established in Equations (4.7) and (4.8) of \cite{drenska2020prediction}, $\psi$ has a uniformly bounded Hessian and $\lVert\psi - \varphi\rVert_\infty \le 1$.
Then,
\begin{equation}
  \lVert B C \psi - \psi\rVert_\infty \le \lVert C \psi - \psi\rVert_\infty + \lVert B \psi -
    \psi\rVert_\infty \le \lvert\gamma\rvert \delta + O(\delta)
\end{equation}
where the $O(\delta)$ bound is a consequence of \eqref{eq:average-operator-taylor-expansion} and the uniformly bounded Hessian of $\psi$.
It follows that there exists a constant $K \ge 1$ such that $\lVert S \psi - \psi\rVert_\infty \le K \delta$.
If $\lVert U^n - \psi\rVert_\infty \le K$, then
\begin{equation}
  \lVert U^{n + 1} - \psi\rVert_\infty \le \lVert S U^n - S \psi\rVert_\infty + \lVert S \psi -
    \psi\rVert_\infty \le(1 - \delta) K + \delta K = K.
\end{equation}
Since $\lVert\psi - \varphi\rVert_\infty \le 1$, induction establishes $\lVert U^n - \psi\rVert_\infty \le K$.
Then, $\lVert U^n - \varphi\rVert_\infty \le K + 1$ for all $n$, as desired.

The above arguments establish the result for the geometric stopping equations.
The interval-reward finite-horizon scheme is
\begin{equation}
  \begin{aligned}
    W^{n + 1} & = B C W^n \textnormal{ for } n = 0, 1, \ldots \\
    W^0 & = \varphi
  \end{aligned}
\end{equation}
The binary-reward scheme replaces $B$ with $B_{\{0, 1\}}$.
\begin{addition}
As above the two schemes have identical iterates.
For either choice of $B$, symmetric averaging and the bound on $D^2\varphi_h$ give $\lVert B\varphi_h-\varphi_h\rVert_\infty\le C_d\delta/h$.
The $1$-Lipschitz bound gives $\lVert C\varphi_h-\varphi_h\rVert_\infty\le\lvert\gamma\rvert\delta$ as for $\varphi$.
Nonexpansivity therefore yields, at $s=n\delta>0$,
\begin{equation}
  \lVert W^n-\varphi\rVert_\infty\le 2h+s(C_d/h+\lvert\gamma\rvert).
\end{equation}
Choosing $h=\sqrt{s}$ gives stability on bounded time intervals and the initial condition along the grids.
For a smooth space-time test, evaluation at $s-\delta$ contributes $-\delta\partial_s V+o(\delta)$ to the expansion of $BCV$.
Monotonicity, consistency and comparison thus give convergence to each respective finite-horizon solution, proving their equality.
\end{addition}
\end{proof}

\begin{proposition}
The binary- and interval-reward games admit the same fixed-cost limits.
\end{proposition}

\begin{proof}[Proof sketch]
In \eqref{eq:fixed-cost-operator}, the reward-dependent term is
\begin{equation}
  \sum_K b(K)(\langle p, \mathbf{1}^K\rangle - [j \in K]) = \langle p - \mathbf{1}^j, q(b)\rangle
\end{equation}
where the binary adversary optimizes over $b \in \Delta 2^{[d]}$ and $q(b)$ is its marginal distribution vector.
The analogous interval-reward term is
\begin{equation}
  \int_{[0, 1]^d}(\langle p, r\rangle - r_j) \,\mathrm{d} \nu(r) = \langle p - \mathbf{1}^j, \mathbb{E}_{r
    \sim \nu} [r]\rangle
\end{equation}
where the interval adversary optimizes over $\nu \in \mathcal{P}([0, 1]^d)$.
The interval adversary affects the operator only through its mean reward vector, and the binary adversary can realize every mean in $[0, 1]^d$.
Thus, the two operators coincide and have the same additive eigenvalue.
\end{proof}

\begin{proposition}
The binary- and interval-reward games admit the same large-cost limits.
\end{proposition}

\begin{proof}[Proof sketch]
Let $p^i = D U_i^\delta$.
The reward-dependent term in \eqref{eq:pre-qvi} is
\begin{equation}
  \max_{K \subset [d]} \{\langle p^i, \mathbf{1}^K\rangle - [i \in K]\} = \max_{K \subset [d]} \langle p^i -
    \mathbf{1}^i, \mathbf{1}^K\rangle.
\end{equation}
The analogous interval-reward term is
\begin{equation}
  \max_{r \in [0, 1]^d} \{\langle p^i, r\rangle - r_i\} = \max_{r \in [0, 1]^d} \langle p^i - \mathbf{1}^i,
    r\rangle.
\end{equation}
Since a linear function on the cube is maximized at a vertex, the two expressions coincide.
\end{proof}

\section{Proof of Proposition~\ref{prop:gs-qvi-comparison}}\label{app:proof-of-gs-qvi-comparison}

\begin{proof}
Let $U$ be a subsolution and $V$ be a supersolution of \eqref{eq:gs-qvi}, both of at most linear growth.
For each positive $\varepsilon$, let
\begin{equation}
  V_i^\varepsilon = V_i + \varepsilon \chi \quad\textnormal{where}\quad \chi(y) = 2 + \lVert y\rVert_2^2.
\end{equation}
Because the same function is added to every component,
\begin{equation}
  V_i^\varepsilon - \mathcal{M}_i V^\varepsilon = V_i - \mathcal{M}_i V.
\end{equation}
For each positive $\alpha$, let
\begin{equation}
  \Phi_\alpha(i, y, z) = U_i(y) - V_i^\varepsilon(z) - \alpha \lVert y - z\rVert_2^2.
\end{equation}
To arrive at a contradiction, suppose comparison fails.
That is, $U$ exceeds $V$ at some point in the domain.
Fix $\varepsilon$ sufficiently small so that
\begin{equation}
  \max_{i, y} \Phi_\alpha(i, y, y) > 0.
\end{equation}
The linear growth of $U$ and $V$ together with the negative quadratics in $\Phi_\alpha$ imply that for each positive $\alpha$, the maximum of $\Phi_\alpha$ is attained at some $(i_\alpha, y_\alpha, z_\alpha)$.
For $\alpha \ge 1$, these points remain in a bounded set.
A standard variable-doubling argument yields
\begin{equation}
  \lVert y_\alpha - z_\alpha\rVert \to 0 \textnormal{ as } \alpha \to \infty.
\end{equation}
Passing to a subsequence if necessary, assume $i_\alpha$ is independent of $\alpha$.
To simplify notation, take $i_\alpha = 1$, relabeling experts if necessary.
Therefore,
\begin{equation}
  \Phi_\alpha(1, y_\alpha, z_\alpha) = \max_{i, y, z} \Phi_\alpha(i, y, z) \ge \max_{i, y} \Phi_\alpha(i, y,
    y) > 0.
\end{equation}
If
\begin{equation}
  V_1^\varepsilon(z_\alpha) < (\mathcal{M}_1 V^\varepsilon)(z_\alpha),
\end{equation}
set $\ell = 1$.
Otherwise, let $\ell \ne 1$ be an index attaining the minimum in $(\mathcal{M}_1 V^\varepsilon)(z_\alpha)$.
In the $\ell \ne 1$ case, it follows that
\begin{equation}
  V_1^\varepsilon(z_\alpha) \ge(\mathcal{M}_1 V^\varepsilon)(z_\alpha) = V_\ell^\varepsilon(z_\alpha) + \gamma
\end{equation}
and, due to the switching branch of the subsolution inequality,
\begin{equation}
  U_1(y_\alpha) \le(\mathcal{M}_1 U)(y_\alpha) \le U_\ell(y_\alpha) + \gamma.
\end{equation}
Combining these inequalities gives
\begin{equation}
  U_1(y_\alpha) - V_1^\varepsilon(z_\alpha) \le U_\ell(y_\alpha) - V_\ell^\varepsilon(z_\alpha).
\end{equation}
The reverse inequality holds due to $(1, y_\alpha, z_\alpha)$ being a maximizer of $\Phi_\alpha$.
Therefore, the above inequality holds with equality, implying that $(\ell, y_\alpha, z_\alpha)$ is also a maximizer.
Since $\gamma > 0$, regardless of whether $\ell = 1$ or $\ell \ne 1$,
\begin{equation}
  V_\ell^\varepsilon(z_\alpha) < (\mathcal{M}_\ell V^\varepsilon)(z_\alpha).
\end{equation}
Define the function $\psi_\alpha$ by
\begin{equation}
  \psi_\alpha(y) = \Phi_\alpha(\ell, y_\alpha, z_\alpha) - \Phi_\alpha(\ell, y, z_\alpha) + U_\ell(y) \ge
    U_\ell(y).
\end{equation}
Because the term $U_\ell(y)$ appearing in the definition is canceled out by the corresponding term in $\Phi_\alpha(\ell, y, z_\alpha)$, $\psi_\alpha$ is smooth.
Moreover, it touches $U_\ell$ at $y_\alpha$ from above.
Analogously, the function $\psi_\alpha^\varepsilon$ given by
\begin{equation}
  \psi_\alpha^\varepsilon(z) = \Phi_\alpha(\ell, y_\alpha, z) - \Phi_\alpha(\ell, y_\alpha, z_\alpha) +
    V_\ell^\varepsilon(z) \le V_\ell^\varepsilon(z).
\end{equation}
is smooth and touches $V_\ell^\varepsilon$ at $z_\alpha$ from below.
At their corresponding touching points, the test functions have the same gradient:
\begin{equation}
  D \psi_\alpha(y_\alpha) = D \psi_\alpha^\varepsilon(z_\alpha) = 2 \alpha(y_\alpha - z_\alpha).
\end{equation}
The continuation branch of the subsolution inequality yields
\begin{equation}
  U_\ell(y_\alpha) - \varphi(y_\alpha) - 1 + \partial_\ell \psi_\alpha(y_\alpha) \le 0.
\end{equation}
Since $\psi_\alpha^\varepsilon - \varepsilon \chi$ touches $V_\ell$ from below at $z_\alpha$ and
\begin{equation}
  \chi(y) + \partial_\ell \chi(y) = 2 + \lVert y\rVert_2^2 + 2 y_\ell = 1 + (1 + y_\ell)^2 + \sum_{j \ne
    \ell} y_j^2 \ge 1,
\end{equation}
the continuation branch of the supersolution inequality yields
\begin{equation}
  V_\ell^\varepsilon(z_\alpha) - \varphi(z_\alpha) - 1 + \partial_\ell \psi_\alpha^\varepsilon(z_\alpha) \ge
    \varepsilon(\chi(z_\alpha) + \partial_\ell \chi(z_\alpha)) \ge \varepsilon.
\end{equation}
It follows that
\begin{equation}
  U_\ell(y_\alpha) - V_\ell^\varepsilon(z_\alpha) \le \varphi(y_\alpha) - \varphi(z_\alpha) - \varepsilon.
\end{equation}
Since $(\ell, y_\alpha, z_\alpha)$ maximizes $\Phi_\alpha$, the left-hand side is positive.
On the other hand, for $\alpha$ sufficiently large, the right-hand side is negative, a contradiction.
\end{proof}

\begin{addition}
\section{Proof of Theorems~\ref{thm:fh-small-cost-convergence}--\ref{thm:fh-qvi-convergence}}\label{app:fh-convergence}

\begin{proof}
We first establish a modulus of continuity at $s=0$.
In the small-cost regime use the notation of Lemma~\ref{lem:pde2-stability}.
For $s=n\delta>0$, rescaling the game without switching costs to unit time gives
\begin{equation}
  W_i^{\delta,0}(s,y)=\sqrt{s}\,W_i^{1/n,0}(1,y/\sqrt{s}).
\end{equation}
By positive homogeneity of $\varphi$, the bound at time one in Lemma~\ref{lem:pde2-stability}, and the switching-cost estimate in its proof,
\begin{equation}
  \lVert W_i^{\delta,\gamma}(s,\cdot)-\varphi\rVert_\infty
  \le 2C\sqrt{s}+\lvert\gamma\rvert s,
\end{equation}
where we include $n=1$ by increasing $C$ if necessary.
For fixed and large costs, Corollary~\ref{cor:qvi-stability} gives the bounds $\max\{1,-\gamma\}s$ and $s$, respectively.
These bounds extend to time increments. Indeed, $Q^\delta$ is monotone and commutes with addition of a common constant, so it is nonexpansive for bounded differences. Applying \eqref{eq:scaled-fh-dpp} at two grid times $s\ge t$ gives
\begin{equation}\label{eq:fh-time-increments}
  \lVert W^\delta(s,\cdot)-W^\delta(t,\cdot)\rVert_\infty
  \le \lVert W^\delta(s-t,\cdot)-\varphi\mathbf{1}\rVert_\infty .
\end{equation}
Each component is also $1$-Lipschitz in space by monotonicity and translation equivariance.
Consequently, from every sequence $\delta\downarrow0$ one can extract a locally uniformly convergent subsequence by linear interpolation in time and the Arzel\`a--Ascoli theorem.
Its limit $W$ has at most linear growth and $W_i(0,\cdot)=\varphi$.

\emph{Small and fixed costs.}
Comparing the rows of $Q^\delta$ in \eqref{eq:scaled-fh-dpp} gives $\lvert W_i^\delta-W_j^\delta\rvert\le\delta\lvert\gamma\rvert$.
Write $W$ for the common scalar limit, which inherits coordinatewise monotonicity and translation equivariance in space.
Let $\psi$ touch $W$ from above at $(s,y)$, $s>0$, and put $p=D_y\psi(s,y)$.

For small costs we may first take $\psi$ translation equivariant in space.
To justify this reduction for a general upper test, write $y=z_0+r_0\mathbf{1}$ with $z_0\perp\mathbf{1}$.
For $\varepsilon>0$ define locally, for $z\perp\mathbf{1}$,
\begin{equation}
  \psi_\varepsilon(t,z+r\mathbf{1})=r+\min_{\lvert u-r_0\rvert\le a}
  \{\psi(t,z+u\mathbf{1})-u+\varepsilon(u-r_0)^2\}.
\end{equation}
At $(s,z_0)$ the objective has a minimum at $r_0$ with second derivative at least $2\varepsilon$, by translation equivariance of $W$ and the upper contact.
For small $a>0$ the minimizer is thus smooth and interior near $(s,z_0)$ by the implicit function theorem.
Translation equivariance of $W$ gives $W\le\psi_\varepsilon$ locally.
Taking $u=r$ bounds $\psi_\varepsilon$ above by $\psi+\varepsilon(r-r_0)^2$, with equality at contact.
Hence the first derivatives are unchanged and $D_y^2\psi_\varepsilon(s,y)\preceq D_y^2\psi(s,y)+(2\varepsilon/d)I$.
Degenerate ellipticity and continuity allow us to send $\varepsilon\downarrow0$ after testing.
For lower tests take the maximum with penalty $-\varepsilon(u-r_0)^2$, reversing both inequalities.

Choose $\zeta_i=\gamma(1/d-p_i)$ for small costs and choose an additive eigenvector in \eqref{eq:fixed-cost-eigenvalue-problem} for fixed costs.
Make the contact strict by adding the fourth power of the distance to $(s,y)$, working for small costs on the slice $r=r_0$ and extending the added term constantly in $r$.
On a small closed neighborhood of the contact, maximize
\begin{equation}
  W_j^\delta(t,x)-\Psi_j^\delta(t,x),
  \qquad \Psi_j^\delta(t,x)=\psi(t,x)+\delta\zeta_j,
\end{equation}
over $j$, grid times $t$, and spatial points $x$.
For small costs we maximize on the slice. The difference is constant in $r$, so the maximum also holds in a full neighborhood.
Local uniform convergence and strict contact imply that the maximizing points $(s_\delta,y_\delta)$ converge to $(s,y)$.
After passing to a subsequence, the maximizing index $i$ is constant.
All one-step successors lie in the neighborhood for small $\delta$.
Subtracting the maximum and using monotonicity in \eqref{eq:scaled-fh-dpp} gives
\begin{equation}
  \frac{\Psi_i^\delta(s_\delta,y_\delta)
    -(Q^\delta\Psi^\delta(s_\delta-\delta,\cdot))_i(y_\delta)}{\delta}\le0 .
\end{equation}
Replacing $s_\delta-\delta$ by $s_\delta$ in the continuation values adds $\delta\partial_s\psi(s,y)+o(\delta)$ to each of them, uniformly over actions.
Thus the quotient equals $\partial_s\psi(s,y)$ plus the spatial quotient at time $s_\delta$, up to $o(1)$.
For small costs, $D_y\psi(s_\delta,y_\delta)$ is a probability vector by Lemmas~\ref{lem:touch-gradient-nonnegative} and~\ref{lem:touch-gradient-sum}, and $D_y^2\psi(s_\delta,y_\delta)\mathbf{1}=0$.
The expansion \eqref{eq:pde2-pre-consistency} therefore applies, with $\langle p,\eta^i\rangle=\gamma(1-\lVert p\rVert_2^2)$ by \eqref{eq:eta-definition}.
For fixed costs use \eqref{eq:fixed-cost-consistency-limit}.
We obtain, respectively,
\begin{equation}
  \partial_s\psi+\mathcal{L}_\gamma(p,D_y^2\psi)\le0
  \qquad\textnormal{and}\qquad
  \partial_s\psi-\lambda_\gamma(p)\le0
\end{equation}
at $(s,y)$. For lower tests subtract the quartic and minimize the corrected difference. The grid inequality reverses and the same expansions yield the supersolution inequalities.

\emph{Large costs.}
The learner can select any $j\ne i$, so $W_i^\delta(t,x)\le W_j^\delta(t-\delta,x)+\gamma+\delta$ at positive grid times.
Thus $W_i\le\mathcal{M}_i W$. By staying with $i$ the learner also obtains
\begin{equation}\label{eq:fh-stay-bound}
  W_i^\delta(t,x)\le\delta+W_i^\delta(t-\delta,x-\delta\mathbf{1}^i),
\end{equation}
since monotonicity and translation equivariance make $K=[d]\backslash\{i\}$ the maximizing reward set for this choice.
At grid maxima of $W_i^\delta-\psi$ converging to a strict upper contact with $W_i$ at $(s,y)$, $s>0$, this gives
$\psi(t,x)-\psi(t-\delta,x-\delta\mathbf{1}^i)\le\delta$.
Dividing by $\delta$ and passing to the limit yields $\partial_s\psi+\partial_i\psi\le1$.

At a strict lower contact, only the case $W_i(s,y)<(\mathcal{M}_iW)(s,y)$ needs consideration.
Take grid minima $(t,x)$ of $W_i^\delta-\psi$ converging to $(s,y)$.
By local uniform convergence and \eqref{eq:fh-time-increments}, for some $\varepsilon>0$ and all sufficiently small $\delta$,
\begin{equation}
  W_i^\delta(t-\delta,x)+\varepsilon\le W_j^\delta(t-\delta,x)+\gamma
  \qquad(j\ne i).
\end{equation}
For each reward set the switching payoff exceeds the continuation payoff by at least $\varepsilon-2\delta$, since each spatial increment lies in $[0,\delta]$ and the reward deduction lies in $[-\delta,0]$.
Thus \eqref{eq:fh-stay-bound} holds with equality, and minimality gives
$\psi(t,x)-\psi(t-\delta,x-\delta\mathbf{1}^i)\ge\delta$.
This yields $\partial_s\psi+\partial_i\psi\ge1$ and proves the supersolution property.

In each regime the corresponding comparison principle of Section~\ref{sec:comparison-principles} gives uniqueness. Every subsequential limit is therefore the same, which proves local uniform convergence along the grids.
\end{proof}
\end{addition}

\phantomsection

\end{document}